\documentclass[11pt,reqno]{amsart}
\usepackage[T1]{fontenc}
\usepackage[utf8]{inputenc}
\usepackage{lmodern,microtype}
\usepackage[margin=19mm]{geometry}
\usepackage{amssymb,mathtools,mathrsfs,enumitem,aliascnt,array,longtable}
\usepackage[dvipsnames]{xcolor}
\definecolor{linkblue}{rgb}{.08,.18,.32}
\usepackage[pagebackref=true,colorlinks=true,allcolors=Blue%
]{hyperref}
\usepackage[nameinlink]{cleveref}
\hypersetup{
pdftitle={Elementary modifications of Q-manifolds: untwisting Dotsenko's twisted de Rham proof of the rational hit conjecture},
pdfauthor={Arkady Vaintrob},
pdfkeywords={rational hit problem; multiarrangements; logarithmic vector fields; Lie algebroids; Q-manifolds; Berezinian; deletion-restriction; coinvariant algebras}}
\setlist{leftmargin=1.7em,itemsep=2pt,topsep=4pt}
\allowdisplaybreaks[1]
\numberwithin{equation}{section}
\newtheorem{theorem}{Theorem}[section]
\newaliascnt{proposition}{theorem}
\newtheorem{proposition}[proposition]{Proposition}
\aliascntresetthe{proposition}
\newaliascnt{lemma}{theorem}
\newtheorem{lemma}[lemma]{Lemma}
\aliascntresetthe{lemma}
\newaliascnt{corollary}{theorem}
\newtheorem{corollary}[corollary]{Corollary}
\aliascntresetthe{corollary}
\theoremstyle{definition}
\newaliascnt{definition}{theorem}
\newtheorem{definition}[definition]{Definition}
\aliascntresetthe{definition}
\newaliascnt{example}{theorem}
\newtheorem{example}[example]{Example}
\aliascntresetthe{example}
\newaliascnt{problem}{theorem}
\newtheorem{problem}[problem]{Problem}
\aliascntresetthe{problem}
\theoremstyle{remark}
\newtheorem*{remark}{Remark}
\crefname{theorem}{Theorem}{Theorems}
\crefname{proposition}{Proposition}{Propositions}
\crefname{lemma}{Lemma}{Lemmas}
\crefname{corollary}{Corollary}{Corollaries}
\crefname{definition}{Definition}{Definitions}
\crefname{example}{Example}{Examples}
\crefname{problem}{Problem}{Problems}
\crefname{section}{Section}{Sections}
\crefname{subsection}{Section}{Sections}
\crefname{table}{Table}{Tables}

\newcommand{\C}{\mathbb C}
\newcommand{\Q}{\mathbb Q}
\newcommand{\Z}{\mathbb Z}
\newcommand{\A}{\mathcal A}
\newcommand{\OO}{\mathcal O}
\newcommand{\II}{\mathcal I}
\newcommand{\KK}{\mathcal K}
\newcommand{\BB}{\mathscr B}
\newcommand{\RR}{\mathscr R}
\newcommand{\Ber}{\operatorname{Ber}}
\newcommand{\Der}{\operatorname{Der}}
\newcommand{\im}{\operatorname{im}}
\newcommand{\wt}{\operatorname{wt}}
\newcommand{\Hilb}{\operatorname{Hilb}}
\newcommand{\sgn}{\operatorname{sgn}}
\newcommand{\Coinv}{\operatorname{Coinv}}
\newcommand{\dd}{\mathrm d}
\newcommand{\eps}{\varepsilon}
\newcommand{\mm}{\boldsymbol m}
\newcommand{\bI}{\boldsymbol 1}
\newcommand{\kk}[2]{\C_{#1,#2}}
\title[Untwisting Dotsenko's proof]{Elementary modifications of \(Q\)-manifolds:
untwisting Dotsenko's twisted de Rham proof
of the rational hit conjecture}
\author{Arkady Vaintrob}
\address{Department of Mathematics, University of Oregon, Eugene, OR 97403, USA}
\email{vaintrob@uoregon.edu}
\date{}
\begin{document}

\begin{abstract}
The rational hit conjecture states that, modulo the joint image
of the operators $\sum_i z_i^{k+1}\partial_{z_i}$, $k\geq 1$, the
polynomials in $n$ variables divisible by $z_1\cdots z_n$ form a
copy of the coinvariant representation of the symmetric group.
Dotsenko proved it using twisted logarithmic de Rham complexes of
multiarrangements, with intricate deletion--restriction rules. We
recast his proof in the language of $Q$-manifolds (supermanifolds with
an odd vector field $Q$ satisfying $Q^2=0$), where the twists become
$Q$-line bundles and the rules come from conormal adjunction.

Our main new tool is the elementary modification of a $Q$-manifold,
which divides an odd coordinate by a local equation of a divisor.
The pushforward of its relative canonical line bundle is the ideal of
its center, which gives a short exact sequence recovering Dotsenko's
twisted deletion--restriction sequence. Its connecting homomorphisms give a
geometric proof of Wood's monomial-basis conjecture and extend the basis
to nonresonant deformations. Modifications along homogeneous
hypersurfaces identify the full canonical cohomology of $fL$, the
algebroid obtained by multiplying an algebroid $L$ of vector fields by
a homogeneous polynomial $f$, with Koszul homology when $L$ has a
homogeneous basis containing the Euler field. In degree zero, this
recovers Solomon--Terao algebras.

For a nontrivial irreducible finite complex reflection group, we
determine when its graded coinvariant representation is realized by
the canonical complex of such an algebroid $fL$, with $f$ a
nonconstant homogeneous invariant and $L$ admitting a homogeneous
invariant basis. This happens precisely for complexified real
reflection groups and Shephard groups. We also compute cohomology jumps
at resonant twists and introduce supported canonical complexes for
graded $Q$-manifolds that resolve non-free modules of vector fields.
\end{abstract}

\maketitle
\setcounter{tocdepth}{1}
\tableofcontents

\section{Introduction}\label{sec:intro}
In his proof of the rational hit conjecture \cite{Dotsenko}, Dotsenko
discovered a remarkable connection between the polynomial hit problem for
vector fields on the affine line and the theory of multiarrangements of
hyperplanes. His argument uses twisted logarithmic de Rham
complexes whose canonical twist, auxiliary parameters, and
deletion--restriction shifts appear as intricate, almost miraculous
algebraic devices. Trying to find a more conceptual explanation, we show
here that all of them arise from a single source in supergeometry: the
behavior of canonical (Berezinian) line bundles of \(Q\)-manifolds under
elementary modifications.

Recall that a \(Q\)-manifold is a \(\Z\)-graded supermanifold \(X\) equipped
with an odd vector field \(Q\) of degree one satisfying \(Q^2=0\).
Such vector fields are called \emph{homological} since they turn functions on \(X\) into a complex.
The basic example is the odd tangent bundle \(X=T[1]M\) of an ordinary
manifold \(M\): its functions are the differential forms on \(M\), and
\(Q\) is the de Rham differential (see \cite{VaintrobMorse}).
Similarly, every free multiarrangement determines a \(Q\)-manifold whose
functions are the logarithmic differential forms of the
multiarrangement, and \(Q\) is again the de Rham differential. Each step
of the deletion--restriction process for multiarrangements becomes an
elementary modification of this \(Q\)-manifold, which divides one of
its odd coordinates by the equation of a hyperplane.

One of our goals in this paper is to demonstrate the usefulness of the
supergeometric viewpoint in combinatorics and algebra. Beyond
`demystifying' Dotsenko's proof, this viewpoint leads to new
constructions and results of independent interest. On the supergeometry
side, we introduce elementary modifications of \(Q\)-manifolds along
possibly singular divisors and prove a general theorem describing how
they change canonical line bundles. We also study canonical complexes of
graded \(Q\)-manifolds that resolve non-free modules of vector fields.
For arrangements and invariant theory, the same tools give a Koszul
comparison theorem for Solomon--Terao algebras, explicit cohomology jumps
at resonant twists, and realizations and obstructions for the
graded coinvariant representations of finite complex reflection groups.

\subsection{The rational hit problem}\label{subsec:hitproblem}
The Lie algebra \(\mathrm{Vect}_+(\mathbb A^1)=z^2\Q[z]\partial_z\) of
polynomial vector fields vanishing to second order at the origin acts
diagonally on the polynomial algebra
\(S_n=\Q[z_1,\ldots,z_n]\simeq\Q[z]^{\otimes n}\) by the operators
\begin{equation}\label{eq:operators}
 D_k=\sum_{i=1}^n z_i^{k+1}\partial_{z_i},\qquad k\geq1.
\end{equation}
We say that a polynomial is \emph{hit} if it belongs to their joint
image \(\sum_{k\geq1}D_kS_n\). The rational hit problem asks for a
description of the graded quotient by this subspace. Because each
\(D_k\) preserves the set of variables occurring in a monomial, the
quotient splits into direct summands indexed by subsets of
\(\{1,\ldots,n\}\). Every proper subset reduces to a case with a
smaller number of variables, so it is enough to study the summand
divisible by all variables:
\begin{equation}\label{eq:W}
 W_n=J_n\Big/\sum_{k\geq1}D_kJ_n,
\quad \text{where} \quad
J_n=z_1\cdots z_nS_n.
\end{equation}

For example, for
\(n=1\), the identity \(D_1(z^{a-1})=(a-1)z^a\) for \(a\geq2\) kills every monomial except \(z\), leaving a one-dimensional space spanned by \([z]\). For \(n=2\), denoting \(x=z_1\) and \(y=z_2\), we find that the quotient has basis \([xy]\), \([xy^2]\) in degrees two and three, and all remaining monomials are eliminated by \(D_1\) and \(D_2\). The relation
\(D_1(xy)=x^2y+xy^2\) shows that interchanging \(x\) and \(y\) fixes
the first class and negates the second.

In general, the symmetric group \(\mathfrak S_n\) acts on \(W_n\) by permuting the variables.
Wood~\cite{Wood}
conjectured that \(W_n\) carries the regular representation of \(\mathfrak S_n\) and has
the monomial basis
\(\{z_1^{a_1}\cdots z_n^{a_n} : 1\leq a_i\leq i\}\).
Hivert and Thi\'ery~\cite{HT}
formulated a graded version of this conjecture and proposed a one-parameter deformation.
Dotsenko~\cite{Dotsenko} proved Wood's conjecture and the graded
conjecture of Hivert and Thi\'ery. To state his result,
denote by \(\Coinv_n=S_n/(e_1,\ldots,e_n)\)
the coinvariant algebra of \(\mathfrak S_n\), where \(e_i\) is the \(i\)th elementary symmetric
polynomial. For a \(\Z\)-graded space \(M\), we write \(q^aM\) for \(M\)
with degrees shifted up by \(a\), and
\(\Hilb(M,q)=\sum_d\dim M_d\,q^d\) for its Hilbert series.

\begin{theorem}[{\cite[Thm.~22]{Dotsenko}}]
\label{thm:introhit}
There is an isomorphism of graded \(\mathfrak S_n\)-representations
\[
 W_n\simeq q^n\Coinv_n.
\]
In particular, the underlying ungraded representation is regular and
\[
 \Hilb(W_n,q)=q^n\prod_{i=1}^n(1+q+\cdots+q^{i-1}),
 \qquad \dim W_n=n!.
\]
\end{theorem}

The origin of the hit problem is in topology, where its \(\mathbb F_2\)-version
asks for generators of \(H^\bullet((\mathbb{RP}^{\infty})^n;\mathbb F_2)\) over the Steenrod algebra
(see \cite{Peterson,Wood}).
Its rational analogue uses the Landweber--Novikov algebra, which over \(\Q\) is the
enveloping algebra of \(z^2\Q[z]\partial_z\) (see \cite{BS}). From a
dual viewpoint, the problem classifies coordinate-independent
multilinear differential operators on a one-dimensional manifold (see
\cite{Kirillov,Malyshev} and \cref{sec:hit}).

Dotsenko's proof of \cref{thm:introhit} relies on an intricate set of
constructions from the theory of multiarrangements of hyperplanes.
Below we explain the main steps of his approach and sketch how they
arise naturally in the geometry of \(Q\)-manifolds,
which was the
initial goal of this work.

\subsection{Dotsenko's approach: from differential operators to logarithmic algebroids}
To bring in geometry, we extend scalars to \(\C\). Let \(V=\C^n\) be the
\(n\)-dimensional affine space with coordinates \(z_1,\ldots,z_n\) and
ring of polynomial functions \(S=\C[z_1,\ldots,z_n]\). Denote by
\(\Omega^p(V)\) the \(S\)-module of polynomial \(p\)-forms on \(V\) and
by \(\omega_V=\det T^*V\) its canonical line bundle, so that
\(\Omega^n(V)=\Gamma(V,\omega_V)\).

A \emph{multiarrangement}\footnote{Hyperplane arrangements consisting of
linear subspaces are usually called \emph{central}, to distinguish them
from arrangements of affine hyperplanes. Since all arrangements and
multiarrangements in this paper are central, we omit the adjective.}
\((\A,\mm)\) is a finite collection \(\A\) of linear hyperplanes
\(H=\{\alpha_H=0\}\) in \(V\) together with an assignment of a positive
integer multiplicity \(m_H\) to each hyperplane. We call
\(P_{\mm}=\prod_H\alpha_H^{m_H}\) the \emph{defining polynomial} of the
multiarrangement and the \(S\)-module
\begin{equation}
  \label{eq:log_der}
 D(\A,\mm)=\bigl\{X\in\Der S:X\alpha_H\in\alpha_H^{m_H}S \text{ for all }H\in\A\bigr\}
\end{equation}
its
\emph{module of logarithmic derivations} (or \emph{logarithmic vector fields}).
We say that the multiarrangement is \emph{free} if \(D(\A,\mm)\) is a free \(S\)-module.
In that case, \(D(\A,\mm)\) is the module of global sections of a
vector bundle \(E_{\mm}\) on \(V\).
Since the logarithmic vector fields are closed under bracket, the inclusion \(D(\A,\mm)\subset\Der S\) is a Lie algebra map that induces a bundle morphism \[\rho:E_{\mm}\to TV,\] making \(E_{\mm}\) a Lie algebroid with anchor \(\rho\).

Dotsenko translates the hit problem into the language of
multiarrangements in three steps:
\begin{enumerate}[label=(\arabic*)]
\item Differentiating polynomials gives an isomorphism
\(z\C[z]\xrightarrow{\sim}\C[z]\,\dd z\) that
turns the vector field \(X=z^{k+1}\partial_z\) into its Lie derivative \(\mathcal L_X\)
on \(1\)-forms.
Taking the \(n\)-fold tensor power identifies \(J_n\otimes_\Q\C\) with
\(\Omega^n(V)\otimes\sgn\) and sends each \(D_k\) to the Lie derivative
\(\mathcal L_{D_k}\).
\item By Cartan's formula, for any \(f\in S\), \(X\in\Der S\), and
\(\sigma\in\Omega^n(V)\), we have
\[
 \mathcal L_{fX}\sigma=\dd\iota_{fX}\sigma=\dd\iota_X(f\sigma)=\mathcal L_X(f\sigma).
\]
Therefore replacing the operators \(D_k\) by their \(S\)-span does not
change the sum of the images \(\mathcal L_{D_k}\Omega^n(V)\).
\item
 Each \(D_k\) satisfies \(D_k(z_i)\in z_i^2S\) and \(D_k(z_i-z_j)\in(z_i-z_j)S\),
and the coefficient matrix \(\bigl(D_k(z_i)\bigr)=\bigl(z_i^{k+1}\bigr)\),
\(1\leq i,k\leq n\), of the first \(n\) operators~\eqref{eq:operators}
has the Vandermonde-type determinant
\[
 \det\bigl(z_i^{k+1}\bigr)_{1\leq i,k\leq n}=\pm\prod_i z_i^2\prod_{i<j}(z_i-z_j).
\]
So by the Saito--Ziegler freeness criterion~\cite{Saito,Ziegler}, the
\(S\)-span of \(D_1,\ldots,D_n\) coincides with the free module
\begin{equation}\label{eq:introEn}
 E_n=\left\{X\in\Der S:
 Xz_i\in z_i^2S,\quad X(z_i-z_j)\in(z_i-z_j)S\right\},
\end{equation}
with basis \(D_1,\ldots,D_n\).
\end{enumerate}
In other words,
\(E_n\) is the Lie algebroid \(E_{\mm}\) of the free multiarrangement,
with \(\mm\) assigning multiplicity two to each coordinate
hyperplane \(\{z_i=0\}\) and multiplicity one to each diagonal
hyperplane \(\{z_i=z_j\}\), \(i\neq j\). We call it the \emph{hit
multiarrangement} and \(E_n\) the \emph{hit algebroid}, as they play the
central role in the whole story. Together, the three steps give an
isomorphism of graded \(\mathfrak S_n\)-representations
\[
 W_n\otimes_\Q\C\simeq
 \Bigl(\Omega^n(V)\Big/\sum_{X\in E_n}\mathcal L_X\Omega^n(V)\Bigr)\otimes\sgn.
\]

The quotient on the right is the last cohomology group of the following complex
\(\BB(E_n)\) of  free \(S\)-modules with \(\C\)-linear differentials:
\begin{equation}
  \label{eq:hit_complex}
 0\longrightarrow\Lambda^n_SE_n\otimes_S\Omega^n(V)\longrightarrow\cdots
 \longrightarrow\Lambda^2_SE_n\otimes_S\Omega^n(V)  \longrightarrow E_n\otimes_S\Omega^n(V)
 \xrightarrow{\ \partial\ }\Omega^n(V)\longrightarrow0,
\end{equation}
whose last differential is
simply \(\partial(X\otimes\sigma)=\mathcal L_X\sigma\).
We call
\(\BB(E_n)\)
the \emph{canonical complex} of \(E_n\)
and place its terms in degrees \(-n,\ldots,0\), so that
\begin{equation}\label{eq:introhitcanonical}
 W_n\otimes_\Q\C\simeq H^0\BB(E_n)\otimes\sgn.
\end{equation}

Since \(E_n\) is free with the explicit basis \(D_1,\ldots,D_n\), every term
of \(\BB(E_n)\) is a free \(S\)-module with explicit generators: the
module \(\Lambda^p_SE_n\otimes_S\Omega^n(V)\) has the basis
\(D_{k_1}\wedge\cdots\wedge D_{k_p}\otimes\nu\) with
\(k_1<\cdots<k_p\), where \(\nu=\dd z_1\wedge\cdots\wedge\dd z_n\). The
symmetric group fixes each \(D_k\) and multiplies \(\nu\) by the sign
character, so the graded character of every term can be written down
explicitly. The alternating sum of these characters, the \emph{equivariant Euler characteristic} of
\(\BB(E_n)\), turns out to be the graded character of
\(q^n\sgn\otimes\Coinv_n\) (see \cref{prop:hitcharacter}). On the other
hand, the Euler characteristic is also the alternating sum of the
characters of the cohomology groups. To prove \cref{thm:introhit}, it
is therefore enough to show that the cohomology of \(\BB(E_n)\) vanishes
in negative degrees: then \(H^0\BB(E_n)\) is the only cohomology, and its
character is the Euler characteristic.

Dotsenko proves this vanishing by induction using a deletion--restriction exact sequence for multiarrangements.
In this process three features appear as separate algebraic ingredients: the twisted differential
\(\dd+(\dd P_{\mm}/P_{\mm})\wedge\) on logarithmic forms, a collection of auxiliary residue parameters,
and a rule shifting these parameters under restriction by the difference between two kinds of multiplicities.

\subsection{The \texorpdfstring{$Q$}{Q}-geometric picture}
Let us now sketch how a single \(Q\)-geometric mechanism produces all
three ingredients. The canonical twist comes from the \(Q\)-structure
on the canonical line bundle, and the auxiliary parameters specify
coefficient \(Q\)-line bundles. The restriction sequence, together with
its multiplicity shift, comes from an elementary modification of the
corresponding \(Q\)-manifolds and from conormal adjunction. This is the
meaning
of ``untwisting'' in the title: the
twisted complexes remain, but their twists and parameter shifts become
coordinate expressions of intrinsic geometric objects, so no separate
restriction formulas are needed. The details are in
\cref{sec:Q,sec:modifications,sec:algebroidmodifications,sec:arrangements}.

A Lie algebroid \(E\to V\) of rank \(r\) can be encoded as a degree-one
\(Q\)-manifold \(E[1]\) whose functions are the sections of \(\Lambda^\bullet E^*\) and whose
homological vector field \(Q_E\) is the Chevalley--Eilenberg differential of \(E\) (see \cite{Vaintrob}).
For the algebroid \(E=E_{\mm}\) of a free multiarrangement, the
functions on \(E_{\mm}[1]\) are the logarithmic differential forms
\(\Omega^\bullet(\A,\mm)=\Lambda^\bullet_SD(\A,\mm)^*\), and \(Q_E\) is
the de Rham differential.

In supergeometry, the role of the canonical line bundle
of a smooth variety
is played by the Berezinian line bundle \(\KK_X=\Ber(T^*X)\) of a
supermanifold
\(X\). If \(X\) is
a \(Q\)-manifold, the Lie derivative with respect to \(Q\) equips
\(\KK_X\) with
a degree-one
operator \(\mathcal L_Q\) satisfying \(\mathcal L_Q^2=0\). For \(X=E[1]\), the sections of \(\KK_{E[1]}\)
form a complex \(\BB(E)\), the \emph{canonical complex} of \(E\). Its
terms are \(\BB^{-p}(E)=\Gamma(V,\Lambda^pE\otimes\omega_V)\) with
\(0\leq p\leq r\), and its last differential is
\(X\otimes\sigma\mapsto\mathcal L_{\rho(X)}\sigma\), where
\(\rho:E\to TV\) is the algebroid anchor. For the hit algebroid
\(E=E_n\), this is exactly the complex~\eqref{eq:hit_complex}.

Dotsenko's two twists come from \(\KK_{E[1]}\) and from coefficient
\(Q\)-line bundles. A basis \(X_1,\ldots,X_n\) of \(E_{\mm}\) gives a
global generator \(\beta\) of \(\KK_{E_{\mm}[1]}\), the coordinate
volume form in the coordinates \(z_i\) and the odd coordinates
\(\xi_k\) dual to \(X_k\). The key point is to compare it with the
de Rham \(Q\)-manifold \(T[1]V\), whose functions are the differential
forms on \(V\). Away from the hyperplanes, the anchor identifies
\(E_{\mm}[1]\) with \(T[1]V\), and the odd coordinates
\(\dd z_i=\sum_kX_k(z_i)\xi_k\) of \(T[1]V\) are obtained from the
\(\xi_k\) by the matrix \(\bigl(X_k(z_i)\bigr)\). The transformation
rule for Berezinians then gives
\[
 \beta=\det\bigl(X_k(z_i)\bigr)\,\beta_V,
\]
where \(\beta_V\) is the coordinate volume form of \(T[1]V\). By the
Saito--Ziegler criterion, the determinant is a nonzero constant multiple
of \(P_{\mm}\), and \(\beta_V\) is invariant under the de Rham
differential. It follows that
\(\mathcal L_{Q_E}\beta=(\dd P_{\mm}/P_{\mm})\beta\), so in the
generator \(\beta\) the operator \(\mathcal L_{Q_E}\) becomes Dotsenko's
twisted differential \(\dd+(\dd P_{\mm}/P_{\mm})\wedge\) on logarithmic
forms.

Similarly, complex parameters \(\lambda=(\lambda_H)_{H\in\A}\) define a
\(Q\)-line bundle \(L_\lambda\) on \(E_{\mm}[1]\) with a basis section
\(u\) that imitates the multivalued function
\(\prod_H\alpha_H^{\lambda_H}\). Just as the de Rham differential acts on
this function, \(Q\) acts on \(u\) by multiplication by a closed
logarithmic \(1\)-form, viewed as a degree-one function on
\(E_{\mm}[1]\):
\[
 u\longmapsto\Bigl(\sum_{H\in\A}\lambda_H\frac{\dd\alpha_H}{\alpha_H}\Bigr)u.
\]
We call \(\lambda_H\) the \emph{residue} of \(L_\lambda\) along \(H\),
since it is the residue along \(H\) of this \(1\)-form. The numbers
\(\lambda_H\) are Dotsenko's auxiliary residue parameters. For a \(Q\)-line bundle \(L\)
on \(E[1]\), we write \(\BB(E;L)\) for the complex of sections of
\(\KK_{E[1]}\otimes L\). Tensoring with \(L_\lambda\) adds the above
\(1\)-form to the differential.

These two twists have a common origin. Sending \(\beta\) to the
determinant \(\det\bigl(X_k(z_i)\bigr)\) identifies
\(\KK_{E_{\mm}[1]}\) with the ideal of the divisor \(P_{\mm}=0\), up to a
shift of degrees by \(n\), since \(\beta\) has degree \(-n\). Similarly,
when all \(\lambda_H\) are nonnegative integers, sending \(u\) to
\(\prod_H\alpha_H^{\lambda_H}\) identifies \(L_\lambda\) with the ideal
of the divisor \(\sum_H\lambda_HH\). Both divisors are
\(Q\)-divisors: their ideals are preserved by \(Q\), and the above
\(1\)-forms are the logarithmic derivatives of their defining equations.

Deletion--restriction
in this language appears as
a morphism of \(Q\)-manifolds. Let
\((\A,\mm')\) be the multiarrangement obtained from \((\A,\mm)\) by
lowering the multiplicity of a hyperplane \(H=\{t=0\}\) by one, and
suppose that both \((\A,\mm)\) and \((\A,\mm')\) are free. The
inclusion of logarithmic modules induces a bundle morphism
\(j:E=E_{\mm}\to E'=E_{\mm'}\). In bases of \(E\) and \(E'\), the
matrix of \(j\) has determinant \(ct\) with \(c\in\C^\times\), so \(j\)
is an isomorphism away from \(H\) and has corank one on \(H\). The
bundle \(E\), together with the morphism \(j\),
is the classical elementary modification of \(E'\): its sections correspond
to the sections of \(E'\) whose restrictions to \(H\) lie in a
corank-one subbundle \(F\subset E'|_H\),
which itself is
a Lie algebroid on \(H\). In suitable local frames, \(j\) has matrix
\(\operatorname{diag}(t,1,\ldots,1)\).

Dually,
the induced map \(J:X=E[1]\to Y=E'[1]\) divides one odd coordinate
\(\eta\) by \(t\), that is, \(J^*\eta=t\xi\). We call such a map an
\emph{elementary modification} of the \(Q\)-manifold \(Y\) along \(H\).
Its center is \(Z=F[1]=\{t=\eta=0\}\). The map \(J\) is the odd analogue of an
affine modification \(R\subset R[\eta/t]\) in commutative algebra, with
two differences: \(J\) is finite because \(\xi^2=0\), and the
Berezinian of its Jacobian matrix is \(t^{-1}\) rather than \(t\).

As a consequence, the relative
canonical line bundle \(\KK_{X/Y}=\KK_X\otimes(J^*\KK_Y)^\vee\) is
identified with the ideal \(t\OO_X\). For comparison, the ordinary
one-coordinate modification \(y=t\widetilde y\) has relative canonical
line bundle \(t^{-1}\OO_X\), the sheaf of functions with at most a simple
pole along \(t=0\). The description of \(\KK_{X/Y}\) by an ideal holds
more generally: \(J\) can be any elementary modification of
\(Q\)-manifolds whose center is preserved by \(Q\), and \(t\) need not
be a linear form. It can be any function whose zero set \(H\) is a
hypersurface, possibly singular, for instance an arbitrary homogeneous
polynomial. This generality is used in \cref{sec:applications}. Here is
our main structural result, whose precise version is given in
\cref{prop:Qlift,thm:supermodification}.

\begin{theorem}\label{thm:intromodification}
Let \((Y,Q_Y)\) be a \(Q\)-manifold and \(H\subset Y\) a hypersurface,
possibly singular. Suppose that, near every point, \(H=\{t=0\}\) for an
even function \(t\) of degree zero that is not a zero divisor, and
\(\eta\) is an odd coordinate that does not appear in \(t\). Let
\(J:X\to Y\) be the elementary modification that divides \(\eta\) by
\(t\), so that \(J^*\eta=t\xi\), and suppose that its center
\(Z=\{t=\eta=0\}\) is preserved by \(Q_Y\). Then \(Q_Y\) lifts uniquely to
a homological vector field \(Q_X\) on \(X\), and the following hold.
\begin{enumerate}[label=\textup{(\alph*)}]
\item The relative canonical line bundle \(\KK_{X/Y}\) is isomorphic,
as a \(Q_X\)-line bundle, to the ideal \(t\OO_X\) of the divisor
\(J^{-1}(H)\).
\item Its pushforward \(J_*\KK_{X/Y}\) is isomorphic, as a
\(Q_Y\)-module, to the ideal \(\II_Z=(t,\eta)\) of the center.
\item For every \(Q_Y\)-vector bundle \(\mathcal M\) on \(Y\), there is
a short exact sequence of \(Q_Y\)-modules
\begin{equation}\label{eq:intromodification}
  0\longrightarrow J_*(\KK_{X/Y}\otimes J^*\mathcal M)
  \longrightarrow\mathcal M
  \longrightarrow i_*i^*\mathcal M\longrightarrow0,
\end{equation}
where \(i:Z\hookrightarrow Y\) is the inclusion of the center.
\end{enumerate}
\end{theorem}

In the deletion--restriction example, the center \(Z=F[1]\) is smooth
of codimension \(1|1\), and we can use conormal adjunction. Recall that
for a smooth subvariety \(Z\) of a smooth variety \(Y\), the conormal
sequence \(0\to N_Z^*\to T^*Y|_Z\to T^*Z\to0\) and the multiplicativity
of determinants give the adjunction formula
\(\omega_Y|_Z\simeq\omega_Z\otimes\det N_Z^*\). Its super version, with
Berezinians in place of determinants, reads
\(i^*\KK_Y\simeq\KK_Z\otimes\RR_i\), where \(\RR_i=\Ber(N_i^*)\) is the
Berezinian of the conormal bundle of \(Z\) in \(Y\). Setting
\(\mathcal M=\KK_Y\otimes L\) in \eqref{eq:intromodification} and
taking global sections gives the exact sequence of canonical complexes
\begin{equation}
  \label{eq:canon_seq}
0\longrightarrow\BB(E;J^*L)\longrightarrow\BB(E';L)  \longrightarrow\BB(F;\RR_i\otimes i^*L)\longrightarrow0.
\end{equation}

To describe the third term, we need the restricted arrangement
\(\A^H\) on \(H\), whose hyperplanes are the intersections
\(K=H\cap H'\) with \(H'\ne H\). Each \(K\) carries two multiplicities.
The \emph{Ziegler multiplicity} \(m_K^Z\)~\cite{Ziegler} is the order of
vanishing of \(\left.(P_{\mm}/t^{m_H})\right|_H\) along \(K\), that is,
the sum of the multiplicities of the hyperplanes \(H'\ne H\) with
\(H\cap H'=K\). The \emph{Euler multiplicity} \(m_K^E\) comes from
vector fields instead. The logarithmic derivations~\eqref{eq:log_der}
are tangent to \(H\), and their restrictions are vector fields on \(H\)
tangent to each \(K\). The number \(m_K^E\) records their order of
tangency along \(K\). Abe, Terao, and Wakefield~\cite{ATW} showed that
these restrictions form the module of logarithmic derivations of the
multiarrangement \((\A^H,\mm^E)\), and in \cref{prop:restrictioncenter}
we identify this module with the algebroid \(F\) of the center.

The conormal Berezinian \(\RR_i\) measures the difference between the
two multiplicities. We show in \cref{prop:restrictionline} that, up to a
grading shift, \(\RR_i\) is the coefficient line bundle on \(F[1]\) with
residues \(m_K^Z-m_K^E\geq0\). In other words, if \(\bar\alpha_K\) is a
linear form on \(H\) with kernel \(K\), the homological vector field
acts on a generator \(\kappa\) of \(\RR_i\) by
\[
 \kappa\longmapsto
 \Bigl(\sum_{K\in\A^H}(m_K^Z-m_K^E)\,
          \frac{\dd\bar\alpha_K}{\bar\alpha_K}\Bigr)\kappa.
\]
Substituting this description into \eqref{eq:canon_seq} and translating
canonical complexes into logarithmic forms gives Dotsenko's twisted
deletion--restriction sequence. In particular, his rule for the residues
of the restricted multiarrangement, which shifts them by
\(m_K^Z-m_K^E\), is a consequence of adjunction. This also explains why
coefficient twists cannot be avoided: even when \(L\) is trivial, the
third term of \eqref{eq:canon_seq} is twisted by the \(Q\)-line bundle
\(\RR_i\), which is nontrivial in general. In \cref{ex:conormal}, we
compute all three \(Q\)-line bundles for the two-variable hit
multiarrangement and recover the quotient \(W_2\) described in
\cref{subsec:hitproblem}.

\subsection{Further results and organization of the paper}
Let us explain how the exact sequence~\eqref{eq:canon_seq} can be used
to prove the required vanishing. We include the hit algebroid in a
family in which the coordinate hyperplanes have multiplicities
\(c_i\in\{1,2\}\) and nonnegative integral residues \(\lambda_i\), while
the diagonal hyperplanes retain multiplicity one and residue zero. When
all \(c_i=1\), the algebroid contains the Euler field
\(\eps=\sum_iz_i\partial_{z_i}\), and wedge multiplication by \(\eps\)
gives an operator \(h_\eps\) on the canonical complex. To see that it
contracts the complex, we grade chains by \emph{weight}, the polynomial
degree in which each \(z_i\) and \(\dd z_i\) has weight one and each
\(\partial_{z_i}\) has weight \(-1\). As in Cartan's formula, the
commutator of \(h_\eps\) with the differential \(\partial\) is the Lie
derivative along \(\eps\), and on chains of weight \(w\) it is
multiplication by a number:
\[
 \partial h_\eps+h_\eps\partial=w+\sum_i\lambda_i.
\]
Every chain has weight \(w\geq n\), since the top form
\(\dd z_1\wedge\cdots\wedge\dd z_n\) has weight \(n\) and the vector
fields of the algebroid have nonnegative weights. The residues are
nonnegative, so this number is positive. Dividing \(h_\eps\) by it gives
a contracting homotopy, and the complex is acyclic.

Now decrease the multiplicity of one of the coordinate hyperplanes, say
\(z_n=0\), from two to one. In the resulting exact sequence, the
restricted multiarrangement has coordinate multiplicities two and
residues
\[
 \lambda'_i=\lambda_i+c_i-1\qquad(1\leq i<n),
\]
which are again nonnegative. So we can use induction on \(n\) and
\(\sum_i(c_i-1)\). The third term of \eqref{eq:canon_seq} is shifted by
one degree, so the long exact cohomology sequence shows that the first
term has no cohomology in negative degrees as soon as the other two
terms have none. By induction, every complex in the family has
cohomology only in degree zero. For the hit algebroid, the Euler
characteristic computation above then gives \cref{thm:introhit}.

We perform this induction in \cref{sec:hit}. By keeping track of the
connecting homomorphisms, we also use it to produce Wood's monomial
basis. In this way, the same geometric construction determines both the
graded representation and explicit representatives of a basis. In
\cref{sec:monomial}, we use this method to study the monomial
reflection groups \(G(m,p,n)\), the Hivert--Thi\'ery deformed Steenrod
operators, and the subalgebras \(z^{\ell+1}\C[z]\partial_z\) of
\(\mathrm{Vect}_+(\mathbb A^1)\) for \(\ell\geq1\).

Because \cref{thm:intromodification} applies along any hypersurface
\(f=0\), even a singular one, elementary modifications lead to several
applications
beyond the hit problem:
\begin{itemize}
\item \emph{Koszul comparison and Solomon--Terao algebras.} Let
\(L\subset\Der S\) be a free bracket-closed module with a homogeneous
basis \(\eps,X_2,\ldots,X_n\), and let \(f\) be a nonconstant
homogeneous polynomial of degree \(d\). We reach \(fL\) from \(L\) in
two steps. First, multiplying all basis vectors except \(\eps\) by \(f\)
gives the algebroid \(L^\sharp=S\eps\oplus\bigoplus_{i\geq2}SfX_i\).
It still contains the Euler field, so, as for the hit family above,
wedge multiplication by \(\eps\) contracts its canonical complex.
Second, multiplying \(\eps\) by \(f\) is an elementary modification of
\(L^\sharp\) along the hypersurface \(f=0\), which may be singular. The
third term of the resulting exact sequence is, up to rescaling, the
Koszul complex over \(S/(f)\) of the classes of
\(X_2(f),\ldots,X_n(f)\), and this identifies the cohomology of
\(\BB(fL)\) with Koszul homology (\cref{thm:scalarconcentration}). In
particular,
\[
 H^0\BB(fL)\simeq\bigl(S/(f,X_2(f),\ldots,X_n(f))\bigr)\,\nu,
\]
and if \(f,X_2(f),\ldots,X_n(f)\) is a regular sequence, then
\(\BB(fL)\) has no cohomology in negative degrees. When \(L=D(\A)\) is
the module of logarithmic derivations of a free arrangement \(\A\), the
quotient \(S/(f,X_2(f),\ldots,X_n(f))\) is the Solomon--Terao algebra
of \(\A\) and \(f\) \cite{SolomonTerao,AMMN}.

Finally, we twist
\(\BB(fL)\) by the coefficient \(Q\)-line bundles along \(f=0\) whose
generators imitate the multivalued functions \(f^\lambda\). For \(\lambda\) satisfying the nonresonance conditions of
\cref{prop:twistedscalar}, this does not change the cohomology. Under
the same regularity hypothesis, we obtain explicit jumps at
\(\lambda=-k\) with \(1\leq k<n/d\).

\item \emph{Reflection-group coinvariants.}
Motivated by Dotsenko's question,
we ask which nontrivial irreducible finite complex reflection groups
\(W\subset\mathrm{GL}(V)\) admit a homogeneous \(W\)-invariant free
algebroid \(E\subset\Der S\) of rank \(n\) such that
\[
  H^{<0}\BB(E)=0,
  \quad \text{and} \quad
 H^0\BB(E)\simeq q^n\det(V^*)\otimes\Coinv_W
\]
as graded \(W\)-representations.
Here \(\Coinv_W=S/(S^W_+)S\) is the coinvariant algebra, where
\(S^W_+\) denotes the invariants of positive degree and \((S^W_+)S\) is
the ideal of \(S\) that they generate.
For algebroids \(E=fL\),
where \(f\) is a nonconstant homogeneous invariant
and \(L \subset\Der S\) is a subalgebroid
with a homogeneous invariant basis, we prove
that such a realization exists precisely when the lowest-degree basic
invariant satisfies the Orlik--Solomon Hessian condition
(\cref{thm:commonfactorcriterion}). By Orlik and Solomon \cite{OS},
these are exactly the complexified real reflection groups and the
Shephard groups. In this case the degree-zero cohomology already
forces the vanishing in negative degrees.

For \(G_{32}\), we obtain the algebroid \(f_{12}D(\A_{G_{32}})\), where
\(f_{12}\) is a basic invariant of degree \(12\), although no invariant
free multiarrangement gives the required cohomology. More generally,
the prescribed concentrated cohomology forces \(E\) to have an
invariant basis whose weights are the basic invariant degrees.
In a joint paper with Dotsenko \cite{DV}, we combine this weight
condition with new constructions and obstructions to classify the
exceptional groups admitting such free realizations, and those admitting
realizations by invariant free multiarrangements.

\item \emph{Non-free modules and graded \(Q\)-resolutions.}
If a bracket-closed submodule \(D\subset\Der S\) is not locally free, then it is not the module of sections of a vector bundle.
We can still construct a \(Q\)-manifold
by equipping a free resolution of \(D\) with a compatible homological vector field (see \cite{LGL}).
For \(D\) consisting of
the vector fields tangent to the quadratic cone \(x^2+y^2+z^2=0\), a single
additional even
fiber coordinate \(u\) of degree two suffices.
As we show in \cref{prop:conecanonical}, polynomial
sections of the canonical line bundle of this model have cohomology in degrees two and three, although the exterior chain complex of \(D\) has terms only in
nonpositive degrees.

The extra classes disappear when we replace the polynomial dependence
on the even coordinate \(u\) by the quotient
\(\C[u,u^{-1}]/\C[u]\), which behaves like the space of
distributions supported at \(u=0\). The resulting \emph{supported}
canonical complex of the cone model is acyclic, like the exterior chain
complex of \(D\). Supported complexes are defined for every finite
graded \(Q\)-manifold of this kind, and adding a split contractible pair
of fiber coordinates, one of which is mapped by \(Q\) to the other, does
not change them up to quasi-isomorphism
(\cref{prop:supportedBerezinian}). Their degree-zero cohomology is
always the quotient of top forms by the Lie derivatives along the
vector fields in \(D\), as for free modules
(\cref{prop:supporteddegreezero}). Whether the
cohomology in negative degrees is independent of the resolution remains
an open question.
\end{itemize}

The hit theorems and the cohomology-concentration strategy are due
to Dotsenko \cite{Dotsenko}. Our contributions are the elementary
modifications of \(Q\)-manifolds, the conormal description of the
restriction twists, the computation of connecting homomorphisms that
shows directly that Wood's monomials form a basis, and the applications
proved here. They also include the localization splitting of
\cref{prop:localizationsplit} and the modification exact sequence for
log-symplectic Poisson homology in \cref{prop:poissonmodification}.

\medskip
The paper is organized as follows. In \cref{sec:Q,sec:modifications,sec:algebroidmodifications},
we develop canonical complexes, elementary modifications, and conormal adjunction.
In \cref{sec:arrangements}, we identify their logarithmic
counterparts and prove the restriction formulas, working out the two-variable example explicitly.
Then, in \cref{sec:hit,sec:monomial}, we give \(Q\)-geometric proofs of the hit theorem and its extensions.
In \cref{sec:applications}, independently of
the previous
two sections, we establish the Koszul comparison and its Solomon--Terao and
reflection-group applications,
and we end that section by twisting with coefficient \(Q\)-line bundles
along \(f=0\) and computing the cohomology at explicit resonant
parameters.
In \cref{sec:nonfreeapplications}, we consider nonlinear hypersurfaces,
the cone resolution, and supported canonical coefficients. Finally, in \cref{sec:outlook}, we discuss localization,
a Poisson geometry
application, and open problems.

For readers wishing to compare the two approaches directly, we
provide a dictionary in Appendix~\ref{subsec:dictionary}. There we match
Dotsenko's terminology, including \emph{true degree} and
\emph{monodromy module}, with the corresponding \(Q\)-geometric
constructions, and record the grading and sign conventions needed to
compare the complexes. For completeness and the reader's convenience,
we also reproduce Malyshev's proof of the combinatorial lemma on which
Dotsenko's proof that Wood's monomials form a basis relies. The lemma is
more general than the hit problem requires: it allows arbitrary positive
coefficients in its linear relations, whereas the hit problem uses only
coefficients given by the exponents of the monomials. The proof is
self-contained, and we add nothing new to it, so we place it in
Appendix~\ref{app:malyshevproof}, keeping the lemma and its application
in \cref{sec:hit}.

Readers interested mainly in arrangements may read
\cref{sec:modifications,sec:algebroidmodifications} for their main
statements before proceeding to \cref{sec:arrangements,sec:hit}.
Readers primarily interested in \(Q\)-geometry may proceed from
\cref{sec:Q,sec:modifications,sec:algebroidmodifications} to the Koszul
comparison in \cref{subsec:commonfactor}, then to
\cref{sec:nonfreeapplications,subsec:poisson}.

\subsection*{Acknowledgements}
I am grateful to Vladimir Dotsenko for sharing his preprint with me on a
hunch that I might find his ``curious little text'' of interest, even
without a specific reason in mind. His intuition proved remarkably
accurate: this paper is a direct outgrowth of that reading and subsequent conversations.
I also thank the Beijing Institute for Mathematical Sciences and
Applications for hospitality during the work on the paper.
Parts of this text were edited with the help of the AI
assistant Claude 5.5, which I also used to check computations
and proofs and to search the literature.

\section{\texorpdfstring{$Q$}{Q}-manifolds and canonical line bundles}\label{sec:Q}
We briefly recall the necessary facts about \(Q\)-manifolds. Our setup
rests on two
basic objects: the canonical line bundle of a \(Q\)-manifold, which
becomes a \(Q\)-line bundle via the Lie derivative \(\mathcal L_Q\)
(\cref{subsec:Ber}), and the degree-one \(Q\)-manifold \(E[1]\)
associated with a Lie algebroid \(E\) (\cref{subsec:algebroids}).
Combining them produces the canonical complex \(\BB(E)\) of
\cref{subsec:canonicalcomplex}, which computes the hit quotient
via~\eqref{eq:introhitcanonical}.

Readers mostly interested in multiarrangements may keep in mind the
affine model over \(V=\C^n\). Let \(E\subset\Der S\) be a free
bracket-closed submodule of vector fields. Then the
degree-one \(Q\)-manifold \(E[1]\) amounts to the exterior algebra
\(\Lambda^\bullet_S E^*\) with its Chevalley--Eilenberg differential
\(Q_E\), and a \(Q\)-line bundle on it is a rank-one free module with a
twisted operator \(Q_E+\gamma\). The Berezinian \(\Ber\) is the
supergeometric determinant: for a matrix that does not mix even and odd
coordinates, it is the determinant of the even part divided by the
determinant of the odd part.

\subsection{Conventions and \texorpdfstring{$Q$}{Q}-modules}
We work over \(\C\) and use the basic notions of graded supergeometry
following \cite{DM,VaintrobMorse}. The local constructions in
\cref{sec:Q,sec:modifications,sec:algebroidmodifications} apply over
smooth manifolds, complex manifolds, and smooth complex algebraic
varieties, using complex-valued smooth functions, holomorphic functions,
or regular functions on the base, respectively.\footnote{For the
arrangement and polynomial applications, we later work over affine
space and compute cohomology from global polynomial sections (see
\cref{subsec:logmodules}).}
In the polynomial graded models used for these computations, the
function algebra is locally
\[
 \OO_X|_U\simeq
 \OO_U[u_1,\ldots,u_p]\otimes_{\OO_U}
       \Lambda_{\OO_U}(\xi_1,\ldots,\xi_q)
\]
over an open subset \(U\) of the ordinary base. The \(u_a\) have
positive even degrees, while the \(\xi_i\) have odd degrees, which may be
negative, as in the Koszul examples below. Functions on \(U\) have
degree zero, and dependence on the even fiber coordinates is
polynomial.

We write \(|a|\) for the degree of a homogeneous element
\(a\) and \(\bar a=|a|\bmod2\) for its parity, and we follow the Koszul
sign rule. Morphisms preserve degrees, and derivatives with respect
to odd coordinates are left derivatives. Our main examples are the
graded manifolds \(E[1]\) of vector bundles \(E\to V\), whose
functions are the sections of \(\Lambda^\bullet E^*\), with \(E^*\)
in degree one.
As usual, we identify a vector bundle with its locally free sheaf of
sections, and by an \emph{ideal} of a graded manifold we mean a sheaf
of ideals in its structure sheaf.

A \emph{homological vector field} on a graded manifold \(X\) is an odd
vector field \(Q\) of degree one satisfying \([Q,Q]=2Q^2=0\), and the
pair \((X,Q)\) is called a \emph{\(Q\)-manifold}. A morphism
\(\Phi:(X,Q_X)\to(Y,Q_Y)\) of \(Q\)-manifolds is a morphism satisfying
\[
 Q_X\circ\Phi^*=\Phi^*\circ Q_Y.
\]
A closed subspace \(i:Z\hookrightarrow Y\), cut out by an ideal
\(\II_Z\subset\OO_Y\),
is called a
\emph{\(Q\)-subspace} if \(Q_Y(\II_Z)\subseteq\II_Z\).
In this case \(Q_Y\) descends to a homological
vector field \(Q_Z\) on \(\OO_Z=\OO_Y/\II_Z\), and we also say that
\(Q_Y\) is tangent to \(Z\). When \(Z\) is smooth, we call it a
\emph{\(Q\)-submanifold}. These conventions follow
\cite{DM,VaintrobMorse,VaintrobHVF,Vaintrob}.

A \emph{\(Q\)-module} on \((X,Q)\) is a graded \(\OO_X\)-module
\(\mathcal M\) equipped with a linear map \(\nabla_Q=\nabla_Q^{\mathcal M}\) of degree one satisfying
\begin{equation}\label{eq:Qbundle}
 \nabla_Q(fs)=Q(f)s+(-1)^{\bar f}f\nabla_Qs
\quad \text{and} \quad \nabla_Q^2=0.
\end{equation}
A \emph{\(Q\)-vector bundle} is a locally free \(Q\)-module of finite
rank, and a \emph{\(Q\)-line bundle} is a \(Q\)-vector bundle of rank one.
The same definitions apply on any \(Q\)-subspace. A morphism of \(Q\)-modules is an \(\OO_X\)-linear map
of degree zero that intertwines the operators \(\nabla_Q\).
We write \(H^\bullet(X,\mathcal M)\) for the cohomology of \(\bigl(\Gamma(X,\mathcal M),\nabla_Q\bigr)\).

As a warm-up, consider the de Rham \(Q\)-manifold \(X=T[1]M\) of an
ordinary manifold \(M\), whose functions are the differential forms on
\(M\) and whose homological vector field is \(Q=\dd\). Let
\(\mathcal V\) be a vector bundle on \(M\). Sections of its pullback to
\(T[1]M\) are \(\mathcal V\)-valued differential forms, and an operator
\(\nabla_Q\) as in \eqref{eq:Qbundle} is determined by its values on
sections of \(\mathcal V\), which are \(\mathcal V\)-valued
\(1\)-forms. The first condition in \eqref{eq:Qbundle} says that
\(\nabla_Q\) is a linear connection on \(\mathcal V\), extended to forms
by the Leibniz rule, and the second says that its curvature vanishes. In
other words, a \(Q\)-module structure on the pullback of \(\mathcal V\),
with generators in degree zero, is the same as a flat connection on
\(\mathcal V\). More generally, for \(X=E[1]\), a \(Q\)-module structure
on the pullback of a vector bundle on the base, with generators in
degree zero, is the same as a representation of the Lie algebroid \(E\)
(\cref{subsec:algebroids}).

Tensor products and duals of \(Q\)-modules are also \(Q\)-modules with
\[
 \nabla_Q(s\otimes t):=\nabla_Qs\otimes t+(-1)^{\bar s}s\otimes\nabla_Qt,
\quad \text{and} \quad
 (\nabla_Q\ell)(s):=Q(\ell(s))-(-1)^{\bar\ell}\ell(\nabla_Qs),
\]
and the pullback \(\Phi^*\mathcal M\) along a \(Q\)-morphism
\(\Phi:X\to Y\)
has a unique \(Q\)-structure satisfying
\(\nabla_{Q_X}(\Phi^*s)=\Phi^*(\nabla_{Q_Y}s)\).

If \(u\) is a homogeneous local generator of a \(Q\)-line bundle \(L\),
then \(\nabla_Qu=\gamma_u u\) for a unique function \(\gamma_u\in\OO_X^1\),
which we call the \emph{connection function}
in the generator \(u\). The name comes from the de Rham example above:
on \(X=T[1]M\), a flat connection \(\nabla\) on a line bundle with
local frame \(u\) satisfies \(\nabla u=\gamma_uu\), where \(\gamma_u\)
is the connection \(1\)-form in this frame. On \(X=E[1]\), functions of degree one are
sections of \(E^*\), so in this case \(\gamma_u\) is an algebroid
\(1\)-form (see \cref{subsec:algebroids}). Because \(\gamma_u\) is odd,
\((-1)^{\bar f}f\gamma_u=\gamma_uf\) for every homogeneous function
\(f\). The condition \(\nabla_Q^2=0\) and a change of generator by an
invertible function \(v\) of degree zero take the form
\begin{equation}\label{eq:lineconnection}
 Q\gamma_u=0,\qquad
 \nabla_Q(fu)=(Qf+\gamma_u f)u,\qquad
 \gamma_{vu}=\gamma_u+v^{-1}Qv.
\end{equation}

\subsection{Berezinians and canonical line bundles}\label{subsec:Ber}
On a smooth variety \(V\) of dimension \(n\), the canonical bundle
\(\omega_V=\det T^*V=\Omega_V^n\) is the dualizing line bundle of Serre
duality. In supergeometry, the determinant is replaced by the
\emph{Berezinian} (superdeterminant), defined for an invertible even
supermatrix by
\begin{equation}\label{eq:Berblock}
 \Ber\begin{pmatrix}A&B\\ C&D\end{pmatrix}
   =\det(A-BD^{-1}C)\det(D)^{-1},
\end{equation}
where the rows and columns of \(A\) correspond to the even coordinates
and those of \(D\) to the odd ones. In particular, when \(B=0\) or
\(C=0\), the Berezinian is \(\det A/\det D\): the odd coordinates
contribute the inverse of a determinant. For a graded vector bundle
\(\mathcal E\) of rank \(p|q\) (that is, with \(p\) even and \(q\) odd
local generators), the local generators of the line bundle
\(\Ber(\mathcal E)\) transform by the Berezinians of the transition
matrices of \(\mathcal E\). A generator of \(\Ber(\mathcal E)\) built
from a homogeneous local frame of \(\mathcal E\) has parity \(q\bmod2\)
and degree equal to the sum of the degrees of the even frame elements
minus the sum of the degrees of the odd ones.

The \emph{canonical line bundle} of a graded manifold \(X\) is the
Berezinian of its cotangent bundle, \(\KK_X=\Ber(T^*X)\). It plays the
role of the dualizing line bundle in super Serre duality (see
\cite{OgievetskiiPenkov} and \cite[Prop.~3.35]{BHP}). Under a change of
local coordinates \((x,\xi)\mapsto(x',\xi')\), where \(x\) are even and
\(\xi\) are odd, the coordinate generator \(\beta=D(x,\xi)\) of
\(\KK_X\) transforms by the Berezinian of the Jacobian matrix:
\[
 D(x',\xi')=
 \Ber\!\left(\frac{\partial(x',\xi')}{\partial(x,\xi)}\right)
 D(x,\xi).
\]
Its degree is the sum of the degrees of the even coordinates minus the
sum of the degrees of the odd coordinates. A \emph{volume form} on
\(X\) is a homogeneous nowhere-vanishing section of \(\KK_X\).

As in the classical case, a volume form allows us to define the
divergence of a vector field. Recall that on an ordinary manifold with
a volume form \(\nu\), the divergence of a vector field \(v\) is the
function \(\operatorname{div}_\nu v\) such that
\(\mathcal L_v\nu=(\operatorname{div}_\nu v)\nu\). For
\(\nu=\dd x^1\wedge\cdots\wedge\dd x^n\), it is
\(\sum_a\partial_{x^a}(vx^a)\). Similarly, the \emph{divergence} of a
vector field \(Q\) on a graded manifold \(X\) with respect to a volume
form \(\beta\) is the function \(\operatorname{div}_\beta Q\) defined by
\[
 \mathcal L_Q\beta=(\operatorname{div}_\beta Q)\beta.
\]
If \(Q\) is a homological vector field, then
\(2\mathcal L_Q^2=\mathcal L_{[Q,Q]}=0\). Hence Lie differentiation makes
\(\KK_X\) a \(Q\)-line bundle, with \(\nabla_Q^{\KK_X}=\mathcal L_Q\)
(see \cite[\S5]{Vaintrob}), and \(\operatorname{div}_\beta Q\) is its
connection function in the generator \(\beta\).\footnote{Replacing a global volume
form \(\beta\) by \(e^h\beta\), where \(h\) is a function of degree
zero, changes \(\operatorname{div}_\beta Q\) by the coboundary \(Qh\)
(see \eqref{eq:lineconnection}). When all changes of volume form are of
this kind, the cohomology class of \(\operatorname{div}_\beta Q\) is the
\emph{modular class} of the \(Q\)-manifold (see \cite{KSW,Bruce}).}

In the coordinate volume form \(\beta=D(x,\xi)\), the divergence of an odd
vector field \(Q\) is given by the same formula as in the classical
case:
\begin{equation}\label{eq:BerD}
 \operatorname{div}_{\beta}Q
  =\sum_a\partial_{x^a}(Qx^a)+\sum_i\partial_{\xi^i}(Q\xi^i),
 \qquad
 \mathcal L_Q(f\beta)=(Qf+(\operatorname{div}_{\beta}Q)f)\beta.
\end{equation}
For example, the de Rham differential \(Q=\sum_a\xi^a\partial_{x^a}\) on
the odd tangent bundle \(T[1]V\), where \(\xi^a=\dd x^a\), has zero
divergence, so the coordinate volume form of \(T[1]V\) is
\(Q\)-invariant.

The canonical line bundle of \(E[1]\) has a simple description. Let
\(E\to V\) be a vector bundle of rank \(r\), and let \(\pi:E[1]\to V\)
be the projection. Choose local coordinates \(x^a\) on \(V\), a local
frame \(e_1,\ldots,e_r\) of \(E\), and the dual odd coordinates
\(\xi^1,\ldots,\xi^r\) on \(E[1]\). If the frame is replaced by
\(e'_i=\sum_je_jg_{ji}\) for an invertible matrix \(g=(g_{ij})\) of
functions on \(V\), then the odd coordinates change by the inverse
matrix, \(\xi'=g^{-1}\xi\). Since the coordinates \(x^a\) do not change,
formula \eqref{eq:Berblock} gives the Berezinian \(\det(g^{-1})^{-1}=\det g\)
for this change of coordinates. Thus \(D(x,\xi)\) transforms under changes
of frame in the same way as \(e_1\wedge\cdots\wedge e_r\), and under
changes of the coordinates \(x^a\) in the same way as
\(\dd x^1\wedge\cdots\wedge\dd x^n\). This gives a canonical
isomorphism of line bundles
\begin{equation}\label{eq:underlyingBer}
 \KK_{E[1]}\simeq\pi^*(\det E\otimes_{\OO_V}\omega_V),
 \qquad D(x,\xi)\longmapsto
 (e_1\wedge\cdots\wedge e_r)\otimes\dd x^1\wedge\cdots\wedge\dd x^n,
\end{equation}
where the displayed generators have degree \(-r\) and parity
\(r\bmod2\).

For a morphism \(J:X\to Y\) of graded manifolds, the
\emph{relative canonical bundle} is the line bundle on \(X\) defined by
\begin{equation}\label{eq:relativeBer}
 \KK_{X/Y}=\KK_X\otimes_{\OO_X}(J^*\KK_Y)^\vee,
\end{equation}
analogously with \(\omega_{X/Y}=\omega_X\otimes(J^*\omega_Y)^\vee\) for
ordinary manifolds. If \(J:(X,Q_X)\to(Y,Q_Y)\) is a \(Q\)-morphism,
then \(\KK_{X/Y}\) is a \(Q_X\)-line bundle whose connection function in the
relative generator \(\delta=\beta_X\otimes(J^*\beta_Y)^\vee\) is the
relative divergence
\(\operatorname{div}_{\beta_X}Q_X-J^*(\operatorname{div}_{\beta_Y}Q_Y)\).

\subsection{Lie algebroids and degree-one \texorpdfstring{$Q$}{Q}-manifolds}\label{subsec:algebroids}
Brackets of vector fields enter the supergeometric setup above through
Lie algebroids, which correspond to degree-one \(Q\)-manifolds.

A \emph{Lie algebroid} on a vector bundle \(E\to V\) consists of a
\(\C\)-bilinear Lie bracket on the sheaf of local sections of \(E\) and
a bundle map \(\rho:E\to TV\), called the \emph{anchor}, satisfying
\[
 [X,fY]=f[X,Y]+\rho(X)(f)Y,
 \qquad \rho([X,Y])=[\rho(X),\rho(Y)].
\]
Here the identities hold on every open subset of \(V\), for local
sections \(X,Y\) of \(E\) and local functions \(f\). The associated
split graded manifold \(E[1]\) has structure sheaf
\(\OO_{E[1]}=\Lambda^\bullet E^*\), with \(\Lambda^kE^*\) in degree
\(k\).

\begin{proposition}[\cite{Vaintrob}]\label{prop:Vaintrob}
Lie algebroid structures on a vector bundle \(E\to V\) are in natural
bijection with homological vector fields \(Q_E\) of degree one on
\(E[1]\).
\end{proposition}
\begin{proof}
In local coordinates \(x^a\) on \(V\) and a local frame \(e_i\) of \(E\)
with dual degree-one coordinates \(\xi^i\) on \(E[1]\), write
\(\rho(e_i)=\sum_a\rho_i^a\partial_{x^a}\) and
\([e_i,e_j]=\sum_kc_{ij}^ke_k\). The corresponding degree-one vector
field on \(E[1]\) is
\begin{equation}\label{eq:algebroidQ}
 Q_E=\sum_{i,a}\rho_i^a\xi^i\partial_{x^a}
      -\frac12\sum_{i,j,k}c_{ij}^k\xi^i\xi^j\partial_{\xi^k},
\end{equation}
which is defined invariantly on degree-zero and degree-one generators
\(f\in\OO_V\) and \(\alpha\in E^*\) by the Chevalley--Eilenberg formulas
\begin{equation}\label{eq:coordinatefreeQ}
 (Q_Ef)(X)=\rho(X)f,\qquad
 (Q_E\alpha)(X,Y)=
 \rho(X)\alpha(Y)-\rho(Y)\alpha(X)-\alpha([X,Y]).
\end{equation}
The condition \(Q_E^2f=0\) on base functions is equivalent to
\(\rho([X,Y])=[\rho(X),\rho(Y)]\), and once this holds, \(Q_E^2\alpha=0\)
on \(E^*\) is equivalent to the Jacobi identity for \([\cdot,\cdot]\).
Conversely, every degree-one derivation of \(\Lambda^\bullet E^*\) has
the local form \eqref{eq:algebroidQ}, and the Leibniz rule for \(Q_E\)
recovers the algebroid Leibniz rule.
\end{proof}

Under \cref{prop:Vaintrob}, a vector bundle morphism \(E\to F\) covering
a map of bases is a Lie algebroid morphism if and only if the induced
map \(E[1]\to F[1]\) is a \(Q\)-morphism (see \cite[\S3]{Vaintrob}).
For a morphism over the identity of \(V\), this means that it
intertwines anchors and brackets.

Now let \(L\to V\) be an ordinary vector bundle, placed in degree zero.
For the projection \(\pi:E[1]\to V\), a \(Q_E\)-module structure of
degree one on \(\pi^*L\) has, on pullbacks of base sections, the
fiber-linear form
\[
 \nabla_{Q_E}^{\pi^*L}(\pi^*s)
     =\sum_i\xi^i\pi^*(\nabla_{e_i}s).
\]
The \(Q\)-module identities \eqref{eq:Qbundle} are equivalent to
\[
 \nabla_{fX}s=f\nabla_Xs,\qquad
 \nabla_X(fs)=\rho(X)(f)s+f\nabla_Xs,\qquad
 [\nabla_X,\nabla_Y]=\nabla_{[X,Y]},
\]
for local functions \(f\) and local sections \(X,Y\) of \(E\) and \(s\)
of \(L\). We call such an operator \(\nabla\) a \emph{representation} of
\(E\) on \(L\) (see \cite[\S4]{Vaintrob}). Extending this fiber-linear
expression to
\(\Gamma(E[1],\pi^*L)=\Gamma(V,\Lambda^\bullet E^*\otimes_{\OO_V}L)\)
by \eqref{eq:Qbundle} gives the Chevalley--Eilenberg cochain complex of
\(E\) with coefficients in \(L\) (see \cite[\S\S4--5]{Vaintrob}).

\subsection{The canonical complex and Lie algebroid homology}\label{subsec:canonicalcomplex}
Combining the canonical line bundle with the \(Q\)-manifold \(E[1]\)
gives the canonical complex of a Lie algebroid, which computes Lie
algebroid homology.

Let \(E\to V\) be a Lie algebroid of rank \(r\). For a \(Q_E\)-line
bundle \(L\) on \(E[1]\), we define its \emph{canonical complex} by
\[
 \BB(E;L)=\Gamma\left(E[1],
       \KK_{E[1]}\otimes_{\OO_{E[1]}}L\right),
 \qquad \BB(E)=\BB(E;\OO_{E[1]}),
\]
with the tensor-product differential induced by \(\mathcal L_{Q_E}\) and
\(\nabla_{Q_E}^L\). Under \eqref{eq:underlyingBer}, a local frame
\(e_1,\ldots,e_r\) of \(E\) and a local top form \(\nu\) on \(V\)
determine the local generator
\(\beta=(e_1\wedge\cdots\wedge e_r)\otimes\nu\) of \(\KK_{E[1]}\) in
degree \(-r\). Substituting \eqref{eq:algebroidQ} into the divergence
formula \eqref{eq:BerD} gives
\begin{equation}\label{eq:Bercoefficient}
 \nabla_{Q_E}^{\KK_{E[1]}}\beta=\gamma_E\beta,
 \qquad
 \gamma_E=\sum_i\left(\operatorname{div}_{\nu}\rho(e_i)
                   +\sum_j c_{ij}^{j}\right)\xi^i.
\end{equation}
Since \(\gamma_E\) is linear in the odd coordinates, it defines a
representation of \(E\) on \(\det E\otimes_{\OO_V}\omega_V\)
(see \cref{subsec:algebroids}).\footnote{This is the canonical
representation used by Evens, Lu, and Weinstein \cite{ELW} to define
the modular class of a Lie algebroid. We write it out in
\eqref{eq:canonicalaction}.}
In the untwisted case \(L=\OO_{E[1]}\), contracting \(\Lambda^kE^*\)
with \(\det E=\Lambda^rE\) identifies the graded components of
\(\BB(E)\) in degrees \(-r,\ldots,0\) with exterior powers of \(E\)
tensored with top forms:
\begin{equation}\label{eq:canonicalcomplex}
 \BB^{-p}(E)=\Gamma\left(V,
       \Lambda^pE\otimes_{\OO_V}\omega_V\right),
 \qquad 0\leq p\leq r.
\end{equation}
For the hit algebroid \(E_n\), these are the terms of the complex
\eqref{eq:hit_complex} in the Introduction. Let us fix the signs in this identification so that interior contraction
matches exterior multiplication. For
\(\eta=\alpha_1\wedge\cdots\wedge\alpha_k\in\Lambda^kE^*\) with \(k=r-p\),
set \(\iota_\eta=\iota_{\alpha_k}\cdots\iota_{\alpha_1}\) on
\(\Lambda^rE\) and define
\begin{equation}\label{eq:exteriorduality}
 \eta(\mu\otimes\nu)\longmapsto
 (-1)^{\binom r2+\binom k2}\iota_\eta\mu\otimes\nu.
\end{equation}
With this sign, the map intertwines interior contraction \(\iota_X\)
on \(\KK_{E[1]}\), defined by \(\iota_X(\eta\beta)=(\iota_X\eta)\beta\),
with left exterior multiplication \(h_X=X\wedge-\) on
\(\BB^{-\bullet}(E)\).

Under \eqref{eq:exteriorduality}, the commutator
\([\nabla_{Q_E}^{\KK_{E[1]}},\iota_X]\) becomes the Lie derivative
\(\mathcal L_X\), which acts by \([X,-]\) on \(\Lambda^\bullet E\) and
by \(\mathcal L_{\rho(X)}\) on \(\omega_V\):
\begin{equation}\label{eq:Cartan}
 \partial h_X+h_X\partial=\mathcal L_X.
\end{equation}
Applying \eqref{eq:Cartan} inductively to
\(h_{X_1}\cdots h_{X_p}\sigma=X_1\wedge\cdots\wedge X_p\otimes\sigma\)
and using \([\mathcal L_X,h_Y]=h_{[X,Y]}\) gives the explicit
differential \(\partial:\BB^{-p}(E)\to\BB^{-p+1}(E)\):
\begin{align}\label{eq:boundary}
 \partial(X_1\wedge\cdots\wedge X_p\otimes\sigma)
 ={}&\sum_{i=1}^p(-1)^{i+1}
 X_1\wedge\cdots\widehat X_i\cdots\wedge X_p
           \otimes\mathcal L_{\rho(X_i)}\sigma\notag\\
 &+\sum_{1\leq i<j\leq p}(-1)^{i+j+1}[X_i,X_j]\wedge
 X_1\wedge\cdots\widehat X_i\cdots\widehat X_j\cdots\wedge X_p
           \otimes\sigma.
\end{align}
In particular, in degree zero on an affine algebraic base \(V\),
\begin{equation}\label{eq:zerocohom}
 H^0\BB(E)=\Gamma(V,\omega_V)\Big/
 \operatorname{span}_{\C}
 \{\mathcal L_{\rho(X)}\sigma:
       X\in\Gamma(V,E),\ \sigma\in\Gamma(V,\omega_V)\}.
\end{equation}

\begin{example}\label{ex:rankone}
Let us compare the two cohomologies in rank one. Over the affine line
with coordinate \(z\), put \(S=\C[z]\) and let \(E=Se\) have anchor
\(\rho(e)=z^c\partial_z\), where \(c\geq1\) is an integer. If \(\xi\)
is the odd coordinate dual to \(e\), then
\[
 \Gamma(E[1],\OO_{E[1]})=S\otimes\Lambda(\xi),\qquad
 Q=z^c\xi\partial_z.
\]
The cohomology of functions is
\[
 H^0(E[1],\OO_{E[1]})=\C,\qquad
 H^1(E[1],\OO_{E[1]})=(S/(z^c))\xi.
\]
The canonical generator \(\beta=D(z,\xi)\), corresponding to
\(e\otimes\dd z\), has degree \(-1\), and
\[
 \mathcal L_Q\beta=c z^{c-1}\xi\beta.
\]
Thus the canonical complex is
\[
 S(e\otimes\dd z)\longrightarrow S\,\dd z,\qquad
 h(e\otimes\dd z)\longmapsto
 \bigl(z^ch'+c z^{c-1}h\bigr)\,\dd z=(z^ch)'\,\dd z.
\]
Its differential is \(\C\)-linear but not \(S\)-linear, and its
cohomology is
\[
 H^{-1}\BB(E)=0,\qquad
 H^0\BB(E)=(S/(z^{c-1}))\,\dd z.
\]
In particular, the canonical complex is acyclic for \(c=1\), while
for \(c=2\) its degree-zero cohomology is generated by \([\dd z]\).
\end{example}

\begin{example}
Two basic families of complexes fit directly into this framework.
\begin{enumerate}[label=(\arabic*)]
\item \emph{De Rham and twisted de Rham complexes.} For \(E=TV\), the
homological vector field \(Q=\sum_a\xi^a\partial_{x^a}\) on \(T[1]V\)
is the de Rham differential \(\dd\) on \(\OO_{T[1]V}=\Omega^\bullet(V)\).
The coordinate volume form \(\beta=D(x,\xi)\) of \(\KK_{T[1]V}\) is
globally defined and \(Q\)-invariant (\(\operatorname{div}_\beta Q=0\)),
so \(\BB(TV)\) is the de Rham complex shifted in degree by \(-\dim V\).
Equivalently, under \eqref{eq:exteriorduality}, it is the complex of
multivector fields with the divergence differential. Any closed \(1\)-form
\(\theta\in\Omega^1(V)\) defines a \(Q\)-line bundle structure
\(\dd+\theta\wedge\) on the trivial line bundle over \(T[1]V\),
recovering the twisted de Rham complex. More generally, any
\(Q_E\)-closed element \(\gamma\in\Gamma(V,E^*)\) on a Lie algebroid
\(E\) defines a \(Q_E\)-line bundle structure \(Q_E+\gamma\) on the
trivial even line bundle over \(E[1]\), corresponding to the
representation \(\nabla_X=\rho(X)+\gamma(X)\) of \(E\) on \(\OO_V\).
\item \emph{Koszul complexes.} If \(f_1,\ldots,f_s\) are regular
functions on an ordinary base \(V\), let \(Y=V\times\C^s[-1]\) have odd
coordinates \(\psi_1,\ldots,\psi_s\) of degree \(-1\) equipped with
\(Q=\sum_{i=1}^s f_i\partial_{\psi_i}\). Then \((\OO_Y,Q)\) is the
homological Koszul complex of \(f_1,\ldots,f_s\) in degrees
\(-s,\ldots,0\).
\end{enumerate}
\end{example}

\section{Elementary modifications of
\texorpdfstring{$Q$}{Q}-manifolds}\label{sec:modifications}
The deletion--restriction sequence for multiarrangements and the Koszul
comparison theorem both come from one construction, the elementary
modification of a \(Q\)-manifold, which we define in this section. Our
main structural result, \cref{thm:supermodification}, identifies the
pushforward of its relative canonical line bundle with the ideal
of its center.

The model is the affine modification construction from commutative
algebra (see \cite{KZ,DuboulozMod}). Given a ring \(R\), a
non-zero-divisor \(t\in R\), and an ideal \(I\) containing \(t\), the
\emph{affine modification} algebra \(R[I/t]\subseteq R[t^{-1}]\) is
generated over \(R\) by the fractions \(a/t\) with \(a\in I\).
Geometrically, it is the affine chart of the blow-up of the subscheme
\(V(I)\) on which \(t\) generates the pullback of \(I\). For instance,
for \(R=\C[t,y]\) and \(I=(t,y)\), we get \(R[I/t]=\C[t,\tilde y]\) with
\(y=t\tilde y\). The corresponding map of planes is not finite, since it
contracts the line \(t=0\) to the origin, and it pulls back
\(\dd t\wedge\dd y\) to \(t\,\dd t\wedge\dd\tilde y\).

We apply the same construction when the generator divided by \(t\) is
an odd coordinate \(\eta=t\xi\). Two things change, both in our favor.
Since \(\xi^2=0\), the new algebra is generated by \(1\) and \(\xi\) as
a module over the old one, so the modification is finite. Since odd
coordinates contribute the inverse of a determinant to the Berezinian,
the coordinate volume forms are related by the factor \(t^{-1}\) rather
than \(t\). As a result, the relative canonical line bundle of the
modification is the ideal of a divisor on the modified manifold,
and its pushforward is the ideal of the center. A simple example
to keep in mind is \cref{ex:Koszulmod}, where the modification removes a
common factor from a one-variable Koszul differential.

\subsection{The modification algebra}
Let \(Y\) be a graded manifold. An \emph{effective Cartier divisor}
\(H\subset Y\) is a closed subspace whose ideal is locally
generated by a non-zero-divisor \(t\) of degree zero, called a
\emph{local equation} of \(H\). Such a \(t\) is even, and there are no odd
Cartier divisors, because odd functions square to zero. We do not
assume that \(H\) is smooth or reduced: in
\cref{thm:scalarconcentration}, \(t=f\) is an arbitrary nonconstant
homogeneous polynomial.

To divide by \(t\), we need functions with poles along \(H\). We write
\(\OO_Y(*H)\) for the sheaf of such functions. It is locally equal to
the localization \(\OO_Y[t^{-1}]\), where \(t\) is a local equation of
\(H\), and this localization does not depend on the choice of \(t\),
because two local equations differ by an invertible factor. For
example, if \(Y\) is the affine line with coordinate \(z\) and \(H\) is
the origin, then \(\OO_Y(*H)\) consists of the Laurent polynomials
\(\C[z,z^{-1}]\).

We can divide an odd coordinate by \(t\) when \(H\) and the future
center \(Z\) are in the following position.

\begin{definition}\label{def:admissiblemodification}
Let \(H\subset Y\) be an effective Cartier divisor, and let
\(Z\subset Y\) be a closed subspace with ideal \(\II_Z\). The pair
\((H,Z)\) is \emph{admissible} if, near every point, \(Z\) is cut out by
a local equation \(t\) of \(H\) and one odd coordinate \(\eta\) that
does not appear in \(t\). In other words, \(Y\) is covered by open sets
\(U\) on which
\begin{equation}\label{eq:modificationchart}
 \OO_Y|_U=B\otimes_{\C}\Lambda(\eta),
 \qquad \II_Z|_U=(t,\eta),\qquad t\in B,
\end{equation}
where \(B\) consists of the functions of the other coordinates.
\end{definition}

Thus \(Z\subset H\), and \(Z\) is cut out of \(H\) by a single odd
coordinate. For example, in \cref{ex:Koszulmod} below, \(Y=V\times\C[-1]\)
is an ordinary variety \(V\) with one odd coordinate \(\eta\),
\(H=\{t=0\}\) is a hypersurface in \(V\), and \(Z=\{t=\eta=0\}\). In
our main examples, \(Y=E'[1]\) is the \(Q\)-manifold of a Lie
algebroid, and \(\eta\) is the odd coordinate dual to one vector of a
local frame of \(E'\) (see \cref{sec:algebroidmodifications}).

Given an admissible pair \((H,Z)\), let \(\mathscr A_{H,Z}\) be the
sheaf of subalgebras of \(\OO_Y(*H)\) generated over \(\OO_Y\) by the
fractions \(a/t\), where \(t\) is a local equation of \(H\) and
\(a\in\II_Z\):
\begin{equation}\label{eq:affinemodificationalgebra}
 \mathscr A_{H,Z}=\OO_Y[\II_Z/t]\subseteq\OO_Y(*H).
\end{equation}
It does not depend on the choice of \(t\), since \(a/(vt)=(v^{-1}a)/t\)
for an invertible function \(v\). This is the super analogue of the
affine modification algebra \(R[I/t]\) recalled above.

\begin{proposition}\label{prop:modificationexistence}
For an admissible pair \((H,Z)\), the sheaf \(\mathscr A_{H,Z}\) is the
structure sheaf of a graded manifold \(X\) with the same base as \(Y\).
The inclusion \(\OO_Y\hookrightarrow\mathscr A_{H,Z}\) defines a
morphism \(J:X\to Y\), which is an isomorphism over \(Y\setminus H\)
and is given in every chart \eqref{eq:modificationchart} by
\begin{equation}\label{eq:modificationcoordinates}
 \OO_X|_U=B\otimes_{\C}\Lambda(\xi),
 \qquad J^*\eta=t\xi,
 \qquad J^*|_B=\operatorname{id}_B.
\end{equation}
The coordinate \(\xi\) has the same degree as \(\eta\), and if the data
are homogeneous for a weight grading, then \(\wt\xi=\wt\eta-\wt t\).
\end{proposition}
\begin{proof}
On a chart \(U\) as in \eqref{eq:modificationchart}, the fractions
\(a/t\) with \(a\in\II_Z\) are the elements \(b+b'\eta/t\) with
\(b,b'\in B\), so \(\mathscr A_{H,Z}|_U=B\oplus B\,\eta/t\). The
homomorphism \(B\otimes_\C\Lambda(\xi)\to\OO_Y[t^{-1}]\) sending
\(\xi\mapsto\eta/t\) is therefore onto \(\mathscr A_{H,Z}|_U\), and it is
injective because \(t\) is a non-zero-divisor in \(B\). This proves
\eqref{eq:modificationcoordinates}. Since \(\mathscr A_{H,Z}\) is
defined globally inside \(\OO_Y(*H)\), these local descriptions need no
gluing. Over \(Y\setminus H\), the function \(t\) is invertible and
\(\mathscr A_{H,Z}=\OO_Y\).
\end{proof}

We call \(J:X\to Y\) the \emph{elementary modification} of \(Y\) along
\((H,Z)\), and \(Z\) its \emph{center}. It divides one odd coordinate by
\(t\). For the \(Q\)-manifolds of Lie algebroids, it is induced by the
classical elementary modification of the underlying vector bundle
(\cref{prop:compatiblemodification}), which explains the name. As for
a blow-up, the pullback of the center ideal is principal: by
\eqref{eq:modificationcoordinates},
\(\II_Z\OO_X=(t,t\xi)=t\OO_X\), so \(J^{-1}(Z)\) is the effective
Cartier divisor \(H_X=J^{-1}(H)\) of \(X\).

\subsection{Lifting the homological vector field}\label{subsec:Qlift}
For elementary modifications to be useful in \(Q\)-geometry, the
homological vector field must lift to the modified manifold. It does,
uniquely, whenever the center is a \(Q\)-subspace.

\begin{proposition}\label{prop:Qlift}
Let \((Y,Q_Y)\) be a \(Q\)-manifold and let \((H,Z)\) be an admissible
pair such that \(Z\) is a \(Q\)-subspace, that is,
\(Q_Y(\II_Z)\subseteq\II_Z\). Then there is a unique homological vector
field \(Q_X\) on \(X\) such that \(J:(X,Q_X)\to(Y,Q_Y)\) is a
\(Q\)-morphism.
\end{proposition}
\begin{proof}
The derivation \(Q_Y\) extends uniquely to the localization
\(\OO_Y(*H)\) by the quotient rule. Since \(t\) is even, the quotient rule gives, for every
homogeneous \(a\in\II_Z\),
\begin{equation}\label{eq:Qfraction}
 Q_X(a/t)=\frac{Q_Ya}{t}-\frac{Q_Yt}{t}\frac at.
\end{equation}
Because \(t\in\II_Z\) and \(Q_Y(\II_Z)\subseteq\II_Z\), both
\(Q_Ya/t\) and \(Q_Yt/t\) belong to \(\II_Z/t\subset\mathscr A_{H,Z}\), so the extended derivation preserves
\(\OO_X=\mathscr A_{H,Z}\). It has degree one, and its square vanishes on
\(\OO_X\) because it vanishes on \(\OO_Y(*H)\). Uniqueness follows from
the injectivity of \(\OO_X\hookrightarrow\OO_Y(*H)\).
\end{proof}

The condition \(Q_Yt\in\II_Z=(t,\eta)\) does not require
\(Q_Yt\in(t)\), so the divisor \(H\) need not be preserved by \(Q_Y\).
Its preimage \(H_X\), however, is always preserved by \(Q_X\), since
\(Q_Xt=J^*(Q_Yt)\in\II_Z\OO_X=t\OO_X\).

Divisors of this kind play a central role below. We call an effective
Cartier divisor \(D\) on a \(Q\)-manifold \((X,Q)\) a
\emph{\(Q\)-divisor}\footnote{Here \(Q\) refers to the homological vector
field. Divisors with rational coefficients (\(\Q\)-divisors) do not occur
in this paper, so this should cause no confusion.} if its ideal is
preserved by \(Q\), that is,
if every local equation \(t\) of \(D\) satisfies \(Qt=\theta_tt\) for a
function \(\theta_t\) of degree one, which is unique because \(t\) is a
non-zero-divisor. Applying \(Q\) to this identity gives
\(0=(Q\theta_t)t-\theta_t\theta_tt=(Q\theta_t)t\), so \(\theta_t\) is
\(Q\)-closed. By \eqref{eq:lineconnection}, the ideal \(t\OO_X\)
of a \(Q\)-divisor is therefore a \(Q\)-line bundle, with
connection function \(\theta_t\) in the generator \(t\). Replacing \(t\) by
\(vt\) changes \(\theta_t\) by \(v^{-1}Qv\).

Every hyperplane of a
multiarrangement defines a \(Q\)-divisor on the
\(Q\)-manifold of its logarithmic algebroid. In
\cref{sec:arrangements}, we will see that the canonical line bundle of
this \(Q\)-manifold, Dotsenko's coefficient line bundles, and the
conormal Berezinian of a restriction are all \(Q\)-line bundles of such
divisors or of formal linear combinations of them.

\subsection{The relative canonical line bundle and the modification sequence}
The exact sequences that drive our cohomological arguments come from
comparing the canonical line bundles of \(X\) and \(Y\). For any
\(Q_X\)-module \(\mathcal N\), the pushforward \(J_*\mathcal N\) is an
\(\OO_Y\)-module via \(f\cdot s=(J^*f)s\), and the pushforward of
\(\nabla_{Q_X}\) makes it a \(Q_Y\)-module.

In a chart \eqref{eq:modificationcoordinates}, let \(\beta_Y\) and
\(\beta_X\) be coordinate volume forms of \(Y\) and \(X\) built from
the same coordinates of \(B\). Since \(J^*\) is the identity on \(B\)
and \(J^*\eta=t\xi\), its Jacobian has Berezinian \(t^{-1}\) on the
isomorphism locus \(X\setminus J^{-1}(H)\). Under the induced
identification \(J^*\KK_Y\simeq\KK_X\) there, we therefore have
\(J^*\beta_Y=t^{-1}\beta_X\). Hence the relative generator
\(\delta=\beta_X\otimes(J^*\beta_Y)^\vee\) corresponds
to the function \(t\), which has no poles and extends across
\(J^{-1}(H)\).

\begin{theorem}\label{thm:supermodification}
Let \(J:X\to Y\) be the elementary modification along an admissible
pair \((H,Z)\) such that \(Z\) is a \(Q\)-subspace of \((Y,Q_Y)\), and
equip \(X\) with the homological vector field \(Q_X\) of
\cref{prop:Qlift}.
\begin{enumerate}[label=\textup{(\alph*)}]
\item The relative canonical line bundle \(\KK_{X/Y}\) is isomorphic, as
a \(Q_X\)-line bundle, to the ideal \(t\OO_X\) of the
\(Q_X\)-divisor \(H_X=J^{-1}(H)\), with \(\delta\mapsto t\).
In particular, its connection function in the generator \(\delta\) is
\(Q_Xt/t\).
\item There is a canonical injective morphism of \(Q_Y\)-modules
\begin{equation}\label{eq:relativetrace}
 \tau_J:J_*\KK_{X/Y}\longrightarrow\OO_Y,
 \qquad \im\tau_J=\II_Z.
\end{equation}
\item For every \(Q_Y\)-vector bundle \(\mathcal M\), there is a
canonical short exact sequence of \(Q_Y\)-modules, functorial in
\(\mathcal M\),
\begin{equation}\label{eq:supermoduleexact}
 0\longrightarrow
 J_*\bigl(\KK_{X/Y}\otimes_{\OO_X}J^*\mathcal M\bigr)
 \xrightarrow{\ \tau_J^{\mathcal M}\ }\mathcal M
 \longrightarrow i_*i^*\mathcal M\longrightarrow0,
\end{equation}
where \(i:Z\hookrightarrow Y\) is the inclusion of the center. In the
algebraic setting, if the base of \(Y\) is affine, the sequence remains
exact on global sections.
\end{enumerate}
\end{theorem}
\begin{proof}
(a) Over \(X\setminus H_X\), where \(J\) is an isomorphism of
\(Q\)-manifolds, the trivialization \(\delta\mapsto t\) is an
isomorphism of \(Q_X\)-line bundles, because Lie differentiation is
natural under isomorphisms. Since \(t\) is a non-zero-divisor on \(X\)
and \(\KK_{X/Y}\) is locally free, localization at \(t\) is injective
on both \(\KK_{X/Y}\) and \(\OO_X\). Hence the local maps
\(\delta\mapsto t\) agree on overlaps, glue to an injective
\(\OO_X\)-linear map \(\KK_{X/Y}\to\OO_X\) with image \(t\OO_X\), and
intertwine the operators everywhere. The last statement follows from
\eqref{eq:lineconnection}.

(b) Every local section of \(J_*\KK_{X/Y}\) on a chart \(U\) can be
written uniquely as \((h_0+h_1\xi)\delta\) with \(h_0,h_1\in B\). Since
\(t\xi=\eta\), the map in (a) followed by the inclusion
\(\OO_X\subset\OO_Y(*H)\) is
\begin{equation}\label{eq:taulocal}
 \tau_J\bigl((h_0+h_1\xi)\delta\bigr)=th_0+h_1\eta.
\end{equation}
It is injective with image \(tB\oplus B\eta=\II_Z|_U\), and it is a
morphism of \(Q_Y\)-modules because \(Q_X\) is the restriction of the
extension of \(Q_Y\) to \(\OO_Y(*H)\).

(c) Since \(\mathcal M\) is locally free, the projection formula gives
\(J_*\bigl(\KK_{X/Y}\otimes_{\OO_X}J^*\mathcal M\bigr)\simeq
J_*\KK_{X/Y}\otimes_{\OO_Y}\mathcal M\), as one checks in a
local frame of \(\mathcal M\). Set
\(\tau_J^{\mathcal M}=\tau_J\otimes\operatorname{id}_{\mathcal M}\), and
tensor the exact sequence \(0\to\II_Z\to\OO_Y\to i_*\OO_Z\to0\) with the
locally free \(\OO_Y\)-module \(\mathcal M\). All maps are morphisms of
\(Q_Y\)-modules, and the construction is functorial in \(\mathcal M\).
In the algebraic setting, all sheaves in \eqref{eq:supermoduleexact}
are quasicoherent over the base. If it is affine, the sequence
therefore stays exact on global sections.
\end{proof}

The case used most often below is \(\mathcal M=\KK_Y\otimes_{\OO_Y}L\)
for a \(Q_Y\)-line bundle \(L\). The canonical cancellation
\(\KK_{X/Y}\otimes_{\OO_X}J^*\KK_Y\simeq\KK_X\) turns
\eqref{eq:supermoduleexact} into the short exact sequence of
\(Q_Y\)-modules
\begin{equation}\label{eq:canonicalmodseq}
 0\longrightarrow J_*\bigl(\KK_X\otimes_{\OO_X}J^*L\bigr)
 \longrightarrow\KK_Y\otimes_{\OO_Y}L
 \longrightarrow i_*i^*\bigl(\KK_Y\otimes_{\OO_Y}L\bigr)
 \longrightarrow0,
\end{equation}
which compares the canonical complexes of \(X\) and \(Y\) with
coefficients in \(L\).

\begin{example}\label{ex:Koszulmod}
Let us see how an elementary modification removes a common factor from
a one-variable Koszul differential. Let \(t\) be a non-zero-divisor and
\(g\) be a regular function on a smooth affine ordinary base \(V\). On
\(Y=V\times\C[-1]\) with odd coordinate \(\eta\) of degree \(-1\), the
homological vector field \(Q_Y=tg\partial_\eta\) preserves the ideal
\(\II_Z=(t,\eta)\). The elementary modification \(J:X\to Y\) sets
\(J^*\eta=t\xi\), so the lifted field is \(Q_X=g\partial_\xi\). Since
\(Q_Xt=0\), the generator \(\delta\) of \(\KK_{X/Y}\) satisfies
\(\nabla_Q\delta=0\) by \cref{thm:supermodification}(a), and it has
degree zero. Taking \(\mathcal M=\OO_Y\) in \eqref{eq:supermoduleexact}
recovers the familiar Koszul short exact sequence
\[
 0\longrightarrow K(g)\longrightarrow K(tg)
 \longrightarrow\OO_V/(t)\longrightarrow0,
\]
where \(K(g)=(\OO_V\xi\xrightarrow{g}\OO_V)\) is concentrated in degrees
\(-1\) and \(0\). The first map is the identity in degree \(-1\) (since
\(\tau_J(\xi\delta)=\eta\)) and multiplication by \(t\) in degree \(0\)
(since \(\tau_J(\delta)=t\)).
\end{example}

\begin{remark}
The ideal \(\II_Z\) also has a purely algebraic meaning. The morphism
\(J\) is finite, since \(\OO_X\) is generated by \(1\) and \(\xi\) over
\(\OO_Y\), and \(\II_Z\) is the conductor of
\(\OO_Y\subseteq J_*\OO_X\): an element \(c=c_0+c_1\eta\) of \(\OO_Y\)
(\(c_0,c_1\in B\)) satisfies \(c\xi=c_0\eta/t\), which lies in
\(\OO_Y\) if and only if \(c_0\in tB\), that is, \(c\in\II_Z\).
Moreover, since \(J_*\OO_X\) and \(\OO_Y\) agree after inverting the
non-zero-divisor \(t\), every homogeneous \(\OO_Y\)-linear map
\(\phi:J_*\OO_X\to\OO_Y\) is left multiplication by \(c=\phi(1)\), and
then \((\nabla_Q\phi)(a)=Q_Y(ca)-(-1)^{\bar c}cQ_Xa=(Q_Yc)a\). Evaluation at
\(1\) therefore identifies
\(\mathcal{H}om_{\OO_Y}(J_*\OO_X,\OO_Y)\) with \(\II_Z\) as
\(Q_Y\)-modules, and by \cref{thm:supermodification}(b) we obtain
\(J_*\KK_{X/Y}\simeq\mathcal{H}om_{\OO_Y}(J_*\OO_X,\OO_Y)\), with
\(\tau_J\) corresponding to evaluation at \(1\). This is the
supergeometric analogue of
\(J_*\omega_{X/Y}\simeq\mathcal{H}om_{\OO_Y}(J_*\OO_X,\OO_Y)\) for a
finite Gorenstein morphism of ordinary varieties (cf.~\cite[Props.~3.29 and~3.35]{BHP}). The same arguments apply when
several odd coordinates \(\eta_1,\ldots,\eta_s\) are divided by \(t\).
In this case, the image of \(\tau_J\) is the conductor
\((t,\eta_1,\ldots,\eta_s)^s\).
\end{remark}

\section{Elementary modifications of Lie algebroids and adjunction}
\label{sec:algebroidmodifications}

We now turn to the \(Q\)-manifolds of Lie algebroids, where elementary
modifications come from a classical operation on vector bundles.
Multiplying one vector of a local frame of \(E'\) by a local equation
\(t\) of a divisor \(H\) produces a locally free subsheaf of its sheaf
of sections. The corresponding vector bundle \(E\) has a natural
morphism \(j:E\to E'\) with local matrix
\(\operatorname{diag}(t,1,\ldots,1)\). This morphism is injective on
sheaves of sections, while its fiber rank drops by one along \(H\).
Dually, the induced map \(E[1]\to E'[1]\) divides one odd coordinate
by \(t\).

We determine when \(E\) inherits a
Lie algebroid structure and show that every morphism of Lie algebroids
whose determinant vanishes to order one along a smooth divisor is of
this kind. When \(H\) is smooth, so is the center of the modification,
and conormal adjunction identifies the third term of the modification
sequence \eqref{eq:canonicalmodseq} with a canonical complex of the
center, twisted by the conormal Berezinian line bundle
\(\RR_i=\Ber(N_i^*)\).
In \cref{sec:arrangements}, the \(Q\)-module structure of \(\RR_i\)
accounts for the shift of residue parameters under restriction.

\subsection{Elementary modifications of vector bundles}
Our construction takes its name from the elementary modification of a
vector bundle along a divisor (see Maruyama \cite{Maruyama} and
\cite[Ch.~2]{Friedman}). Let \(E'\) be a vector bundle of rank \(r\) on
a smooth ordinary base \(V\), let \(\iota:H\hookrightarrow V\) be an
effective Cartier divisor, and let \(F\subset\iota^*E'\) be a
subbundle of corank one, so that \(N=\iota^*E'/F\) is a line bundle on
\(H\). The \emph{elementary modification} of \(E'\) along \(F\) is the
sheaf of sections of \(E'\) whose restrictions to \(H\) lie in \(F\):
\begin{equation}\label{eq:bundlemodification}
 E_F=\ker\bigl(E'\longrightarrow\iota_*N\bigr).
\end{equation}
On any open set where \(H=(t)\) and \(E'\) has a local frame
\(b_1,\ldots,b_r\) such that \(b_2|_H,\ldots,b_r|_H\) span \(F\), the
subsheaf \(E_F\) is locally free of rank \(r\) with frame
\begin{equation}\label{eq:bundlemodificationframe}
 tb_1,b_2,\ldots,b_r,
\end{equation}
so the induced bundle morphism \(j:E_F\to E'\) has matrix
\(\operatorname{diag}(t,1,\ldots,1)\). Dually, if \(\eta\) is the odd
coordinate on \(E'[1]\) dual to \(b_1\) and \(\xi\) is the odd
coordinate on \(E_F[1]\) dual to \(tb_1\), the induced map
\(J:E_F[1]\to E'[1]\) satisfies \(J^*\eta=t\xi\): it divides \(\eta\) by
\(t\), as in \cref{sec:modifications}. This construction does not
require \(H\) to be smooth.

\subsection{Compatible subbundles}
The elementary modification of the vector bundle underlying a Lie
algebroid need not be a Lie algebroid. The following conditions decide
when it is. Suppose that \(E'\to V\) is a Lie algebroid with anchor
\(\rho'\), that \(H\subset V\) is a smooth divisor, and that
\(F\subset E'|_H\) is a subbundle of corank one. We say that \(F\) is
\emph{compatible} with the Lie algebroid structure of \(E'\) if:
\begin{enumerate}[label=(\alph*)]
\item \(\rho'|_{H}(F)\subseteq TH\); and
\item for every pair of local sections \(X,Y\) of \(E'\) whose
restrictions to \(H\) lie in \(F\), the restriction \([X,Y]|_H\) also
lies in \(F\).
\end{enumerate}

\begin{proposition}\label{prop:compatiblemodification}
Let \(E'\), \(H\), and \(F\) be as above. The following conditions are
equivalent:
\begin{enumerate}[label=\textup{(\roman*)}]
\item The subbundle \(F\) is compatible with \(E'\).
\item The subspace \(Z=F[1]\subset E'[1]\) is a \(Q\)-submanifold, that
is, its ideal satisfies \(Q_{E'}(\II_Z)\subseteq\II_Z\).
\item The elementary modification \(E_F\) admits a Lie algebroid
structure for which the bundle morphism \(j:E_F\to E'\) is a Lie
algebroid morphism.
\end{enumerate}
When these equivalent conditions hold, the Lie algebroid structure on
\(E_F\) is unique, and restriction of anchors and brackets makes
\(F\to H\) a Lie algebroid. Furthermore, the induced map
\[
 J:E_F[1]\longrightarrow E'[1]
\]
is the elementary modification of the \(Q\)-manifold \(E'[1]\) along the
pullback of \(H\), with center \(Z=F[1]\).
\end{proposition}
\begin{proof}
\textup{(i)\(\Rightarrow\)(iii):} Assume that \(F\) is compatible. By
\eqref{eq:bundlemodification}, \(E_F\) consists of local sections of
\(E'\) whose restrictions to \(H\) lie in \(F\), so compatibility
implies that its sheaf of sections is bracket-closed in that of
\(E'\). Since \(E_F\) is locally free by \eqref{eq:bundlemodificationframe},
the restricted bracket and anchor \(\rho'\circ j\) make \(E_F\) a Lie
algebroid and \(j:E_F\to E'\) a Lie algebroid morphism.
Uniqueness is immediate because \(j\) is generically an isomorphism. To
see that the structure descends to \(F\), suppose two local sections of
\(E_F\) have the same image in \(F\). Their difference has the form
\(tU\) for a section \(U\) of \(E'\), and for any section \(Y\) of
\(E_F\) we have
\[
 [tU,Y]=t[U,Y]-\rho'(Y)(t)U.
\]
Since \(Y|_H\in F\) and \(\rho'(F)\subseteq TH\), the function
\(\rho'(Y)(t)\) vanishes along \(H\), so \([tU,Y]|_H=0\). It follows
that the bracket on \(E_F\) descends uniquely to a Lie algebroid bracket
on \(F\to H\) with anchor \(\rho'|_F:F\to TH\).

\textup{(iii)\(\Rightarrow\)(i):} Suppose \(E_F\) is a Lie algebroid and
\(j:E_F\to E'\) is a morphism. Then its image on section sheaves is
bracket-closed in \(E'\), which gives condition (b). In a local
frame \(b_1,\ldots,b_r\) of \(E'\) adapted to \(F\) as in
\eqref{eq:bundlemodificationframe}, let \(X\) be any local section of
\(E_F\). Since \(tb_1\in E_F\), we have
\[
 [X,tb_1]=t[X,b_1]+\rho'(X)(t)b_1\in E_F.
\]
Since \(t[X,b_1]\in tE'\subset E_F\), it follows that
\(\rho'(X)(t)b_1\in E_F\). Because \(b_1|_H\) spans \(E'|_H/F\), this
forces \(\rho'(X)(t)|_H=0\), proving \(\rho'|_H(F)\subseteq TH\).

\textup{(i)\(\Leftrightarrow\)(ii):} In the adapted local frame
\(b_1,\ldots,b_r\) of \(E'\), let \(\eta,\psi_2,\ldots,\psi_r\) be the
dual degree-one coordinates on \(E'[1]\). Then \(Z=F[1]\) is cut out by
the ideal \(\II_Z=(t,\eta)\), so the pullback of \(H\) and \(Z\) form an
admissible pair. By \eqref{eq:algebroidQ},
\(Q_{E'}t\equiv\sum_{j\geq2}\rho'(b_j)(t)\psi_j\pmod{\II_Z}\), so
\(Q_{E'}t\in\II_Z\) holds if and only if \(\rho'(b_j)(t)|_H=0\) for all
\(j\geq2\), which is condition (a). Likewise,
\(Q_{E'}\eta\equiv-\tfrac12\sum_{i,j\geq2}c_{ij}^1\psi_i\psi_j\pmod{\II_Z}\),
so \(Q_{E'}\eta\in\II_Z\) holds if and only if \([b_i,b_j]|_H\in F\) for
all \(i,j\geq2\). Together with (a), this is equivalent to condition
(b). In the dual frame of \eqref{eq:bundlemodificationframe}, the map
\(J:E_F[1]\to E'[1]\) is given by \(J^*\eta=t\xi\) and
\(J^*\psi_j=\psi_j\) (\(j\geq2\)). By
\cref{prop:modificationexistence,prop:Qlift}, this is the elementary
modification of \(E'[1]\) along the pullback of \(H\) with center \(Z\),
and the Lie algebroid structure of \(E_F\) corresponds to the lifted
homological vector field.
\end{proof}

In the smooth category, \(E_F\) is the elementary modification of Lie
algebroids introduced by Gualtieri and Li \cite{GL}, and the
proposition above identifies it with an elementary modification of
degree-one \(Q\)-manifolds.

\subsection{Adjunction and the conormal Berezinian}\label{subsec:adjunction}
When the center of an elementary modification is smooth, conormal
adjunction describes the third term of \eqref{eq:canonicalmodseq}
explicitly. Let \(i:Z\hookrightarrow Y\) be a \(Q\)-submanifold of a
\(Q\)-manifold \((Y,Q_Y)\), with ideal \(\II_Z\). Its conormal
bundle \(N_i^*=\II_Z/\II_Z^2\) is a \(Q_Z\)-vector bundle with operator
\(\nabla_{Q_Z}[a]=[Q_Ya]\) for \(a\in\II_Z\), and it fits into the
short exact conormal sequence of \(Q_Z\)-vector bundles
\begin{equation}\label{eq:conormalsequence}
 0\longrightarrow N_i^*\longrightarrow i^*T^*Y
       \longrightarrow T^*Z\longrightarrow0,
\end{equation}
whose first map sends \([a]\) to \(\dd a|_Z\). Since the Berezinian is
multiplicative in short exact sequences, we obtain the
\emph{conormal adjunction} isomorphism of \(Q_Z\)-line bundles
\begin{equation}\label{eq:adjunction}
 i^*\KK_Y\simeq\KK_Z\otimes_{\OO_Z}\RR_i,
 \qquad \RR_i=\Ber(N_i^*).
\end{equation}
This is the supergeometric counterpart of the classical adjunction
formula \(\omega_Y|_Z\simeq\omega_Z\otimes\det(N_{Z/Y}^*)\). We call
\(\RR_i\) the \emph{conormal Berezinian line bundle} of
\(i:Z\hookrightarrow Y\). Tensoring \eqref{eq:adjunction} with a
\(Q_Y\)-vector bundle \(L\) gives the restriction isomorphism
\begin{equation}\label{eq:intrinsicrestriction}
 i^*(\KK_Y\otimes_{\OO_Y}L)
 \simeq\KK_Z\otimes_{\OO_Z}\RR_i
                     \otimes_{\OO_Z}i^*L.
\end{equation}

We now return to the elementary modification \(E_F\) of a Lie
algebroid \(E'\) along a compatible subbundle \(F\subset E'|_H\) over a
smooth divisor \(\iota:H\hookrightarrow V\), so that \(Y=E'[1]\),
\(X=E_F[1]\), and \(Z=F[1]\). Write \(N=\iota^*E'/F\) and let \(\pi_F:F[1]\to H\) be
the bundle projection. The ideal \(\II_Z=(t,\eta)\) is generated by the even equation \(t\) of
degree zero and the odd coordinate \(\eta\) of degree one. Hence the
conormal bundle \(N_i^*\) has rank \(1|1\), with local basis
\([t],[\eta]\), and it sits in an exact sequence of graded vector
bundles on \(F[1]\)
\[
 0\longrightarrow\pi_F^*N^*_{H/V}
 \longrightarrow N_i^*
 \longrightarrow\pi_F^*N^*\longrightarrow0,
\]
where the local generators of \(\pi_F^*N^*\) are odd and have
degree one. Since an odd generator contributes the inverse of its
determinant to the Berezinian, \(\RR_i\) is the line bundle
\(\pi_F^*(N^*_{H/V}\otimes_{\OO_H}N)\) with local generators of degree
\(-1\) and odd parity. If we write
the operator
\(\nabla_{Q_F}\) on \(N_i^*\) as
\[
 \nabla_{Q_F}[t]=a[t]+b[\eta],\qquad
 \nabla_{Q_F}[\eta]=c[t]+d[\eta],
\]
then the induced operator on the Berezinian generator
\(\kappa=D([t],[\eta])\) of \(\RR_i\) is multiplication by the
supertrace of this matrix:
\begin{equation}\label{eq:conormalconnection}
 \nabla_{Q_F}^{\RR_i}\kappa=(a-d)\kappa.
\end{equation}
When the data are homogeneous for a weight
grading, \(\wt\kappa=\wt t-\wt\eta\).

Now let \(L\) be a \(Q_Y\)-line bundle. Rewriting the third term of
\eqref{eq:canonicalmodseq} by \eqref{eq:intrinsicrestriction} gives the
canonical short exact sequence of \(Q_Y\)-modules
\begin{equation}\label{eq:Berexact-sheaf}
 0\longrightarrow
 J_*\bigl(\KK_X\otimes_{\OO_X}J^*L\bigr)
 \longrightarrow\KK_Y\otimes_{\OO_Y}L
 \longrightarrow
 i_*\bigl(\KK_Z\otimes_{\OO_Z}\RR_i
                         \otimes_{\OO_Z}i^*L\bigr)
 \longrightarrow0.
\end{equation}
When \(V\) is algebraic and affine, taking global sections gives the
short exact sequence of canonical complexes
\begin{equation}\label{eq:Berexact}
 0\longrightarrow\BB(E_F;J^*L)
 \longrightarrow\BB(E';L)
 \longrightarrow\BB\bigl(F;\RR_i
                        \otimes_{\OO_{F[1]}}i^*L\bigr)
 \longrightarrow0,
\end{equation}
which is functorial in the \(Q_{E'}\)-line bundle \(L\).

\begin{example}\label{ex:logprototype}
The simplest instance of \eqref{eq:Berexact} is the inclusion of
logarithmic vector fields along a hyperplane into all vector fields.
Over \(V=\C^n\) with a linear hyperplane \(H=\{t=0\}\), take \(E'=TV\)
and \(F=TH\subset TV|_H\) (of corank one). The elementary modification
\(E_F=D(H)\) consists of vector fields tangent to \(H\): in coordinates
\((t,y_2,\ldots,y_n)\), it replaces \(\partial_t\) by \(t\partial_t\)
and keeps \(\partial_{y_2},\ldots,\partial_{y_n}\). On \(Q\)-manifolds,
\(J:D(H)[1]\to T[1]V\) divides \(\eta=\dd t\) by \(t\), embedding
polynomial forms \(\Omega^\bullet(V)\) into logarithmic forms
\(\Omega^\bullet(V,\log H)\). The hyperplane \(t=0\) is not
a \(Q_{TV}\)-divisor on \(T[1]V\), since \(\dd t\notin(t)\), but its
preimage on \(D(H)[1]\) is a \(Q\)-divisor, with \(1\)-form
\(\dd t/t\).

The center of the modification is \(Z=T[1]H\), cut out by
\(\II=(t,\eta)\).
Since \(Q_{TV}=\dd\) satisfies \(Q_{TV}(t)=\eta\) and
\(Q_{TV}(\eta)=0\), the matrix of \(\nabla_{Q_F}\) on
\(N_i^*=\II/\II^2\) has diagonal entries \(a=d=0\) in
\eqref{eq:conormalconnection}. The conormal Berezinian \(\RR_i\)
therefore carries the trivial \(Q_F\)-action,
\(\nabla_{Q_F}\kappa=0\). Since the coordinate volume form of \(T[1]V\) is
\(Q\)-invariant, \cref{thm:supermodification}(a) shows that, in the
coordinate volume form of \(\KK_{D(H)[1]}\), the Lie derivative is
\(\dd+\frac{\dd t}{t}\wedge\), and
multiplication by \(t\) identifies \(\BB(D(H))\) with the complex
\((t\Omega^\bullet(V,\log H),\dd)\), with degrees shifted down by
\(n\) (compare \eqref{eq:canonicalrational}). Taking
\(L=\OO_{T[1]V}\) in \eqref{eq:Berexact} and cancelling the common
shift recovers the ordinary restriction sequence of de Rham complexes,
\[
 0\longrightarrow t\Omega^\bullet(V,\log H)
 \longrightarrow\Omega^\bullet(V)
 \longrightarrow\Omega^\bullet(H)
 \longrightarrow0,
\]
where \(t\Omega^\bullet(V,\log H)=(t,\dd t)\Omega^\bullet(V)\) is the
kernel of restriction to \(H\). In \cref{sec:arrangements}, we
generalize this picture to multiarrangements: once additional
hyperplanes meet \(H\), the conormal Berezinian \(\RR_i\) may acquire a
nontrivial \(Q_F\)-action whose \(1\)-form records the difference
between Ziegler and Euler multiplicities.
\end{example}

\subsection{Morphisms whose determinant has a simple zero}
In the applications to arrangements, the subbundle \(F\subset E'|_H\)
is not given in advance. Instead, we are given an inclusion
\(j:E\hookrightarrow E'\) of free modules of logarithmic vector fields
whose determinant vanishes to order one along a hyperplane \(H\). We
now show that this determinant condition alone implies the local normal
form \eqref{eq:bundlemodificationframe} and the compatibility of
\(F=\im(j|_H)\).

\begin{lemma}\label{lem:simpledetnormalform}
Let \((R,\mathfrak m)\) be a local ring, let
\(t\in\mathfrak m\setminus\mathfrak m^2\), and let \(A\in M_r(R)\)
satisfy \(\det A=ut\) for a unit \(u\in R^\times\). Then there exist
invertible matrices \(U,W\in\mathrm{GL}_r(R)\) such that
\(UAW=\operatorname{diag}(t,1,\ldots,1)\).
\end{lemma}
\begin{proof}
Over the residue field \(R/\mathfrak m\), the matrix
\(A\bmod\mathfrak m\) has rank at most \(r-1\). If its rank were
\(k\leq r-2\), row and column elimination using \(k\) unit pivots would
bring \(A\) to the block form \(\operatorname{diag}(\operatorname{id}_k,B)\)
with all entries of \(B\) in \(\mathfrak m\), forcing
\(\det A\in(\det B)\subseteq\mathfrak m^{r-k}\subseteq\mathfrak m^2\)
and contradicting \(t\notin\mathfrak m^2\). So \(A\bmod\mathfrak m\)
has rank \(r-1\), which means that \(A\) has an invertible
\((r-1)\times(r-1)\) minor. Pivoting on that block brings \(A\) to
\(\operatorname{diag}(u't,1,\ldots,1)\) for a unit \(u'\in R^\times\),
and scaling the first row by \((u')^{-1}\) gives
\(\operatorname{diag}(t,1,\ldots,1)\).
\end{proof}

\begin{corollary}\label{cor:modification}
Let \(j:E\to E'\) be a morphism of rank-\(r\) Lie algebroids over a
smooth ordinary base \(V\). Suppose that \(\det j\) vanishes to order one
along a smooth effective divisor \(H\subset V\) and is nonvanishing
outside \(H\). Then \(F=\im(j|_H)\) is a corank-one vector subbundle of
\(E'|_H\), the subbundle \(F\) is compatible with \(E'\), and \(j\)
identifies \(E\) with the elementary modification \(E_F\) of \(E'\).
In particular, \(J:E[1]\to E'[1]\) is an elementary modification of
\(Q\)-manifolds with smooth center \(i:F[1]\hookrightarrow E'[1]\), so
\eqref{eq:Berexact-sheaf} applies, and \eqref{eq:Berexact} applies
when \(V\) is algebraic and affine.
\end{corollary}
\begin{proof}
At every point of \(H\), \cref{lem:simpledetnormalform} provides local
frames \(e_1,\ldots,e_r\) of \(E\) and \(b_1,\ldots,b_r\) of \(E'\) such
that
\begin{equation}\label{eq:normalform}
 j(e_1)=tb_1,\qquad j(e_a)=b_a\quad(2\leq a\leq r),
 \qquad H=(t).
\end{equation}
It follows that \(F=\im(j|_H)\) is locally free of rank \(r-1\) with
local frame \(b_2|_H,\ldots,b_r|_H\), and \(j\) identifies \(E\) with
the kernel \(E_F\) in \eqref{eq:bundlemodification}. Because
\(j:E\to E'\) is a Lie algebroid morphism, condition \textup{(iii)} of
\cref{prop:compatiblemodification} holds, which implies \textup{(i)}
and \textup{(ii)} and identifies \(J\) as claimed.
\end{proof}

Part of this picture survives when the hypersurface \(H=(f)\) is
singular. If a morphism \(j:E\to E'\) has the normal form
\(\operatorname{diag}(f,1,\ldots,1)\) along \(H\), as in
\cref{sec:applications}, then \(J:E[1]\to E'[1]\) is still an
elementary modification of \(Q\)-manifolds, and
\cref{thm:supermodification} still gives the exact sequences
\eqref{eq:supermoduleexact} and \eqref{eq:canonicalmodseq}. The smooth
conormal adjunction formula \eqref{eq:adjunction} no longer applies
directly, since neither \(H\) nor the center is smooth.
Moreover, along a singular hypersurface the condition \(\det j=uf\)
alone no longer implies the normal form. For example, over
\(\C[x,y]\), the matrix
\(\left(\begin{smallmatrix}x&y^2\\y&x\end{smallmatrix}\right)\) has
determinant \(x^2-y^3\) but vanishes at the origin, so it is not
equivalent to \(\operatorname{diag}(x^2-y^3,1)\) near \((0,0)\).

\section{Multiarrangements and restriction}\label{sec:arrangements}
We now return to multiarrangements, where the tools of the previous
two sections meet Dotsenko's proof. When a multiarrangement is free,
its logarithmic derivations are the sections of a Lie algebroid over
\(V=\C^n\). If lowering the multiplicity of a hyperplane \(H\) by one
preserves freeness, the inclusion of logarithmic modules induces a
bundle morphism whose determinant is a nonzero constant multiple of
\(\alpha_H\). It is therefore an elementary modification along \(H\). This gives the deletion--restriction sequence at once
(\cref{thm:geometricDR}).

We then translate its three ingredients into
the language of arrangements: the Ziegler and Euler
multiplicities of the restricted arrangement, the logarithmic twist of
the Lie derivative \(\mathcal L_{Q_E}\) together with auxiliary
\(Q\)-line bundles, and the action of \(Q_F\) on the conormal
Berezinian, which governs the shift of residue parameters. In
\cref{ex:conormal}, we compute all three in a two-dimensional example
and see how they produce the two-variable hit quotient \(W_2\).
We compare the terminology, gradings, and sign conventions with
Dotsenko's in Appendix~\ref{subsec:dictionary}.

\subsection{Logarithmic derivations and forms}\label{subsec:logmodules}
We use the notation of \cref{sec:intro}: \(V=\C^n\),
\(S=\C[z_1,\ldots,z_n]\), and a multiarrangement \((\A,\mm)\) with
defining polynomial \(P_{\mm}=\prod_{H\in\A}\alpha_H^{m_H}\), module of
logarithmic derivations \(D(\A,\mm)\) defined in \eqref{eq:log_der}, and,
when it is free, Lie
algebroid \(E_{\mm}\). Here \(\alpha_H\in V^*\) is a linear form with
kernel \(H\), defined up to a nonzero factor that plays no role below,
and we put \(|\mm|=\sum_{H\in\A}m_H=\deg P_{\mm}\).

For these affine computations, we also use the constant top form
\(\nu=\dd z_1\wedge\cdots\wedge\dd z_n\in\Omega^n(V)\) and the Euler
vector field \(\eps=\sum_{i=1}^n z_i\partial_i\), where
\(\partial_i=\partial_{z_i}\). A linear group \(G\subset\mathrm{GL}(V)\)
acts on functions by \(g\cdot h=h\circ g^{-1}\), so it acts on \(\nu\)
by the character \(\det(V^*)\). In the arrangement and polynomial
applications, we compute cohomology from global polynomial sections.

Dilations of \(V\) define an additional \emph{weight} grading,
independent of degree and parity, in which \(z_i\) and \(\dd z_i\) have
weight one and \(\partial_i\) has weight \(-1\). A vector field \(X\)
with homogeneous polynomial coefficients of degree \(d\) therefore has
weight \(\wt(X)=d-1\), and its dual odd coordinate on \(E[1]\) has
weight \(1-d\). We write \(\kk{b}{w}\) for a one-dimensional vector
space of degree \(b\), parity \(b\bmod2\), and weight \(w\). Weights are
used to compute Hilbert series and to build contracting homotopies, and
they can be ignored on a first reading.

Because \(P_{\mm}\Der S\subseteq D(\A,\mm)\subseteq\Der S\), the
module \(D(\A,\mm)\) has generic rank \(n\). It is bracket-closed: if \(X\alpha=a\alpha^m\) and
\(Y\alpha=b\alpha^m\), then
\[
 [X,Y]\alpha=\alpha^m(Xb-Ya)\in\alpha^m S.
\]
When \((\A,\mm)\) is free and \(X_1,\ldots,X_n\) is a homogeneous
\(S\)-basis of \(D(\A,\mm)\), we call the polynomial degrees
\(d_1,\ldots,d_n\) of their coefficients the \emph{exponents} of
\((\A,\mm)\). In our weight grading, these correspond to weights
\(\wt X_i=d_i-1\).

For \(0\leq p\leq n\), we define the \(S\)-modules of \emph{logarithmic
\(p\)-forms} and \emph{logarithmic \(p\)-multivectors} (see
\cite{Saito,Ziegler,AD}) by
\begin{align}
 \Omega^p(\A,\mm)
 &=\left\{\omega\in P_{\mm}^{-1}\Omega^p(V):
       P_{\mm}\,\dd\alpha_H\wedge\omega
        \in\alpha_H^{m_H}\Omega^{p+1}(V)
                         \text{ for every }H\in\A\right\},
       \label{eq:logformsdef}\\
 D^p(\A,\mm)
 &=\left\{u\in\Lambda^p_S\Der S:
       \iota_{\dd\alpha_H}u
        \in\alpha_H^{m_H}\Lambda^{p-1}_S\Der S
                         \text{ for every }H\in\A\right\},
       \label{eq:logmultidef}
\end{align}
with \(D^0(\A,\mm)=\Omega^0(\A,\mm)=S\), and exterior powers outside
\(0\leq p\leq n\) vanishing.

Freeness of a multiarrangement can be tested directly by a determinant
criterion.

\begin{proposition}[{\cite{Saito,Ziegler}}]
\label{prop:determinant}
Logarithmic derivations \(X_1,\ldots,X_n\in D(\A,\mm)\) form an
\(S\)-basis of \(D(\A,\mm)\) if and only if
\[
 \det\bigl(X_j(z_i)\bigr)_{1\leq i,j\leq n}=cP_{\mm},
 \qquad c\in\C^\times.
\]
When \((\A,\mm)\) is free with exponents \(d_1,\ldots,d_n\), we have
\[
 \sum_{i=1}^n d_i=|\mm|,\qquad
 \Omega^\bullet(\A,\mm)=\Lambda^\bullet_S E_{\mm}^*,
 \qquad D^p(\A,\mm)=\Lambda^p_S E_{\mm}.
\]
Under the identification \(\Gamma(E_{\mm}[1],\OO_{E_{\mm}[1]})=\Omega^\bullet(\A,\mm)\),
the homological vector field \(Q_{E_{\mm}}\) is the ordinary de Rham
differential \(\dd\) on rational differential forms.
\end{proposition}

\begin{proof}
Consider the prime ideal \(\mathfrak p=(\alpha_H)\) of height one, and
choose linear coordinates \(x=\alpha_H,y_2,\ldots,y_n\).
Since for \(H'\ne H\) the linear form \(\alpha_{H'}\) is a unit in the
localization \(S_{\mathfrak p}\), the localized module \(D(\A,\mm)_{\mathfrak p}\) is free with basis
\[
 x^{m_H}\partial_x,\quad \partial_{y_2},\ldots,\partial_{y_n},
\]
while at every height-one prime not of the form \((\alpha_H)\) it equals
\((\Der S)_{\mathfrak p}\). It follows that the determinant of any
\(n\) elements of \(D(\A,\mm)\) is divisible by \(\alpha_H^{m_H}\) for
every \(H\in\A\), and hence by \(P_{\mm}\).

If \(\det(X_j(z_i))=cP_{\mm}\) with \(c\in\C^\times\), Cramer's rule
expresses every \(Y\in D(\A,\mm)\) as an \(S\)-linear combination of
\(X_1,\ldots,X_n\), since each numerator is the determinant of \(n\)
logarithmic derivations and is therefore divisible by \(P_{\mm}\).
Conversely, any \(S\)-basis of \(D(\A,\mm)\) has determinant equal to a
unit multiple of \(P_{\mm}\) at every height-one prime and so globally
in \(S\), which gives \(\sum_i d_i=\deg P_{\mm}=|\mm|\) for a
homogeneous basis.

The dual basis of \(D(\A,\mm)_{(\alpha_H)}\) is
\(\dd x/x^{m_H},\dd y_2,\ldots,\dd y_n\), and
\eqref{eq:logformsdef}--\eqref{eq:logmultidef} cut out the exterior
powers of these local bases at every height-one prime. In other words,
\(\Omega^p(\A,\mm)\) and \(\Lambda^p_SE_{\mm}^*\), both viewed as modules
of rational \(p\)-forms, have the same localization at every height-one
prime \(\mathfrak p\) of \(S\). To pass from local to global equality,
we use that a rational function that is regular at every height-one
prime is a polynomial, that is, \(S=\bigcap_{\mathfrak p}S_{\mathfrak p}\),
because \(S\) is a unique factorization domain. It follows that every
free \(S\)-module of rational forms, such as \(\Lambda^p_SE_{\mm}^*\), is
the intersection of its localizations at height-one primes. The module
\(\Omega^p(\A,\mm)\) has the same property, because it is cut out of the
free module \(P_{\mm}^{-1}\Omega^p(V)\) by divisibility conditions,
which can be checked at height-one primes.\footnote{Modules with this
property are the reflexive modules over the normal ring \(S\).}
Comparing the two intersections gives
\(\Omega^p(\A,\mm)=\Lambda^p_SE_{\mm}^*\), and the same argument gives
\(D^p(\A,\mm)=\Lambda^p_SE_{\mm}\).

Finally, on the arrangement complement
\(M(\A)=V\setminus\bigcup_{H\in\A}H\), the anchor \(\rho:E_{\mm}\to TV\)
is an isomorphism. The homological vector field \(Q_{E_{\mm}}\)
therefore coincides with the de Rham differential \(\dd\) on \(M(\A)\),
and hence on the subalgebra \(\Omega^\bullet(\A,\mm)\) of rational
forms.
\end{proof}

\subsection{Geometric deletion--restriction}\label{subsec:intrinsicrestriction}
The inductions in \cref{sec:hit,sec:monomial} proceed by removing one
copy of a hyperplane from a free multiarrangement. We now show that
this step is an elementary modification. Fix a hyperplane \(H\in\A\),
write \(x=\alpha_H\), and let \(\mm'=\mm-\bI_H\) be the multiplicity
function obtained by decreasing \(m_H\) by one (where \(\bI_H\) is the
indicator function of \(H\)). We call
\((\A,\mm')\) the \emph{deletion} of \((\A,\mm)\) along \(H\) (when
\(m_H=1\), the hyperplane \(H\) is removed from \(\A\)). Suppose that
both \((\A,\mm)\) and \((\A,\mm')\) are free. We then call them a
\emph{free deletion pair}.

Let \(E=E_{\mm}\) and \(E'=E_{\mm'}\) be
their Lie algebroids. The inclusion of logarithmic modules induces
a bundle morphism \(j:E\to E'\). By \cref{prop:determinant}, its
determinant is \(cx\) (\(c\in\C^\times\)), so it vanishes to order one
along \(H\) and nowhere else. By \cref{cor:modification}, we can identify \(E=E_F\) as the
elementary modification of \(E'\) along the rank-\((n-1)\)
Lie algebroid
\[
 F=\im(j|_H)\subset E'|_H
\]
over \(H\). Setting
\[
 X=E[1],\qquad Y=E'[1],\qquad Z=F[1],
\]
the induced map \(J:X\to Y\) is an elementary modification with smooth
center \(i:Z\hookrightarrow Y\). By
\cref{subsec:adjunction}, its conormal Berezinian line bundle
\(\RR_i=\Ber(N_i^*)\) has local generators of degree \(-1\) and odd
parity.

\begin{theorem}\label{thm:geometricDR}
Let \((\A,\mm)\) and its deletion \((\A,\mm')\) along \(H\) both be free.
With \(J:X\to Y\) and \(i:Z\hookrightarrow Y\) as above, every
\(Q\)-line bundle \(L\) on \(Y\) gives rise to the canonical short exact
sequence \eqref{eq:Berexact-sheaf} of \(Q_Y\)-modules, whose first map
is induced by the relative canonical morphism
\(\tau_J:J_*\KK_{X/Y}\to\OO_Y\) and whose second map is restriction
followed by conormal adjunction \eqref{eq:intrinsicrestriction}. Taking
global sections gives the functorial short exact sequence of complexes
\begin{equation}\label{eq:arrintrinsiccomplex}
 0\longrightarrow\BB(E;J^*L)
 \longrightarrow\BB(E';L)
 \longrightarrow\BB(F;\RR_i\otimes_{\OO_Z}i^*L)
 \longrightarrow0.
\end{equation}
\end{theorem}

\begin{proof}
This is the direct specialization of \cref{cor:modification} and
\eqref{eq:Berexact-sheaf}--\eqref{eq:Berexact} to \(E_F=E\).
\end{proof}

\subsection{Euler and Ziegler restriction multiplicities}
\label{subsec:restriction}
To make the third term of \eqref{eq:arrintrinsiccomplex} explicit, we
recall the two multiplicity functions induced on the \emph{restricted
arrangement}
\[
 \A^H=\{H\cap H':H'\in\A,\ H'\ne H\}
\]
of hyperplanes in \(H\). The first is the \emph{Ziegler multiplicity}
(see \cite{Ziegler}), defined by
\begin{equation}\label{eq:divisormult}
 m_K^Z=\sum_{\substack{H'\in\A\setminus\{H\}\\H'\cap H=K}}m_{H'}.
\end{equation}
If we choose a linear form \(\bar\alpha_K\in H^*\) with kernel \(K\) for
each \(K\in\A^H\), this multiplicity records the vanishing orders of the
restricted defining polynomial:
\[
 \left.(P_{\mm}/x^{m_H})\right|_H
   =c\prod_{K\in\A^H}\bar\alpha_K^{m_K^Z},
 \qquad c\in\C^\times.
\]
The second is the \emph{Euler multiplicity} \(m_K^E\) introduced by Abe,
Terao, and Wakefield \cite{ATW}. Roughly speaking, \(m_K^Z\) is the
vanishing order along \(K\) of the restricted defining polynomial,
whereas \(m_K^E\) is the order of tangency to \(K\) of the restricted
logarithmic vector fields. When several hyperplanes meet along \(K\),
cancellations between their equations can make \(m_K^E\) strictly
smaller than \(m_K^Z\). For instance, in \cref{ex:conormal} below, \(m^Z=3\) drops to
\(m^E=2\). The precise definition of \(m_K^E\) rests on the following
two-dimensional lemma.

\begin{lemma}[{\cite{Ziegler}; \cite[Props.~1.1 and~2.1]{ATW}}]\label{lem:ranktwo}
Every multiarrangement in \(\C^2\) is free and admits a
homogeneous basis. Relative to a line \(H=\{x=0\}\) of positive
multiplicity, \(D(\A,\mm)\) admits a homogeneous basis \(xu,v\) with
\(v\notin x\Der\C[x,y]\). Restriction to \(H=\operatorname{Spec}\C[y]\)
maps \(D(\A,\mm)\) onto \(\C[y]y^e\partial_y\), where \(e=\wt(v)+1\) is
the polynomial degree of the coefficients of \(v\), and \(e\) is
determined by the restricted module independently of the choice of basis.
\end{lemma}

\begin{proof}
We induct on \(|\mm|\), starting from the empty arrangement with basis
\(\partial_x,\partial_y\). Suppose the multiplicity of \(x=0\) increases
from \(a-1\geq0\) to \(a\geq1\). On the previous module \(D(\A,\mm')\),
the \(\C[x,y]\)-linear evaluation map
\[
 \operatorname{ev}:D(\A,\mm')\longrightarrow\C[y],
 \qquad \operatorname{ev}(w)=\left.\frac{w(x)}{x^{a-1}}\right|_{x=0},
\]
has kernel \(D(\A,\mm)\) and is nonzero because
\(\operatorname{ev}(P_{\mm'}\partial_x)\ne0\).

On homogeneous basis elements of \(D(\A,\mm')\), \(\operatorname{ev}\)
takes values that are scalar multiples of powers of \(y\). Choose a
homogeneous basis element \(u\) whose nonzero image under
\(\operatorname{ev}\) has minimal degree in \(y\), and subtract a
homogeneous polynomial multiple of \(u\) from the other basis element to
obtain \(v\in\ker\operatorname{ev}\). Then
\(fu+gv\in\ker\operatorname{ev}\) if and only if \(x\mid f\), so
\(xu,v\) is a homogeneous basis of \(D(\A,\mm)\). Since
\((\prod_{H'\ne H}\alpha_{H'}^{m_{H'}})\partial_y\in D(\A,\mm)\) is not
divisible by \(x\), neither is \(v\). Its \(\partial_x\)-component
vanishes on \(x=0\), so \(v|_{x=0}\) is a nonzero scalar multiple of
\(y^e\partial_y\) with \(e=\wt(v)+1\).
\end{proof}

For each codimension-two intersection \(K\in\A^H\), localize at the
generic point of \(K\) by projecting to the two-dimensional quotient
plane \(V/K\), in which the hyperplanes of \(\A\) containing \(K\) form
a line multiarrangement. Applying \cref{lem:ranktwo} to the
image of \(H\) in \(V/K\) defines the \emph{Euler multiplicity}
\(m_K^E=e\). Because at least one hyperplane \(H'\ne H\) contains \(K\),
a nonzero constant vector field in \(V/K\) cannot be tangent to both
\(H\) and \(H'\), so \(m_K^E\geq1\). On the other hand, the tangential
derivation
\((\prod_{H'\supset K,\,H'\ne H}\alpha_{H'}^{m_{H'}})\partial_y\) has
polynomial degree \(m_K^Z\) and restricts on \(H\) to a multiple of
\(y^{m_K^E}\partial_y\). This gives the inequality
\begin{equation}\label{eq:Emultbound}
 1\leq m_K^E\leq m_K^Z.
\end{equation}

The Euler multiplicities describe the center of the modification
explicitly.

\begin{proposition}[{\cite[Thms.~0.4 and~0.6]{ATW}}]\label{prop:restrictioncenter}
If \((\A,\mm)\) and its deletion \((\A,\mm')\) along \(H\) are free, the
anchor identifies the algebroid \(F=\im(j|_H)\) of the center with the
module \(D(\A^H,\mm^E)\) of logarithmic derivations of the restricted
arrangement with its Euler multiplicities. In particular, the
multiarrangement \((\A^H,\mm^E)\) is free.
\end{proposition}

\begin{proof}
Outside \(\A^H\), the anchor of \(F\) is an isomorphism onto \(TH\).
Since \(F\) is locally free over \(S_H=S/(x)\), its anchor embeds \(F\)
as an \(S_H\)-submodule of \(\Der S_H\). At the height-one
prime \((\bar\alpha_K)\subset S_H\) of each \(K\in\A^H\), only the
hyperplanes containing \(K\) are non-units, and \cref{lem:ranktwo}
applied in \(V/K\) shows that the localized image of \(E\) in
\(\Der S_H\) is
\[
 S_{H,(\bar\alpha_K)}\,\bar\alpha_K^{m_K^E}\partial_{\bar\alpha_K}
 \;\oplus\;
 \bigoplus_{j=2}^{n-1}S_{H,(\bar\alpha_K)}\partial_{y_j}
 =D(\A^H,\mm^E)_{(\bar\alpha_K)}.
\]
To obtain a global homogeneous basis of \(F\), let \(\mathfrak m_H\)
be the maximal ideal of the origin in \(S_H\) and lift a homogeneous
basis of \(F/\mathfrak m_HF\) to \(F\). These lifts generate \(F\):
after subtracting a linear combination of the lifts of the same weight,
any homogeneous element lies in \(\mathfrak m_HF\). It is therefore
a sum of linear coordinate functions on \(H\) times elements of \(F\)
of smaller weight. Induction applies because \(F\) is bounded below
in weight. Local freeness shows that
\(\dim_\C F/\mathfrak m_HF=n-1\), so the resulting surjection from a
free \(S_H\)-module of rank \(n-1\) to \(F\) has zero kernel: after
passing to the fraction field it is an isomorphism, and its source is
torsion-free. Thus the lifts form an \(S_H\)-basis.

As in the proof of \cref{prop:determinant}, both \(F\) and
\(D(\A^H,\mm^E)\) are the
intersections of their localizations at the height-one primes of
\(S_H\): the module \(F\) because it is free, and \(D(\A^H,\mm^E)\)
because it is cut out of \(\Der S_H\) by divisibility conditions.
Since these localizations agree, \(F=D(\A^H,\mm^E)\), and in particular
the multiarrangement \((\A^H,\mm^E)\) is free.
\end{proof}

\subsection{The canonical complex and logarithmic twists}
\label{subsec:canonicaltwist}
Dotsenko's logarithmic twists appear as soon as we write the Lie derivative \(\mathcal L_{Q_E}\) in a
global volume form. Let \(E\subset\Der S\) be any free rank-\(n\) Lie
algebroid with global basis \(X_1,\ldots,X_n\). Set
\[
 A=\bigl(X_j(z_i)\bigr)_{1\leq i,j\leq n},\qquad
 \Delta=\det A\ne0,
\]
and write \([X_i,X_j]=\sum_kc_{ij}^kX_k\). Differentiating the matrix
\(A\) along \(X_i\) gives the matrix identity
\(X_i(A)=(\operatorname{Jac}X_i)A+A(c_{ij}^k)_{k,j}\).
We multiply this identity on the left by \(A^{-1}\) over the field
of rational functions and take the trace. Jacobi's determinant formula
then gives
\[
 \frac{X_i(\Delta)}{\Delta}
 =\operatorname{div}_{\nu}X_i+\sum_{j=1}^n c_{ij}^j.
\]
Comparing this with \eqref{eq:Bercoefficient}, we see that in the global
generator \(\beta=(X_1\wedge\cdots\wedge X_n)\otimes\nu\) of
\(\KK_{E[1]}\), the Lie derivative \(\mathcal L_{Q_E}\) multiplies by
the logarithmic derivative of the anchor determinant:
\begin{equation}\label{eq:canonicaltwist}
 \nabla^{\KK_{E[1]}}_{Q_E}\beta
   =\gamma_\beta\beta,
 \qquad \gamma_\beta=\frac{Q_E\Delta}{\Delta}.
\end{equation}
In the language of \(Q\)-divisors, \eqref{eq:canonicaltwist} says that
\(\Delta=0\) is a \(Q_E\)-divisor on \(E[1]\), with \(1\)-form
\(\gamma_\beta\). Hence \(\beta\mapsto\Delta\otimes1\) is an isomorphism
of \(Q_E\)-modules from \(\KK_{E[1]}\) onto the ideal of this
divisor, shifted by \(\kk{-n}{0}\):
\[
 \KK_{E[1]}\xrightarrow{\ \sim\ }(\Delta)\otimes_\C\kk{-n}{0}
 \subset\OO_{E[1]}\otimes_\C\kk{-n}{0}.
\]
The coordinate volume form of \(T[1]V\) is \(Q\)-invariant and has
degree \(-n\). Passing to the relative canonical line bundle of the
anchor map therefore cancels this shift:
\[
 \KK_{E[1]/T[1]V}\simeq(\Delta).
\]
This is the ideal of \(\Delta=0\), as in
\cref{thm:supermodification}(a).

When \(E=E_{\mm}\) is the algebroid of a free multiarrangement, choose a
homogeneous basis \(X_1,\ldots,X_n\) normalized so that \(\Delta=P_{\mm}\).
Then the generator \(\beta\) of \(\KK_{E_{\mm}[1]}\) has degree \(-n\)
and weight \(\sum_i\wt X_i+n=\sum_i d_i=|\mm|\), and its \(1\)-form is
\(\gamma_\beta=\dd P_{\mm}/P_{\mm}=\sum_{H\in\A}m_H\,\dd\alpha_H/\alpha_H\).
Taking global sections of this map, \(\omega\beta\mapsto P_{\mm}\omega\),
identifies the canonical complex \(\BB(E_{\mm})\) with a subcomplex of
polynomial differential forms:
\begin{equation}\label{eq:canonicalrational}
 \BB(E_{\mm})
 \simeq\bigl(P_{\mm}\Omega^\bullet(\A,\mm),\dd\bigr)
                       \otimes_\C\kk{-n}{0}.
\end{equation}

To incorporate auxiliary residue parameters
\(\lambda=(\lambda_H)_{H\in\A}\in\C^{\A}\), let \(L_\lambda\) be the
trivial even graded \(Q_{E_{\mm}}\)-line bundle on \(E_{\mm}[1]\) whose
global generator \(u\) has degree and weight zero, with operator
\begin{equation}\label{eq:logline}
 \nabla^{L_\lambda}_{Q_E}u=\gamma_\lambda u,
 \qquad
 \gamma_\lambda=
       \sum_{H\in\A}\lambda_H\frac{Q_E\alpha_H}{\alpha_H}.
\end{equation}
Each hyperplane \(\alpha_H=0\) is a \(Q_E\)-divisor on
\(E_{\mm}[1]\), since \(X\alpha_H\in\alpha_HS\) for every logarithmic
derivation \(X\), and the \(Q_E\)-action on its ideal has
\(1\)-form \(Q_E\alpha_H/\alpha_H\). For
\(\lambda\in\Z_{\geq0}^{\A}\), put
\[
 h_\lambda=\prod_{H\in\A}\alpha_H^{\lambda_H},
 \qquad s_\lambda=\sum_{H\in\A}\lambda_H.
\]
The map \(u\mapsto h_\lambda\otimes1\) gives a degree- and
weight-preserving isomorphism of \(Q_E\)-line bundles
\[
 L_\lambda\simeq(h_\lambda)\otimes_\C\kk{0}{-s_\lambda},
\]
where \((h_\lambda)\subset\OO_{E_{\mm}[1]}\) is the ideal of
the \(Q_E\)-divisor \(\sum_H\lambda_HH\), with its natural weight
grading. For general \(\lambda\), the generator \(u\) plays the role
of the multivalued function \(\prod_H\alpha_H^{\lambda_H}\), and the
corresponding module \(Su\) is Dotsenko's monodromy module.
Writing \(\omega_\mu=\sum_{H\in\A}\mu_H\,\dd\alpha_H/\alpha_H\) for any
\(\mu\in\C^\A\), tensoring \(\KK_{E_{\mm}[1]}\) with \(L_\lambda\) adds
the \(1\)-forms \(\gamma_\beta+\gamma_\lambda=\omega_{\mm+\lambda}\) in
the generator \(\beta\otimes u\), giving the isomorphism of complexes
\begin{equation}\label{eq:twistdictionary}
 \BB(E_{\mm};L_\lambda)
 \simeq
 \bigl(\Omega^\bullet(\A,\mm),
                    \dd+\omega_{\mm+\lambda}\wedge\bigr)
                         \otimes_\C\kk{-n}{|\mm|}.
\end{equation}
Under \eqref{eq:twistdictionary}, a logarithmic \(p\)-form of weight
\(w\) sits in degree \(p-n\) and weight \(w+|\mm|\). In this way,
Dotsenko's twisted logarithmic de Rham complex becomes the canonical
complex twisted by the \(Q\)-line bundle \(L_\lambda\).

The rank-one algebroid of \cref{ex:rankone} corresponds to the
multiarrangement \(z^c=0\), with dual odd coordinate
\(\xi=\dd z/z^c\). Its canonical cohomology has Hilbert series
\(q+q^2+\cdots+q^{c-1}\), with value zero when \(c=1\).

\subsection{The logarithmic description of the restriction sequence}
\label{subsec:DR}
It remains to compute the \(Q_F\)-action on the conormal
Berezinian \(\RR_i\), which carries the residue shift. Let
\(E=E_{\mm}\) and \(E'=E_{\mm'}\) be the algebroids of a free deletion
pair along \(H=\{x=0\}\). By \cref{prop:restrictioncenter}, the center
of the modification is \(Z=F[1]\) with \(F=E_{\mm^E}\) over \(H\). When
\(m_H\geq2\), any parameter
vector \(\lambda\in\C^\A\) defines \(L_\lambda\) on \(E'[1]\). When
\(m_H=1\), we assume \(\lambda_H=0\) so that the deleted hyperplane
contributes no logarithmic pole on \(E'[1]\). In either case,
\(J^*L_\lambda=L_\lambda\) on \(E[1]\).

\begin{proposition}\label{prop:restrictionline}
For a free deletion pair along \(H\), define the restricted residue
parameters on \(\A^H\) and the weight shift by
\[
 \lambda_K^Z=
   \sum_{\substack{H'\in\A\setminus\{H\}\\H'\cap H=K}}\lambda_{H'},
 \qquad
 \lambda^E=\mm^Z-\mm^E+\lambda^Z,
 \qquad
 b=|\mm'|-|\mm^E|.
\]
Then there are canonical isomorphisms of graded \(Q_F\)-line bundles on
\(F[1]\):
\begin{equation}\label{eq:restrictionbundleisom}
 \RR_i\simeq L_{\mm^Z-\mm^E}\otimes_\C\kk{-1}{b},
 \qquad
 \RR_i\otimes_{\OO_{F[1]}}i^*L_\lambda
       \simeq L_{\lambda^E}\otimes_\C\kk{-1}{b},
\end{equation}
where the coefficient line bundles \(L_\mu\) have even generators of
degree and weight zero and \(\kk{-1}{b}\) has odd parity. Explicitly,
\(\RR_i\) has a homogeneous generator \(\kappa\) satisfying
\begin{equation}\label{eq:Rarrangement}
 \nabla^{\RR_i}_{Q_F}\kappa=\gamma_\kappa\kappa,
 \qquad
 \gamma_\kappa=
   \sum_{K\in\A^H}(m_K^Z-m_K^E)
                       \frac{Q_F\bar\alpha_K}{\bar\alpha_K},
 \quad |\kappa|=-1,
 \quad \wt\kappa=b.
\end{equation}
It follows that the geometric deletion--restriction sequence
\eqref{eq:arrintrinsiccomplex} takes the form
\begin{equation}\label{eq:arrBerexact}
 0\longrightarrow\BB(E;L_\lambda)
 \longrightarrow\BB(E';L_\lambda)
 \longrightarrow\BB(F;L_{\lambda^E})
                   \otimes_\C\kk{-1}{b}
 \longrightarrow0.
\end{equation}
\end{proposition}

\begin{proof}
Choose generators \(\beta_{E'}\) of \(\KK_{E'[1]}\) and \(\beta_F\) of
\(\KK_{F[1]}\) built from homogeneous bases as in
\cref{subsec:canonicaltwist}, normalized so that
\(\Delta_{E'}=P_{\mm'}\) and \(\Delta_F=P_{\mm^E}\).
By conormal adjunction \eqref{eq:adjunction},
\(i^*\beta_{E'}=\beta_F\otimes\kappa\) defines a homogeneous global
generator \(\kappa\) of \(\RR_i\) with \(1\)-form
\(\gamma_\kappa=i^*\gamma_{\beta_{E'}}-\gamma_{\beta_F}\).

For every hyperplane \(H'\ne H\), the restriction \(\alpha_{H'}|_H\) is
a nonzero scalar multiple of \(\bar\alpha_{H'\cap H}\), so the factors
of \(P_{\mm'}\) with \(H'\ne H\) contribute
\(\sum_{K\in\A^H}m_K^Z\,Q_F\bar\alpha_K/\bar\alpha_K\) to
\(i^*\gamma_{\beta_{E'}}\). If \(m_H=1\), the polynomial \(P_{\mm'}\)
has no factor \(x\), so \(H\) contributes no term. If \(m_H\geq2\),
every local section of \(F\) lifts to a section \(w\) of \(E\), and
\(w(x)/x\in x^{m_H-1}S\subseteq xS\). In this case \(Q_{E'}x/x\) is
regular and its pullback to \(F[1]\) vanishes. In both cases, we have
\(i^*\gamma_{\beta_{E'}}=\sum_{K\in\A^H}m_K^Z\,Q_F\bar\alpha_K/\bar\alpha_K\).
Subtracting
\(\gamma_{\beta_F}=\sum_{K\in\A^H}m_K^E\,Q_F\bar\alpha_K/\bar\alpha_K\)
gives \eqref{eq:Rarrangement}, with degree \(-n-(-(n-1))=-1\) and weight
\(|\mm'|-|\mm^E|=b\).

The same calculation gives \(i^*L_\lambda\simeq L_{\lambda^Z}\), where
for \(m_H=1\) the standing assumption \(\lambda_H=0\) removes the
\(H\)-term. Tensoring this with the first isomorphism in
\eqref{eq:restrictionbundleisom} adds the residues
\((\mm^Z-\mm^E)+\lambda^Z=\lambda^E\), proving the second isomorphism in
\eqref{eq:restrictionbundleisom} and converting
\eqref{eq:arrintrinsiccomplex} into \eqref{eq:arrBerexact}.
\end{proof}

By \cref{prop:restrictionline}, Dotsenko's parameter rule
\begin{equation}\label{eq:totaltwist}
  \mm^E+\lambda^E=\mm^Z+\lambda^Z
\end{equation}
is simply the additivity of the \(1\)-forms \(\gamma\) under conormal
adjunction. Indeed, the restricted canonical line bundle
\(i^*\KK_{E'[1]}\) has residues \(\mm^Z\), the canonical line bundle of
the restricted algebroid \(F\) has residues \(\mm^E\), and their
difference \(\mm^Z-\mm^E\) is carried by the conormal Berezinian
\(\RR_i\). Since \(\mm^Z-\mm^E\geq0\) by \eqref{eq:Emultbound}, put
\[
 h=\prod_{K\in\A^H}\bar\alpha_K^{\,m_K^Z-m_K^E},
 \qquad s=\sum_{K\in\A^H}(m_K^Z-m_K^E).
\]
Including the weight shift in the divisor interpretation of
\(L_{\mm^Z-\mm^E}\), we obtain
\[
 \RR_i\simeq(h)\otimes_\C\kk{-1}{b-s}
          =(h)\otimes_\C\kk{-1}{m_H-1},
\]
since \(|\mm^Z|=|\mm|-m_H\) and \(|\mm'|=|\mm|-1\).
Here \((h)\subset\OO_{F[1]}\) is the ideal of the
\(Q_F\)-divisor \(\sum_{K\in\A^H}(m_K^Z-m_K^E)K\), with its natural
weight grading.

Translating \eqref{eq:arrBerexact} into logarithmic differential forms
now recovers the twisted deletion--restriction sequence.

\begin{corollary}\label{cor:logrestriction}
Under the hypotheses of \cref{prop:restrictionline}, the isomorphism
\eqref{eq:twistdictionary} turns \eqref{eq:arrBerexact}, after
forgetting weights, into the short exact sequence of twisted
logarithmic de Rham complexes
\begin{equation}\label{eq:twistedDR}
\begin{split}
 0\longrightarrow
 &\bigl(\Omega^\bullet(\A,\mm),
                 \dd+\omega_{\mm+\lambda}\wedge\bigr)
 \xrightarrow{\ x\cdot\ }
 \bigl(\Omega^\bullet(\A,\mm'),
                 \dd+\omega_{\mm'+\lambda}\wedge\bigr)\\
 &\xrightarrow{\ \rho_H\ }
 \bigl(\Omega^\bullet(\A^H,\mm^E),
                 \dd+\omega_{\mm^E+\lambda^E}\wedge\bigr)
 \longrightarrow0,
\end{split}
\end{equation}
where \(\rho_H\) is tangential restriction of rational differential
forms to \(H\). Retaining weights tensors the first term of
\eqref{eq:twistedDR} with \(\kk{0}{1}\) and leaves the other two terms
unshifted.
\end{corollary}

\begin{proof}
Under \eqref{eq:twistdictionary}, the constant shift factors on the
three terms of \eqref{eq:arrBerexact} are
\[
 \kk{-n}{|\mm|},\qquad \kk{-n}{|\mm'|},\qquad
 \kk{-(n-1)}{|\mm^E|}\otimes\kk{-1}{b}
       =\kk{-n}{|\mm'|}.
\]
Cancelling \(\kk{-n}{|\mm'|}\) on the right leaves \(\kk{0}{1}\) on the
first term and introduces no signs. In bases
\(E=(xb_0,b_1,\ldots,b_{n-1})\) and \(E'=(b_0,b_1,\ldots,b_{n-1})\)
adapted to the modification, with dual odd coordinates satisfying
\(J^*\eta_0=x\xi_0\), the local formula
\eqref{eq:taulocal} for \(\tau_J\) sends
\((f_0+\xi_0f_1)\beta_X\otimes J^*u\mapsto(xf_0+\eta_0f_1)\beta_Y\otimes u\).
Since \(\xi_0=x^{-1}\eta_0\) as rational \(1\)-forms and
\(\beta_X=x\beta_Y\), both summands are multiplied
by \(x\) in the ambient space of rational differential forms, giving
\(x\Omega^\bullet(\A,\mm)\subseteq\Omega^\bullet(\A,\mm')\). At the
generic point of \(H\), away from the other hyperplanes, we may take
\[
 E'=(x^{m_H-1}\partial_x,\partial_{y_1},\ldots,\partial_{y_{n-1}}),
 \qquad \eta_0=\frac{\dd x}{x^{m_H-1}}.
\]
Quotienting by \(\mathcal I=(x,\eta_0)\) kills this logarithmic normal
generator and restricts the tangential coefficients to \(x=0\). It
therefore agrees with \(\rho_H\) at the generic point of \(H\). Since
the target embeds in the rational differential forms on \(H\), the two
maps agree globally.
\end{proof}

For reduced arrangements (\(\mm=\bI\), meaning every \(m_H=1\)), the
exact sequence of logarithmic \(1\)-forms goes back to Ziegler
\cite{ZieglerForms}. Abe and Denham
\cite{AD} extended it to all exterior
degrees and multiarrangements, showing that \(\rho_H\) is surjective
whenever \((\A,\mm)\) is free, even without assuming that the deletion
\((\A,\mm')\) is free. Dotsenko \cite{Dotsenko} then upgraded
their sequence to the twisted complexes \eqref{eq:twistedDR} for
\(m_H\geq2\). When
both \((\A,\mm)\) and \((\A,\mm')\) are free, we now see that
\eqref{eq:twistedDR} is simply the coordinate expression of the
modification sequence \eqref{eq:Berexact-sheaf}.

\begin{example}\label{ex:conormal}
To see all three \(Q\)-line bundles at work, we compute their operators
in a two-dimensional basis and trace how they produce the hit quotient
\(W_2\). Consider the two-variable hit multiarrangement in \(\C^2\) with
defining polynomial \(P=x^2y^2(x-y)\), and delete one copy of
\(H=\{x=0\}\) so that \(P'=xy^2(x-y)\). The deletion \(E'\) and the
original algebroid \(E\) have homogeneous bases
\[
 b_0=x(x-y)\partial_x,\quad
 b_1=x^2\partial_x+y^2\partial_y
 \qquad\text{and}\qquad
 xb_0,\quad b_1,
\]
with determinants \(P'\) and \(P\). Let \(\eta,\psi\) be the odd
coordinates on \(E'[1]\) dual to \(b_0,b_1\). The modification
\(J:E[1]\to E'[1]\) sets \(J^*\eta=x\xi\), and its center \(Z=F[1]\) is
cut out by \(x=\eta=0\), where \(F=\C[y]\,y^2\partial_y\) over
\(H=\operatorname{Spec}\C[y]\). The Euler multiplicity at the origin of
\(H\) is \(m^E=2\), whereas \((P'/x)|_{x=0}=-y^3\) gives the Ziegler
multiplicity \(m^Z=3\).

In the volume forms \(\beta_{E'}\) and \(\beta_F\) built from the bases
above and from \(\dd x\wedge\dd y\) and \(\dd y\), conormal adjunction
\(i^*\beta_{E'}=\beta_F\otimes\kappa\) defines the generator
\(\kappa\) of \(\RR_i\). On \(F[1]\), the homological field is
\(Q_F=y^2\psi\partial_y\), and the \(1\)-forms of \(i^*\KK_{E'[1]}\),
\(\KK_{F[1]}\), and \(\RR_i\) are
\[
 i^*\gamma_{\beta_{E'}}=3y\psi,\qquad
 \gamma_{\beta_F}=2y\psi,\qquad
 \gamma_\kappa=(3-2)y\psi=y\psi,\quad |\kappa|=-1,\quad\wt\kappa=4-2=2.
\]
If we also include \(L_\lambda\) with residue parameters
\(\lambda_x,\lambda_y,\lambda_d\) on \(x=0,y=0,x-y=0\), then
\(i^*(Q_{E'}x/x)=0\) while both \(Q_{E'}y/y\) and \(Q_{E'}(x-y)/(x-y)\)
restrict to \(Q_Fy/y=y\psi\), so \(i^*L_\lambda\simeq L_{\lambda_y+\lambda_d}\)
and
\[
 \RR_i\otimes i^*L_\lambda
      \simeq L_{1+\lambda_y+\lambda_d}\otimes_\C\kk{-1}{2}.
\]
The geometric deletion--restriction sequence \eqref{eq:arrBerexact} is
therefore
\[
 0\longrightarrow\BB(E;L_\lambda)
 \longrightarrow\BB(E';L_\lambda)
 \longrightarrow
 \BB(F;L_{1+\lambda_y+\lambda_d})\otimes_\C\kk{-1}{2}
 \longrightarrow0,
\]
where the restricted differential on \(\Omega^\bullet(\A^H,\mm^E)\) is
\(\dd+(3+\lambda_y+\lambda_d)\,\dd y/y\wedge\). Its total residue is the
sum of the canonical residue \(m^E=2\) of \(F\), the conormal Berezinian
residue \(m^Z-m^E=1\) of \(\RR_i\), and the pullback residue
\(\lambda^Z=\lambda_y+\lambda_d\) of \(i^*L_\lambda\).

When \(\lambda=0\), the algebroid \(E\) above is the
two-variable hit algebroid \(E_2\) of \eqref{eq:introEn}, and we can
see the two classes \([xy]\) and \([xy^2]\) of \(W_2\) emerge from two
successive modifications:
\begin{enumerate}[label=(\arabic*)]
\item The first modification \(E_2\to E'\) above has center
\(F=\C[y]y^2\partial_y\) on \(x=0\) twisted by
\(\RR_i\simeq L_1\otimes\kk{-1}{2}\). The complex \(\BB(F;L_1)\) is
\(h(y)(y^2\partial_y\otimes\dd y)\mapsto\bigl((y^2h)'+yh\bigr)\dd y\),
which sends \(y^j\mapsto(j+3)y^{j+1}\dd y\) (\(j\geq0\)). Hence
\(H^{-1}\BB(F;L_1)=0\) and \(H^0\BB(F;L_1)=\C[\dd y]\) in weight \(1\).
After tensoring with \(\kk{-1}{2}\), this contributes a one-dimensional
class of weight \(1+2=3\) (corresponding to \([xy^2]\)) to
\(H^0\BB(E_2)\).
\item Next, modify \(E'\) by lowering the multiplicity of \(y=0\) from
\(2\) to \(1\), obtaining \(E''\) with defining polynomial
\(P''=xy(x-y)\). On the center \(F'=\C[x]x^2\partial_x\) along \(y=0\),
we now have \(m^Z=2\) (since \((P''/y)|_{y=0}=x^2\)) and \(m^E=2\), so
\(m^Z-m^E=0\) and \(\RR_{i'}\simeq L_0\otimes\kk{-1}{1}\) has zero
residue. The differential \(h(x)\mapsto(x^2h)'\dd x\) on \(F'\) leaves
\(H^0\BB(F')=\C[\dd x]\) in weight \(1\). After tensoring with
\(\kk{-1}{1}\), this contributes a one-dimensional class of weight
\(1+1=2\) (corresponding to \([xy]\)).
\item Finally, \(E''\) is the reduced arrangement \(xy(x-y)=0\), which
contains the Euler vector field \(x\partial_x+y\partial_y\). By Cartan's
formula \eqref{eq:Cartan}, \(\BB(E'')\) is acyclic.
\end{enumerate}
It follows that \(H^{-1}\BB(E_2)=H^{-2}\BB(E_2)=0\) and
\(\Hilb(H^0\BB(E_2),q)=q^2+q^3\), recovering our calculation of \(W_2\)
in \cref{subsec:hitproblem}.
\end{example}

\medskip

For a reduced arrangement (\(\mm=\bI\)), the Euler multiplicity
on any restriction \(\A^H\) is identically \(\mm^E=\bI\), because the Euler
vector field is tangent to every hyperplane and restricts on \(H\) to
the Euler field of \(H\). In that case, Abe's polynomial \cite{Abe} is
\[
 B_H=\frac{P_{\A\setminus\{H\}}|_H}{P_{\A^H}}
    =c\prod_{K\in\A^H}\bar\alpha_K^{\,m_K^Z-1},
 \qquad c\in\C^\times.
\]
For a free deletion pair of a reduced arrangement, contracting
multivectors with \(\dd x\) and restricting to \(H\) gives the exact
sequence of \(S\)-modules
\[
 0\longrightarrow\Lambda^p_S D(\A)
 \longrightarrow\Lambda^p_S D(\A\setminus\{H\})
 \xrightarrow{\ \iota_{\dd x}|_H\ }
 B_H\Lambda^{p-1}_{S_H}D(\A^H)\longrightarrow0,
 \qquad 1\leq p\leq n,
\]
which is the free case of Abe's \(B\)-sequence. In our
supergeometric setting, since \(\mm^E=\bI\), formula \eqref{eq:Rarrangement}
becomes
\[
 \gamma_\kappa=\frac{Q_F(B_H)}{B_H}.
\]
The \(1\)-form \(\gamma_\kappa\) of the conormal Berezinian
\(\RR_i\) of a reduced deletion pair is therefore the
logarithmic derivative of Abe's polynomial \(B_H\).

\section{Proof of the rational hit theorem}\label{sec:hit}

We now prove the rational hit theorem (\cref{thm:introhit}).
Supergeometry enters Dotsenko's argument at two points: it identifies
the hit quotient \(W_n\) with the degree-zero cohomology of the
canonical complex of the hit algebroid, and it explains the shift of
residue parameters under restriction by the conormal Berezinian
\(\RR_i\). The concentration and character calculations follow
Dotsenko. An induction on the
dimension and the coordinate multiplicities shows that the cohomology
is concentrated in degree zero. The equivariant Euler characteristic
then gives the graded character of \(W_n\). We compute the connecting
homomorphisms to obtain the monomial basis, and compare this argument
with Dotsenko's use of Malyshev's simplex lemma. We work over \(\C\)
and descend to \(\Q\) at the end of the section.

\subsection{The canonical complex of the hit algebroid}
Recall from \cref{sec:intro} that the hit algebroid \(E_n\) is the Lie
algebroid of the hit multiarrangement in \(V=\C^n\), which assigns
multiplicity two to each coordinate hyperplane \(z_i=0\) and
multiplicity one to each diagonal hyperplane \(z_i=z_j\). Over \(\C\),
we have \(J_n=z_1\cdots z_nS\) and \(W_n=J_n/\sum_{k\geq1}D_kJ_n\). The
following proposition makes precise the three steps of Dotsenko's
reduction described in \cref{sec:intro}.

\begin{proposition}\label{prop:hitcanonical}
The vector fields \(D_1,\ldots,D_n\) form a homogeneous \(S\)-basis of
\(E_n\), and there is a weight-graded \(\mathfrak S_n\)-equivariant
isomorphism
\begin{equation}\label{eq:hitH0}
 W_n\simeq H^0\BB(E_n)\otimes\sgn.
\end{equation}
\end{proposition}

\begin{proof}
For every \(k\geq1\), we have \(D_k(z_i)=z_i^{k+1}\in z_i^2S\) and
\(D_k(z_i-z_j)=z_i^{k+1}-z_j^{k+1}\in(z_i-z_j)S\), so \(D_k\in E_n\).
By the Vandermonde determinant,
\[
 \det\bigl(D_j(z_i)\bigr)_{1\leq i,j\leq n}
  =\pm\prod_{i=1}^n z_i^2\prod_{1\leq i<j\leq n}(z_i-z_j),
\]
so \(D_1,\ldots,D_n\) is a basis of \(E_n\) by \cref{prop:determinant}.

In one variable, the differential \(\dd:z\C[z]\to\C[z]\,\dd z\) is a
weight-preserving isomorphism that intertwines the action of
\(z^{k+1}\partial_z\) on functions with its Lie derivative on
\(1\)-forms. Its \(n\)-fold tensor power is the
\(\mathfrak S_n\)-equivariant, weight-preserving isomorphism
\[
 J_n\xrightarrow{\ \sim\ }\Omega^n(V)\otimes\sgn,\qquad
 z^a\longmapsto
 \left(\prod_{i=1}^n a_i\right)z_1^{a_1-1}\cdots z_n^{a_n-1}
       \nu\otimes1,
\]
where \(\sgn\) records the sign of permuting the \(1\)-forms
\(\dd z_i\). It intertwines \(D_k\) with \(\mathcal L_{D_k}\), so it maps
\(\sum_kD_kJ_n\) onto \(\sum_k\mathcal L_{D_k}\Omega^n(V)\).

By \eqref{eq:boundary}, the last differential of \(\BB(E_n)\) is
\[
 \partial:\BB^{-1}(E_n)=E_n\otimes_S\Omega^n(V)
       \longrightarrow\BB^0(E_n)=\Omega^n(V),
 \qquad X\otimes\sigma\longmapsto\mathcal L_X\sigma.
\]
It is well defined on the tensor product over \(S\) because, by
Cartan's formula, every top form \(\sigma\) satisfies
\begin{equation}\label{eq:balance}
 \mathcal L_{fX}\sigma
   =\dd\iota_{fX}\sigma
   =\dd\iota_X(f\sigma)
   =\mathcal L_X(f\sigma)
 \qquad(f\in S,\ X\in\Der S).
\end{equation}
For the same reason, since \(D_1,\ldots,D_n\) is a basis of \(E_n\) and
every \(D_k\) lies in \(E_n\), the image of \(\partial\) is
\[
 \im\partial
       =\sum_{i=1}^n\mathcal L_{D_i}\Omega^n(V)
       =\sum_{k\geq1}\mathcal L_{D_k}\Omega^n(V).
\]
Comparing cokernels gives \eqref{eq:hitH0}.
\end{proof}

\subsection{A family closed under coordinate restriction}
To induct on the dimension and the coordinate multiplicities, we embed
\(E_n\) into a family of multiarrangements introduced by Dotsenko. The
case \(m=1\) suffices for
\cref{thm:introhit}, and general \(m\geq1\) is used for the monomial
reflection groups in \cref{sec:monomial}.

Fix integers \(m,n\geq1\) and coordinate multiplicities
\(c=(c_1,\ldots,c_n)\) with \(1\leq c_i\leq m+1\). Let \(E_{m,c}\) be
the logarithmic algebroid of the multiarrangement in \(\C^n\)
consisting of
\[
 \begin{aligned}
 \{z_i=0\}&\quad\text{with multiplicity }c_i
       &&(1\leq i\leq n),\\
 \{z_i=\zeta z_j\}&\quad\text{with multiplicity }1
       &&(1\leq i<j\leq n,\ \zeta^m=1),
 \end{aligned}
\]
and put
\begin{equation}\label{eq:family}
 G_c=\prod_{i=1}^n z_i^{c_i-1},\qquad
 s_c=\sum_{i=1}^n(c_i-1),\qquad
 \Theta_k=\sum_{i=1}^n z_i^{mk+1}\partial_i.
\end{equation}
For \(m=1\) and \(c=(2,\ldots,2)\), we recover \(E_{1,c}=E_n\).

\begin{proposition}[{\cite[Props.~17--18]{Dotsenko}}]
\label{prop:family}
The algebroid \(E_{m,c}\) is free over \(S\) with homogeneous basis
\begin{equation}\label{eq:familyframe}
 G_c\eps,\quad\Theta_1,\ldots,\Theta_{n-1}.
\end{equation}
If \(c_n\geq2\), put \(c'=(c_1,\ldots,c_{n-1},c_n-1)\) and
\(H=\{z_n=0\}\simeq\C^{n-1}\). Then \(E_{m,c}\) is the elementary
modification of \(E_{m,c'}\) along the subbundle
\(F\subset E_{m,c'}|_H\) spanned by the restrictions of
\(\Theta_1,\ldots,\Theta_{n-1}\), and the anchor identifies \(F\) with
the algebroid \(E_{m,(m+1,\ldots,m+1)}\) on \(H\).
\end{proposition}

\begin{proof}
Since \(1\leq c_i\leq m+1\), both \(G_c\eps\) and \(\Theta_k\)
(\(k\geq1\)) satisfy \(X(z_i)\in z_i^{c_i}S\). Moreover,
\(\eps(z_i-\zeta z_j)=z_i-\zeta z_j\) and
\(\Theta_k(z_i-\zeta z_j)=z_i^{mk+1}-\zeta z_j^{mk+1}\in(z_i-\zeta z_j)S\)
when \(\zeta^m=1\), so the fields \eqref{eq:familyframe} lie in
\(E_{m,c}\). Factoring \(G_c\) out of the first column and \(z_i\) out of
the \(i\)th row of their coefficient matrix leaves the Vandermonde
determinant in \(z_1^m,\ldots,z_n^m\), so
\[
 \det(G_c\eps,\Theta_1,\ldots,\Theta_{n-1})
  =\pm\prod_{i=1}^n z_i^{c_i}\prod_{1\leq i<j\leq n}(z_i^m-z_j^m),
\]
and \eqref{eq:familyframe} is a basis by \cref{prop:determinant}.

Now let \(c_n\geq2\) and put \(t=z_n\), so that \(G_c=tG_{c'}\). In the
bases \eqref{eq:familyframe} of \(E_{m,c}\) and \(E_{m,c'}\), the
inclusion \(E_{m,c}\hookrightarrow E_{m,c'}\) has matrix
\(\operatorname{diag}(t,1,\ldots,1)\), so \(E_{m,c}\) is the elementary
modification of \(E_{m,c'}\) along \(F\) by
\eqref{eq:bundlemodificationframe}. The anchor maps the restriction of
\(\Theta_k\) to the vector field
\(\bar\Theta_k=\sum_{i<n}z_i^{mk+1}\partial_i\) on \(H\). The
coefficient determinant of \(\bar\Theta_1,\ldots,\bar\Theta_{n-1}\) is
\[
 \pm\prod_{i=1}^{n-1}z_i^{m+1}
                  \prod_{1\leq i<j\leq n-1}(z_i^m-z_j^m),
\]
so by \cref{prop:determinant} these fields form a basis of
\(E_{m,(m+1,\ldots,m+1)}\). (For \(n=1\), \(F\) is the zero algebroid
on the point \(H=\{0\}\).)
\end{proof}

For \(\lambda=(\lambda_1,\ldots,\lambda_n)\in\C^n\), let \(L_\lambda\)
be the \(Q\)-line bundle of \eqref{eq:logline} with residue
\(\lambda_i\) on the coordinate hyperplane \(z_i=0\) and residue \(0\)
on every skew-diagonal hyperplane \(z_i=\zeta z_j\). Its generator
\(u\), of degree and weight zero, satisfies
\begin{equation}\label{eq:parameterbundle}
 \nabla^{L_\lambda}_{Q}u=\gamma_\lambda u,
 \qquad
 \gamma_\lambda=\sum_{i=1}^n\lambda_i\frac{Qz_i}{z_i}.
\end{equation}
Applying \cref{prop:restrictionline} to the modifications of
\cref{prop:family} gives the exact sequences that drive the induction.

\begin{proposition}\label{prop:familysequence}
Let \(c_n\geq2\). For the elementary modification
\(E_{m,c}\hookrightarrow E_{m,c'}\) of \cref{prop:family}, the
deletion--restriction sequence \eqref{eq:arrBerexact} reads
\begin{equation}\label{eq:familyseq}
\begin{split}
 0\longrightarrow\BB(E_{m,c};L_\lambda)
 \longrightarrow\BB(E_{m,c'};L_\lambda)
 \longrightarrow
 \BB(E_{m,(m+1,\ldots,m+1)};L_{\lambda'})
             \otimes_\C\kk{-1}{s_c}\longrightarrow0,\\
 \lambda'_i=\lambda_i+c_i-1\qquad(1\leq i\leq n-1),
\end{split}
\end{equation}
where the third term is a canonical complex on \(H\simeq\C^{n-1}\).
\end{proposition}

\begin{proof}
The coordinate hyperplane \(z_i=0\) of \(H\) (\(i<n\)) is cut out on
\(H\) by the hyperplane \(z_i=0\), of multiplicity \(c_i\), and by the
\(m\) hyperplanes \(z_i=\zeta z_n\), of multiplicity one. Its Ziegler
multiplicity is therefore \(m_i^Z=c_i+m\), its Euler multiplicity is
\(m_i^E=m+1\) by \cref{prop:family}, and its restricted residue is
\(\lambda_i^Z=\lambda_i\). Each skew-diagonal hyperplane
\(z_i=\zeta z_j\) of \(H\) (\(i<j<n\)) has \(m^Z=m^E=1\) and
\(\lambda^Z=0\). By \cref{prop:restrictionline}, the restricted residues
are
\[
 \lambda_i^E=m_i^Z-m_i^E+\lambda_i^Z=(c_i+m)-(m+1)+\lambda_i=\lambda_i+c_i-1,
\]
and the weight shift is
\[
 b=|\mm'|-|\mm^E|
  =\left(\sum_{i=1}^n c_i-1+m\binom n2\right)
   -\left((n-1)(m+1)+m\binom{n-1}2\right)=s_c.
\]
Thus \(\RR_i\otimes i^*L_\lambda\simeq L_{\lambda'}\otimes_\C\kk{-1}{s_c}\),
and \eqref{eq:arrBerexact} becomes \eqref{eq:familyseq}.
\end{proof}

\subsection{Cohomology concentration}
The heart of the proof is that the canonical complex
\(\BB(E_{m,c};L_\lambda)\) has no cohomology in negative degrees, unless
one of the subset sums in \eqref{eq:nonres} is a nonpositive integer. The base case
\(c=(1,\ldots,1)\) is contracted by the Euler vector field, and the
sequences \eqref{eq:familyseq} reduce every other case to it.

\begin{theorem}[{\cite[Thm.~19]{Dotsenko}}]
\label{thm:concentration}
Suppose that \(\lambda\in\C^n\) satisfies the non-resonance condition
\begin{equation}\label{eq:nonres}
 |I|+\sum_{j\in I}\lambda_j\notin\Z_{\leq0}
 \qquad\text{for every nonempty }I\subseteq\{1,\ldots,n\}.
\end{equation}
Then \(H^k\BB(E_{m,c};L_\lambda)=0\) for all \(k<0\), and
\begin{equation}\label{eq:familyHilbert}
 \Hilb\bigl(H^0\BB(E_{m,c};L_\lambda),q\bigr)
 =q^n\frac{(1-q^{s_c})\prod_{k=1}^{n-1}(1-q^{mk})}{(1-q)^n}.
\end{equation}
In particular, for \(c=(1,\ldots,1)\), where \(s_c=0\), the complex
\(\BB(E_{m,c};L_\lambda)\) is acyclic.
\end{theorem}

\begin{proof}
We argue by induction on \(n\geq1\) and, for fixed \(n\), on
\(s_c\geq0\).

\emph{The case \(s_c=0\).} Here \(c=(1,\ldots,1)\), and the first basis
element in \eqref{eq:familyframe} is the Euler vector field \(\eps\).
Under \eqref{eq:exteriorduality}, the twist by \(L_\lambda\) adds the
contraction \(\iota_{\gamma_\lambda}\) to the untwisted differential
\(\partial\). Since
\(\iota_{\gamma_\lambda}h_\eps+h_\eps\iota_{\gamma_\lambda}
=\gamma_\lambda(\eps)=\sum_{i=1}^n\lambda_i\) for \(h_\eps=\eps\wedge-\),
the Cartan formula \eqref{eq:Cartan} becomes
\[
  (\partial+\iota_{\gamma_\lambda})h_\eps
  +h_\eps(\partial+\iota_{\gamma_\lambda})
  =\mathcal L_\eps+\sum_{i=1}^n\lambda_i.
\]
The right-hand side multiplies a homogeneous chain of weight \(w\) by
\(w+\sum_i\lambda_i\). The basis \eqref{eq:familyframe} has weights
\(0,m,\ldots,(n-1)m\) and \(\nu\) has weight \(n\), so every chain has
weight \(w\geq n\), and \(w+\sum_i\lambda_i\neq0\) by \eqref{eq:nonres}
for \(I=\{1,\ldots,n\}\). Dividing \(h_\eps\) by this scalar on each
weight space gives a contracting homotopy.

\emph{The induction step.} If \(s_c>0\), relabel the coordinates so that
\(c_n\geq2\) and consider \eqref{eq:familyseq}. By induction on \(s_c\),
the middle term has no cohomology in negative degrees. The parameters
\(\lambda'\) satisfy \eqref{eq:nonres} on \(H\simeq\C^{n-1}\): for every
nonempty \(I\subseteq\{1,\ldots,n-1\}\),
\[
 |I|+\sum_{j\in I}\lambda'_j
 =\Bigl(|I|+\sum_{j\in I}\lambda_j\Bigr)+\sum_{j\in I}(c_j-1)
\]
is the sum of a number outside \(\Z_{\leq0}\) and a nonnegative
integer. By
induction on \(n\), the third term of \eqref{eq:familyseq} therefore
has cohomology only in degree \(-1\). (For \(n=1\), the third term is
\(\C\otimes\kk{-1}{s_c}\), coming from the zero algebroid on the point
\(H\).) For \(k<0\), the long exact cohomology sequence contains
\[
 H^{k-1}\bigl(\BB(F;L_{\lambda'})\otimes\kk{-1}{s_c}\bigr)
 \longrightarrow H^k\BB(E_{m,c};L_\lambda)
 \longrightarrow H^k\BB(E_{m,c'};L_\lambda),
\]
whose outer terms vanish, so \(H^k\BB(E_{m,c};L_\lambda)=0\).

\emph{The Hilbert series.} The basis \eqref{eq:familyframe} has weights
\(s_c,m,2m,\ldots,(n-1)m\), and \(\nu\) has weight \(n\). The weight
spaces of \(\BB(E_{m,c};L_\lambda)\) are finite-dimensional and the
negative cohomology vanishes, so the Hilbert series of
\(H^0\BB(E_{m,c};L_\lambda)\) is the alternating sum of the Hilbert
series of the terms of the complex, which is \eqref{eq:familyHilbert}.
\end{proof}

For \(n=2\), \(m=1\), \(c=(2,2)\), and \(\lambda=0\), the two induction
steps are the two modifications computed in \cref{ex:conormal}. For the
hit algebroid \(E_n=E_{1,(2,\ldots,2)}\), we have \(s_c=n\), and
\eqref{eq:familyHilbert} with \(\lambda=0\), together with
\eqref{eq:hitH0}, gives
\begin{equation}\label{eq:hitHilbert}
 \Hilb(W_n,q)=q^n\prod_{i=1}^n(1+q+\cdots+q^{i-1}),
 \qquad \dim W_n=n!.
\end{equation}

\subsection{The graded symmetric-group representation}
Since the cohomology of \(\BB(E_n)\) is concentrated in degree zero,
the graded character of \(W_n\) is the equivariant Euler characteristic
of this complex. Let \(e_1,\ldots,e_n\) be the elementary symmetric
polynomials, and let \(\Coinv_n=S/(e_1,\ldots,e_n)\) be the coinvariant
algebra of \(\mathfrak S_n\) over \(\C\). For a graded representation
\(M=\bigoplus_d M_d\) with finite-dimensional graded pieces, we write
\(\chi_M(g,q)=\sum_d\operatorname{Tr}(g\mid M_d)q^d\).

\begin{lemma}\label{lem:coinvariants}
The invariant ring \(S^{\mathfrak S_n}=\C[e_1,\ldots,e_n]\) is a
polynomial ring over which \(S\) is a free module, and the graded
character of \(\Coinv_n\) is
\begin{equation}\label{eq:coinvcharacter}
 \chi_{\Coinv_n}(g,q)
    =\frac{\prod_{i=1}^n(1-q^i)}
           {\det(1-qg\mid(\C^n)^*)}.
\end{equation}
\end{lemma}

\begin{proof}
By the fundamental theorem on symmetric polynomials and Chevalley's
theorem \cite{Chevalley}, \(S\) is free over
\(S^{\mathfrak S_n}=\C[e_1,\ldots,e_n]\), so \(e_1,\ldots,e_n\) is a
regular sequence in \(S\). Its Koszul complex is an
\(\mathfrak S_n\)-equivariant free resolution of \(\Coinv_n\) whose
exterior generators are invariant, of weights \(1,\ldots,n\), so
\(\chi_{\Coinv_n}(g,q)=\chi_S(g,q)\prod_{i=1}^n(1-q^i)\). Diagonalizing
\(g\) on \((\C^n)^*\) gives
\(\chi_S(g,q)=\det(1-qg\mid(\C^n)^*)^{-1}\).
\end{proof}

\begin{proposition}[{\cite[Thm.~22]{Dotsenko}}]
\label{prop:hitcharacter}
There is an isomorphism of graded \(\mathfrak S_n\)-representations
\begin{equation}\label{eq:hitcharacter}
 W_n\simeq q^n\Coinv_n.
\end{equation}
In particular, \(W_n\) affords the regular representation of
\(\mathfrak S_n\).
\end{proposition}

\begin{proof}
The basis \(D_1,\ldots,D_n\) of \(E_n\) consists of
\(\mathfrak S_n\)-invariant vector fields of weights \(1,\ldots,n\),
and the top form \(\nu\) has weight \(n\) and transforms by \(\sgn\).
The alternating graded character of \(\BB(E_n)\) is therefore
\[
 \sum_{p=0}^n(-1)^p\chi_{\BB^{-p}(E_n)}(g,q)
 =q^n\sgn(g)
       \frac{\prod_{i=1}^n(1-q^i)}
                 {\det(1-qg\mid(\C^n)^*)}
       =q^n\sgn(g)\chi_{\Coinv_n}(g,q).
\]
By \cref{thm:concentration}, this is the character of
\(H^0\BB(E_n)\), and \eqref{eq:hitH0} gives
\(\chi_{W_n}(g,q)=q^n\chi_{\Coinv_n}(g,q)\), which implies
\eqref{eq:hitcharacter}. At \(q=1\), \eqref{eq:coinvcharacter} equals
\(n!\) for \(g=1\) and \(0\) for \(g\neq1\), because the denominator
vanishes at \(q=1\) to the order equal to the number of cycles of \(g\),
which is less than \(n\).
\end{proof}

\subsection{The monomial basis and invariant differential operators}
We have now proved the graded representation statement of
\cref{thm:introhit} over \(\C\). The connecting homomorphisms of the
same modification sequences also determine polynomial representatives
of the cohomology classes, giving a direct proof of Wood's monomial
basis. We give this proof first, then compare it with Dotsenko's
argument using invariant differential operators and Malyshev's lemma.

\begin{proposition}[{\cite[Cor.~23]{Dotsenko}}]
\label{prop:artinbasis}
The classes of the \(n!\) Artin-like monomials\footnote{Artin showed
that the monomials \(z_1^{b_1}\cdots z_n^{b_n}\) with
\(0\leq b_i\leq i-1\) form a basis of the coinvariant algebra
\(\Coinv_n\). Multiplying by \(z_1\cdots z_n\) shifts the exponents to
\(1\leq a_i\leq i\), which is why Wood \cite{Wood} and Dotsenko
\cite{Dotsenko} call these Artin-like monomials.} \(z^a\) with
\(1\leq a_i\leq i\) (\(1\leq i\leq n\)) form a basis of \(W_n\).
\end{proposition}

\begin{proof}
We prove the following stronger statement by induction on \(n\):
for every \(\lambda\) satisfying \eqref{eq:nonres}, the classes
\[
 [z^a\nu\otimes u],\qquad 0\leq a_i\leq i-1,
\]
form a basis of \(H^0\BB(E_n;L_\lambda)\).
For \(n=1\), the last differential is
\[
 z^r(z^2\partial_z\otimes\dd z\otimes u)
 \longmapsto(r+2+\lambda_1)z^{r+1}\dd z\otimes u
 \qquad(r\geq0).
\]
Its coefficients are nonzero by \eqref{eq:nonres}, so only
\([\dd z\otimes u]\) remains.

For \(n>1\), lower the coordinate multiplicities from two to one in
the order \(z_1,\ldots,z_n\). Immediately before the \(j\)th deletion,
\[
 c_i=1\quad(i<j),\qquad c_i=2\quad(i\geq j).
\]
Put \(H_j=\{z_j=0\}\), let \(c'_j=1\) and \(c'_i=c_i\) for
\(i\ne j\), and put \(G_j=\prod_{i>j}z_i\). By \cref{prop:family}, the bundle morphism
\(j_j:E_{1,c}\to E_{1,c'}\) has matrix
\(\operatorname{diag}(z_j,1,\ldots,1)\) in the frames
\[
 (z_jb_0,\Theta_1,\ldots,\Theta_{n-1}),\qquad
 (b_0,\Theta_1,\ldots,\Theta_{n-1}),\qquad b_0=G_j\eps.
\]
The induced map of canonical complexes is
\(\Lambda^\bullet j_j\otimes\operatorname{id}\). It is therefore
the identity on top forms in degree zero, and its cokernel in
degree \(-1\) is freely generated over \(S/(z_j)\) by
\([b_0\otimes\nu\otimes u]\). Note that \(b_0\) is part of a frame of the
algebroid bundle, although the vector field \(G_j\eps\) vanishes on the
hyperplanes \(z_i=0\) with \(i>j\).

Let \(\nu_{H_j}\) be the constant top form in the remaining ordered
coordinates. The restricted parameters are
\(\lambda'_i=\lambda_i+c_i-1\) for \(i\ne j\), and the weight shift
in \eqref{eq:familyseq} is \(s_c=n-j+1\). Choose the constant
normalization of the adjunction isomorphism so that the quotient sends
\[
 [b_0\otimes\nu\otimes u]\longmapsto
 \nu_{H_j}\otimes u'\otimes\kappa_j,
\]
where \(u'\) generates \(L_{\lambda'}\) in degree and weight zero,
and \(\kappa_j\) generates \(\kk{-1}{n-j+1}\).
For a homogeneous polynomial \(p\) of degree \(d\) on \(H_j\), use
the same polynomial, independent of \(z_j\), to lift this quotient
chain to \(p b_0\otimes\nu\otimes u\).
The connecting homomorphism is represented by the differential of this
lift. Since
\(\deg G_j=n-j\) and
\(\gamma_\lambda(b_0)=G_j\sum_i\lambda_i\), we obtain
\begin{equation}\label{eq:basisconnecting}
 \delta_j[p\nu_{H_j}\otimes u'\otimes\kappa_j]
 =\left(d+2n-j+\sum_{i=1}^n\lambda_i\right)
       [G_jp\nu\otimes u].
\end{equation}
This coefficient is nonzero: it is the sum of
\(n+\sum_i\lambda_i\notin\Z_{\leq0}\) and the nonnegative integer
\(d+n-j\). The parameters \(\lambda'\) also satisfy
\eqref{eq:nonres}, as in the proof of \cref{thm:concentration}.

The restricted algebroid is the hit algebroid on
\(z_1,\ldots,\widehat z_j,\ldots,z_n\). By induction, its degree-zero canonical cohomology with coefficients
in \(L_{\lambda'}\) has the asserted monomial basis in these ordered
variables. Multiplying its
representatives by \(G_j\) gives precisely the monomials indexed by
\[
 B_j=\left\{a:
   a_j=0,\quad
   0\leq a_i\leq i-1\ (i<j),\quad
   1\leq a_i\leq i-1\ (i>j)\right\}.
\]
By \cref{thm:concentration}, each deletion gives a short exact
sequence in degree-zero cohomology. Its kernel has the basis given
by the connecting images above, and representatives for its quotient
basis lift unchanged because the map on top forms is the identity.
The terminal complex, with \(c=(1,\ldots,1)\), is acyclic.
Working backwards through the deletions therefore gives a basis
indexed by \(\bigcup_{j=1}^nB_j\). This union is disjoint and equals
\(\{a:0\leq a_i\leq i-1\}\): the index \(j\) is the largest index
for which \(a_j=0\), and such an index exists because \(a_1=0\).

Finally, take \(\lambda=0\). The mixed-differentiation isomorphism
of \cref{prop:hitcanonical} sends \(z^{a+\bI}\) to
\(\prod_i(a_i+1)\,z^a\nu\otimes1\). Its nonzero coefficients identify
the basis just obtained with the stated basis of \(W_n\).
\end{proof}

\medskip
For the comparison, we pass to the dual space of \(W_n\). It consists
of the polynomials annihilated by the adjoint hit operators, and also
describes coordinate-independent multilinear differential operators
on a one-dimensional manifold.
Under the apolar pairing on \(S\),
\[
 \langle P,\Psi\rangle=P(\partial)\Psi(0),\qquad
 \langle z^a,z^b\rangle=\delta_{a,b}\prod_{i=1}^n a_i!,
\]
multiplication by \(z_i\) is adjoint to \(\partial_i\), so the adjoints
of the hit operators \(D_k=\sum_i z_i^{k+1}\partial_i\) are
\begin{equation}\label{eq:adjointoperators}
 D_k^\dagger=\sum_{i=1}^n z_i\partial_i^{k+1}\qquad(k\geq1).
\end{equation}
These operators preserve \(J_n\), and in each degree \(d\) their joint
kernel in \(J_n\) is canonically dual to \((W_n)_d\).

As observed by Kirillov \cite{Kirillov} and Malyshev \cite{Malyshev},
this joint kernel has a geometric meaning. A homogeneous polynomial
\(\Psi(z)=\sum_{|a|=d}c_a z^a\) defines a multilinear differential
operator
\[
 (f_1,\ldots,f_n)\longmapsto
 \sum_{|a|=d}c_a f_1^{(a_1)}(x)\cdots f_n^{(a_n)}(x)\,(\dd x)^{\otimes d}
\]
from \(n\)-tuples of functions on a one-dimensional manifold \(M\) to
\(d\)-differentials on \(M\). Constant coefficients give translation
invariance, and homogeneity of degree \(d\) gives covariance under
rescaling of the coordinate. The infinitesimal coordinate changes
generated by \(x^{k+1}\partial_x\), \(k\geq1\), impose precisely the
equations \(D_k^\dagger\Psi=0\). These equations therefore characterize
invariance under local changes of coordinate. The condition
\(\Psi\in J_n\) says that the operator vanishes whenever one of the
functions \(f_i\) is constant.

Dotsenko derived \cref{prop:artinbasis} by combining the dimension count
\(\dim W_n=n!\) with an upper bound of Malyshev: the Artin-like
monomials span \(W_n\). The bound rests on the following more general
lemma.

\begin{lemma}[{\cite[Thm.~5 and its proof]{Malyshev}}]
\label{lem:simplex}
Let \(d\in\Z_{\geq0}\), set
\(\Delta_n(d)=\{a\in\Z_{\geq1}^n:\sum_{i=1}^n a_i=d\}\), and let
\(\phi_i:\Delta_n(d)\to\mathbb R_{>0}\) (\(1\leq i\leq n\)) be positive
functions. Write \([n]=\{1,\ldots,n\}\) and let \(\mathbf e_i\) be the
\(i\)th standard basis vector. Suppose that complex numbers
\((u_a)_{a\in\Delta_n(d)}\) satisfy the linear relations
\begin{equation}\label{eq:simplex}
 \sum_{i=1}^n\phi_i(b+k\mathbf e_i)u_{b+k\mathbf e_i}=0
 \qquad\left(b\in\Z_{\geq1}^n,\ k\geq1,\ \sum_{i=1}^n b_i+k=d\right).
\end{equation}
If \(u_a=0\) whenever \(1\leq a_i\leq i\) for all \(1\leq i\leq n\),
then \(u_a=0\) for all \(a\in\Delta_n(d)\).
\end{lemma}

The lemma is more general than what the hit problem needs: the
functions \(\phi_i\) can be arbitrary positive functions, whereas the
proof below uses only \(\phi_i(a)=a_i\). Malyshev's proof is reproduced
in Appendix~\ref{app:malyshevproof}.

\begin{proof}[Alternative proof of \cref{prop:artinbasis}]
Write a homogeneous polynomial \(\Psi\in J_n\) of degree \(d\) in the
joint kernel of the \(D_k^\dagger\) as
\[
 \Psi=\sum_{a\in\Delta_n(d)}
                  \frac{u_a z^a}{\prod_{i=1}^n(a_i-1)!}.
\]
The coefficient of \(z^b/\prod_i(b_i-1)!\) in \(D_k^\dagger\Psi\) is
\(\sum_{i=1}^n(b_i+k)u_{b+k\mathbf e_i}\). If \(\Psi\) is orthogonal to
all Artin-like monomials \(z^a\), then
\(0=\langle z^a,\Psi\rangle=(\prod_i a_i)u_a\) gives \(u_a=0\) for all
such \(a\), and \cref{lem:simplex} with \(\phi_i(a)=a_i\) shows that
\(\Psi=0\). These monomials therefore span \(W_n\). There are \(n!\) of
them, and \(\dim W_n=n!\) by \eqref{eq:hitHilbert}, so they form a
basis.
\end{proof}

The operators \(D_k\), and hence \(W_n\), are defined over \(\Q\), and
the complex hit quotient is \(W_n\otimes_\Q\C\). The dimension formula
\eqref{eq:hitHilbert} and the basis of \cref{prop:artinbasis} therefore
hold over \(\Q\). So does the isomorphism \(W_n\simeq q^n\Coinv_n\) of
\cref{thm:introhit}: by \cref{prop:hitcharacter}, the two graded
representations of \(\mathfrak S_n\) over \(\Q\) have the same character,
and in characteristic zero a finite-dimensional representation of a
finite group is determined by its character.

Finally, each \(D_k\) preserves the support
\(\operatorname{supp}(z^a)=\{i:a_i\geq1\}\) of a monomial, so the full
hit quotient splits over supports:
\[
 S\Big/\sum_{k\geq1}D_kS
 \simeq\bigoplus_{I\subseteq\{1,\ldots,n\}}W_{|I|},
 \qquad
 \dim\left(S\Big/\sum_{k\geq1}D_kS\right)
      =\sum_{r=0}^n\binom nr r!,
\]
where \(W_0=\C\) sits in degree zero. For a support
\(I=\{i_1<\cdots<i_r\}\), the monomials
\(z_{i_1}^{a_1}\cdots z_{i_r}^{a_r}\) with \(1\leq a_j\leq j\) give a
basis of the corresponding summand.

\begin{example}\label{ex:smallhit}
In one and two variables, \cref{prop:artinbasis} gives the basis
\([z_1]\) of \(W_1\) and the basis \([z_1z_2],[z_1z_2^2]\) of \(W_2\),
as stated in \cref{subsec:hitproblem} and computed by the two
modifications of \cref{ex:conormal}. With the smaller
supports, the full hit quotients in one and two variables have
dimensions \(1+1=2\) and \(1+2+2=5\).
\end{example}

\section{Monomial reflection groups and deformed hit operators}\label{sec:monomial}

The family \(E_{m,c}\) and its coefficient line bundles \(L_\lambda\)
give more than the rational hit theorem. In this section, we derive
from them three further hit theorems of Dotsenko: for the monomial
complex reflection groups \(G(m,p,n)\), for the \(\mu\)-deformed
Steenrod operators of Hivert and Thi\'ery, and for the subalgebras
\(z^{\ell+1}\C[z]\partial_z\) (\(\ell\geq1\)) of polynomial vector
fields on the line. In each case, the
operators act on polynomials, while the last differential of a canonical
complex acts on top forms with coefficients in \(L_\lambda\). A diagonal
operator on \(S\) intertwines the two, and the deformation parameters
\(\mu_i\) of the operators become the residues \(\lambda_i=\mu_i-1\).
For the third theorem, we also extend the induction of
\cref{thm:concentration} to arbitrary coordinate multiplicities.

\subsection{Coinvariants of \texorpdfstring{$G(m,p,n)$}{G(m,p,n)} as canonical cohomology}
Let \(m,n\geq1\), let \(p\) be a positive divisor of \(m\), and put
\(a=m/p\). The group \(W=G(m,p,n)\subset\mathrm{GL}_n(\C)\) consists of
the monomial matrices whose nonzero entries \(\zeta_1,\ldots,\zeta_n\)
are \(m\)th roots of unity with \((\zeta_1\cdots\zeta_n)^a=1\). Put
\[
 y_i=z_i^m,\qquad
 c=(a+1,\ldots,a+1),\qquad
 G_c=(z_1\cdots z_n)^a,
\]
in agreement with \eqref{eq:family}. The invariant ring and the
coinvariant algebra of \(W\) are
\begin{equation}\label{eq:Winvariants}
 S^W=\C\bigl[e_1(y),\ldots,e_{n-1}(y),G_c\bigr],\qquad
 \Coinv_W=S/\bigl(e_1(y),\ldots,e_{n-1}(y),G_c\bigr),
\end{equation}
where \(e_j(y)\) is the \(j\)th elementary symmetric polynomial in
\(y_1,\ldots,y_n\). Indeed, a monomial is invariant under the diagonal
matrices in \(W\) exactly when its exponents are all congruent modulo
\(m\) to the same multiple \(ta\) of \(a\) (\(0\leq t<p\)). The diagonal
invariants are therefore \(\bigoplus_{t=0}^{p-1}G_c^t\C[y_1,\ldots,y_n]\),
and taking \(\mathfrak S_n\)-invariants, with \(G_c^p=e_n(y)\), gives
\eqref{eq:Winvariants}.

The generators in \eqref{eq:Winvariants} form a regular sequence in
\(S\). Indeed, \(S\) is free over \(\C[y_1,\ldots,y_n]\), which is free
over \(\C[e_1(y),\ldots,e_n(y)]\) by Chevalley's theorem
\cite{Chevalley}, so \(e_1(y),\ldots,e_{n-1}(y)\) is a regular sequence,
and \(G_c\) is a non-zero-divisor modulo it because \(G_c^p=e_n(y)\) is.
The equivariant Koszul complex of this sequence, whose generators are
invariant of degrees \(m,2m,\ldots,(n-1)m,na\), gives
\begin{equation}\label{eq:Wcharacter}
 \chi_{\Coinv_W}(g,q)=\chi_S(g,q)
 (1-q^{na})\prod_{k=1}^{n-1}(1-q^{mk}),
 \qquad
 \dim\Coinv_W=\frac{m^nn!}{p}=|W|.
\end{equation}
Setting \(q=1\) as in the proof of \cref{prop:hitcharacter} shows that
\(\Coinv_W\) affords the regular representation of \(W\).

Now take the algebroid \(E_{m,c}\) for \(c=(a+1,\ldots,a+1)\). Its
basis \eqref{eq:familyframe} consists of the \(W\)-invariant vector
fields \(G_c\eps,\Theta_1,\ldots,\Theta_{n-1}\), of weights
\(na,m,2m,\ldots,(n-1)m\). If \(\lambda_1=\cdots=\lambda_n\), the
\(1\)-form \(\gamma_\lambda\) of \eqref{eq:parameterbundle} is
\(W\)-invariant, so \(W\) acts on \(L_\lambda\) fixing its generator. If
\(\lambda\) also satisfies \eqref{eq:nonres}, the complex
\(\BB(E_{m,c};L_\lambda)\) has cohomology only in degree zero by
\cref{thm:concentration}, and comparing its alternating graded
character with \eqref{eq:Wcharacter} gives a graded \(W\)-equivariant
isomorphism
\begin{equation}\label{eq:Wcohomology}
 H^0\BB(E_{m,c};L_\lambda)
 \simeq q^n\det(V^*)\otimes\Coinv_W,
\end{equation}
where \(q^n\det(V^*)\) records the weight and the \(W\)-character of
the top form \(\nu\).

\subsection{Deformed hit operators for \texorpdfstring{$G(m,p,n)$}{G(m,p,n)}}
To recover Dotsenko's theorem for \(G(m,p,n)\), we write the last
differential of \(\BB(E_{m,c};L_\lambda)\) in polynomial coefficients
and compare it with the following operators.

\begin{theorem}[{\cite[Thm.~27]{Dotsenko}}]\label{thm:groupoperators}
Suppose that \(\mu_1,\ldots,\mu_n\in\C\) satisfy
\begin{equation}\label{eq:munonres}
 \sum_{i\in I}\mu_i\notin\Z_{\leq0}
 \qquad\text{for every nonempty }I\subseteq\{1,\ldots,n\}.
\end{equation}
Put \(|\mu|=\sum_{i=1}^n\mu_i\), and consider the differential
operators on \(S\)
\[
 A_0=G_c(\eps+|\mu|),\qquad
 A_k=\sum_{i=1}^n z_i^{mk}(z_i\partial_i+\mu_i)\quad(k\geq1).
\]
Then the graded quotient \(U=S/\bigl(A_0S+\sum_{k\geq1}A_kS\bigr)\)
satisfies
\[
 \Hilb(U,q)=[na]_q\prod_{k=1}^{n-1}[mk]_q,
 \qquad \dim U=\frac{m^nn!}{p},
 \qquad\text{where }[d]_q=1+q+\cdots+q^{d-1}.
\]
If \(\mu_1=\cdots=\mu_n\), then \(U\simeq\Coinv_W\) as a graded
\(W\)-representation.
\end{theorem}

\begin{proof}
Put \(\lambda_i=\mu_i-1\), so that \eqref{eq:munonres} becomes
\eqref{eq:nonres}. Since
\[
 \operatorname{div}_\nu(G_c\eps)=(na+n)G_c,\quad
 \gamma_\lambda(G_c\eps)=(|\mu|-n)G_c,\quad
 \operatorname{div}_\nu\Theta_k=(mk+1)\sum_i z_i^{mk},\quad
 \gamma_\lambda(\Theta_k)=\sum_i(\mu_i-1)z_i^{mk},
\]
the last differential of \(\BB(E_{m,c};L_\lambda)\) maps
\(G_c\eps\otimes h\nu\otimes u\) to \(B_0(h)\nu\otimes u\) and
\(\Theta_k\otimes h\nu\otimes u\) to \(B_k(h)\nu\otimes u\), where
\[
 B_0=G_c(\eps+na+|\mu|),\qquad
 B_k=\Theta_k+\sum_{i=1}^n(mk+\mu_i)z_i^{mk}.
\]
Because \(\gamma_\lambda(fX)=f\gamma_\lambda(X)\), the identity
\eqref{eq:balance} also holds for the twisted operators:
\[
 (\mathcal L_{fX}+\gamma_\lambda(fX))\sigma
     =(\mathcal L_X+\gamma_\lambda(X))(f\sigma)
 \qquad(\sigma\in\Omega^n(V)).
\]
Since \(G_c\eps,\Theta_1,\ldots,\Theta_{n-1}\) is a basis of
\(E_{m,c}\) and every \(\Theta_k\) (\(k\geq1\)) lies in \(E_{m,c}\), the
image of the last differential is
\(\bigl(B_0S+\sum_{k\geq1}B_kS\bigr)\nu\otimes u\). Hence
\[
 H^0\BB(E_{m,c};L_\lambda)
 \simeq q^n\,S\Big/\Bigl(B_0S+\sum_{k\geq1}B_kS\Bigr)
\]
as graded vector spaces.

The operators \(B_k\) differ from \(A_k\) by the shift
\(\mu_i\mapsto\mu_i+mk\), which a diagonal operator removes. Put
\(N_i=z_i\partial_i\) and \(T=\prod_{i=1}^n(N_i+\mu_i)\). Then \(T\)
multiplies \(z^b\) by \(\prod_{i=1}^n(b_i+\mu_i)\), which is nonzero by
the cases \(I=\{i\}\) of \eqref{eq:munonres}, so \(T\) is a
weight-preserving automorphism of \(S\). (For \(\mu=\bI\), \(T\) sends
\(h\) to the coefficient of the image of \(z_1\cdots z_nh\) under the
differentiation isomorphism in the proof of \cref{prop:hitcanonical}.)
Since \((N_i+\mu_i)z_i^{mk}=z_i^{mk}(N_i+mk+\mu_i)\), we have
\(TA_k=B_kT\) for \(k\geq1\). By the case \(I=\{1,\ldots,n\}\) of
\eqref{eq:munonres}, the operators \(\eps+|\mu|\) and \(\eps+na+|\mu|\)
are invertible on \(S\), so \(A_0S=B_0S=G_cS=T(G_cS)\). Therefore \(T\)
induces a weight-preserving isomorphism
\[
 U\xrightarrow{\ \sim\ }S\Big/\Bigl(B_0S+\sum_{k\geq1}B_kS\Bigr)
 \simeq q^{-n}H^0\BB(E_{m,c};L_\lambda),
\]
and \cref{thm:concentration}, with \(s_c=na\), gives the Hilbert series.
For equal parameters, \(T\) commutes with \(W\), while \(\nu\)
transforms by \(\det(V^*)\). The isomorphism is then
\(U\simeq q^{-n}\det(V)\otimes H^0\BB(E_{m,c};L_\lambda)\) as graded
\(W\)-representations, and \eqref{eq:Wcohomology} gives
\(U\simeq\Coinv_W\).
\end{proof}

\subsection{Deformed Steenrod operators}
For \(\mu=(\mu_1,\ldots,\mu_n)\in\C^n\), the operators
\[
 D_k^\mu=\sum_{i=1}^n z_i^k(z_i\partial_i+\mu_i)\qquad(k\geq1)
\]
satisfy \([D_k^\mu,D_r^\mu]=(r-k)D_{k+r}^\mu\), so sending
\(z^{k+1}\partial_z\) to \(D_k^\mu\) defines an action of
\(\mathrm{Vect}_+(\mathbb A^1)=z^2\C[z]\partial_z\) on \(S\). For
\(\mu=0\), these are the hit operators. The case \(m=p=1\) of
\cref{thm:groupoperators} gives the multideformed hit theorem.

\begin{corollary}[{\cite[Thm.~25]{Dotsenko}}]
\label{cor:multideformedhit}
Let \(U_n^\mu=S/\sum_{k\geq1}D_k^\mu S\). If \(\mu\) satisfies
\eqref{eq:munonres}, then
\[
 \Hilb(U_n^\mu,q)=\prod_{i=1}^n[i]_q,
 \qquad \dim U_n^\mu=n!,
\]
and for \(\mu_1=\cdots=\mu_n\) there is an isomorphism
\(U_n^\mu\simeq\Coinv_n\) of graded \(\mathfrak S_n\)-representations.
\end{corollary}

\begin{proof}
For \(m=p=1\), we have \(W=\mathfrak S_n\), \(c=(2,\ldots,2)\),
\(E_{1,c}=E_n\), and \(A_k=D_k^\mu\) for \(k\geq1\). Since
\(D_1,\ldots,D_n\) is also a basis of \(E_n\) (\cref{prop:hitcanonical}),
the identity \eqref{eq:balance} shows that the image of the last
differential of \(\BB(E_n;L_\lambda)\) is already
\(\bigl(\sum_{k\geq1}B_kS\bigr)\nu\otimes u\), without \(B_0\). The
intertwiner \(T\) therefore identifies \(U_n^\mu\) with
\(q^{-n}H^0\BB(E_n;L_\lambda)\), and the rest of the proof of
\cref{thm:groupoperators} applies verbatim.
\end{proof}

The connecting-map argument in the proof of \cref{prop:artinbasis}
also gives a basis of \(U_n^\mu\): for every \(\mu\) satisfying
\eqref{eq:munonres}, the classes of the monomials \(z^a\) with
\(0\leq a_i\leq i-1\) form a basis. Indeed, that proof applies to
\(L_\lambda\) with \(\lambda_i=\mu_i-1\), and the intertwiner \(T\)
multiplies each monomial by a nonzero scalar.

For equal parameters \(\mu_i=\mu\neq0\), the deformed Steenrod operators
of Hivert and Thi\'ery with parameter \(\alpha=\mu^{-1}\) (their \(q\))
are \(\alpha D_k^\mu\) \cite{HT}. Condition \eqref{eq:munonres} excludes
exactly the values \(\alpha=-r/s\) with \(1\leq r\leq n\) and
\(s\geq1\), so \cref{cor:multideformedhit} recovers Dotsenko's result
that the conclusion of the Hivert--Thi\'ery conjecture holds for all
other nonzero values of \(\alpha\). At \(\alpha=0\), the operators become
multiplication by the power sums \(p_k=\sum_{i=1}^n z_i^k\), and
Newton's identities give
\[
 S\Big/\sum_{k\geq1}p_kS
 =S/(p_1,\ldots,p_n)\simeq\Coinv_n.
\]
The conjecture also predicts the same result for \(\alpha=-r/s\) with
\(1\leq s<r\leq n\), which our argument does not reach. For
\(\mu=-s/r\), the intertwiner \(T\) is still invertible, but the
contraction in the base case of \cref{thm:concentration} breaks down.
In the base case \(c=(1,\ldots,1)\) on the coordinates of an
\(r\)-element subset \(I\subseteq\{1,\ldots,n\}\), the residues are
\(\lambda_j=-1-s/r\), and the scalar \(w+\sum_{j\in I}\lambda_j=w-r-s\)
by which the homotopy is divided vanishes at weight \(w=r+s\) (compare
the resonant jumps in \cref{prop:twistedscalar}\textup{(b)}).

\subsection{Subalgebras of \texorpdfstring{$\mathrm{Vect}_+(\mathbb A^1)$}{Vect+(A1)}}
For \(\ell\geq1\), the operators \(D_k^\mu\) with \(k\geq\ell\) define an
action on \(S\) of the Lie subalgebra
\[
 \mathrm{Vect}_\ell(\mathbb A^1)=z^{\ell+1}\C[z]\partial_z,
\]
where \(\mathrm{Vect}_1(\mathbb A^1)=\mathrm{Vect}_+(\mathbb A^1)\). To
treat it, we need the multiarrangements of coordinate and diagonal
hyperplanes with arbitrary coordinate multiplicities \(c_i\geq1\), not
only \(c_i\leq2\) as in \cref{prop:family}. Dotsenko extended both
freeness and cohomology concentration to this case, and we give the
proof in our language.

\begin{proposition}[{\cite[Sec.~8]{Dotsenko}}]
\label{prop:braidconcentration}
Let \(c\in\Z_{\geq1}^n\), and let \(E_{1,c}\) be the logarithmic
algebroid of the multiarrangement with defining polynomial
\[
 P_c=\prod_{i=1}^n z_i^{c_i}\prod_{i<j}(z_i-z_j).
\]
If \(c_1\leq\cdots\leq c_n\), then \(E_{1,c}\) is free with exponents
\(c_k+n-k\) (\(1\leq k\leq n\)). Let \(L_\lambda\) have residue
\(\lambda_i\) on \(z_i=0\) and residue zero on every \(z_i=z_j\). If
\(\lambda\) satisfies \eqref{eq:nonres}, then
\[
 H^j\BB(E_{1,c};L_\lambda)=0\qquad(j<0).
\]
\end{proposition}

\begin{proof}
For ordered \(c\), the triangular vector fields
\begin{equation}\label{eq:generalbraidframe}
 \theta_k=\sum_{i=1}^k z_i^{c_k}\prod_{j=k+1}^n(z_i-z_j)\partial_i
 \qquad(1\leq k\leq n)
\end{equation}
lie in \(E_{1,c}\): their coefficients satisfy the conditions along the
coordinate hyperplanes because \(c_i\leq c_k\) for \(i\leq k\), and
\(\theta_k(z_i-z_j)\) vanishes on \(z_i=z_j\). Their determinant is
\(\pm P_c\), so \(E_{1,c}\) is free with the stated exponents by
\cref{prop:determinant}.

We prove concentration by induction on \(n\) and, for fixed \(n\), on
\(\sum_i(c_i-1)\). For \(n=1\), the only differential is
\[
 z^a\bigl(z^{c_1}\partial_z\otimes\dd z\otimes u\bigr)
 \longmapsto(a+c_1+\lambda_1)z^{a+c_1-1}\dd z\otimes u
 \qquad(a\geq0),
\]
where \(u\) is the generator of \(L_\lambda\). It is injective because
\(a+c_1+\lambda_1=(1+\lambda_1)+(a+c_1-1)\notin\Z_{\leq0}\). For every
\(n\), the case \(c=(1,\ldots,1)\) is the base case of
\cref{thm:concentration}.

Otherwise, reorder the coordinates so that \(c_1\leq\cdots\leq c_n\)
with \(c_n\geq2\), put \(c'=c-\mathbf e_n\), and consider the
deletion--restriction sequence \eqref{eq:arrBerexact} along
\(H=\{z_n=0\}\). To identify its third term, we compute the
multiplicities on \(H\) from the rank-two arrangements transverse to
the hyperplanes of \(\A^H\). Along \(K=\{z_n=z_i=0\}\) (\(i<n\)), the
transverse logarithmic module has the basis
\[
 z_i^{c_i}(z_n-z_i)\partial_i,\qquad
 z_n^{c_n}\partial_n+z_i^{c_n}\partial_i,
\]
whose restrictions to \(H\) generate \(z_i^{d_i}\partial_i\) with
\(d_i=\min(c_i+1,c_n)\). Hence \(m_i^E=d_i\), while \(m_i^Z=c_i+1\).
Along \(K=\{z_n=0,z_i=z_j\}\) (\(i,j<n\)), the transverse arrangement
consists of two lines, of multiplicities \(c_n\) and \(1\), so
\(m_K^E=m_K^Z=1\). It follows that the algebroid \(F\) on \(H\) in
\eqref{eq:arrBerexact} is \(E_{1,d}\), and \cref{prop:restrictionline}
gives the residues
\[
 \lambda_i^E=\lambda_i+c_i+1-d_i
             =\lambda_i+\delta_{c_i,c_n}\qquad(i<n),
\]
and zero residues on the diagonal hyperplanes. These nonnegative
integer increments preserve \eqref{eq:nonres}. By induction on
\(\sum_i(c_i-1)\), the middle term \(\BB(E_{1,c'};L_\lambda)\) of
\eqref{eq:arrBerexact} has no cohomology in negative degrees. By
induction on \(n\), applied to \(E_{1,d}\) with the residues
\(\lambda^E\), the third term has cohomology only in degree \(-1\). The
long exact cohomology sequence proves the claim for \(E_{1,c}\).
\end{proof}

Applying \cref{prop:braidconcentration} to the constant multiplicities
\(c=(\ell+1,\ldots,\ell+1)\) gives the hit theorem for
\(\mathrm{Vect}_\ell(\mathbb A^1)\).

\begin{theorem}[{\cite[Thm.~29]{Dotsenko}}]
\label{thm:subalgebrahit}
Let \(\ell,n\geq1\), let \(\mu\in\C^n\) satisfy \eqref{eq:munonres},
and put
\[
 U_{n,\ell}^\mu=S\Big/\sum_{k\geq\ell}D_k^\mu S,
 \qquad
 R_{n,\ell}=S/(p_\ell,\ldots,p_{\ell+n-1}),
\]
where \(p_k=\sum_{i=1}^n z_i^k\). Then
\begin{equation}\label{eq:subalgebraHilbert}
 \Hilb(U_{n,\ell}^\mu,q)=\prod_{j=0}^{n-1}[\ell+j]_q,
 \qquad \dim U_{n,\ell}^\mu=\prod_{j=0}^{n-1}(\ell+j),
\end{equation}
and for equal parameters \(U_{n,\ell}^\mu\simeq R_{n,\ell}\) as graded
\(\mathfrak S_n\)-representations. Moreover, the undeformed quotient
\begin{equation}\label{eq:undeformedsubalgebra}
 W_{n,\ell}:=J_n\Big/\sum_{k\geq\ell}D_kJ_n
       \simeq q^nR_{n,\ell}
\end{equation}
as graded \(\mathfrak S_n\)-representations. In particular,
\(\Hilb(W_{n,\ell},q)=q^n\prod_{j=0}^{n-1}[\ell+j]_q\).
\end{theorem}

\begin{proof}
For \(c=(\ell+1,\ldots,\ell+1)\), the Vandermonde determinant shows that
\(D_\ell,\ldots,D_{\ell+n-1}\) is an \(\mathfrak S_n\)-invariant basis
of \(E_{1,c}\), with weights \(\ell,\ldots,\ell+n-1\), and every \(D_k\)
with \(k\geq\ell\) lies in \(E_{1,c}\). Put \(\lambda_i=\mu_i-1\). As in
the proof of \cref{cor:multideformedhit}, the identity
\eqref{eq:balance} and the intertwiner \(T=\prod_i(z_i\partial_i+\mu_i)\)
identify \(U_{n,\ell}^\mu\) with \(q^{-n}H^0\BB(E_{1,c};L_\lambda)\). By
\cref{prop:braidconcentration}, this complex has no negative
cohomology, so the Hilbert series of \(U_{n,\ell}^\mu\) is its Euler
characteristic with the weight \(n\) of \(\nu\) removed:
\[
 \Hilb(U_{n,\ell}^\mu,q)
   =\frac{\prod_{j=0}^{n-1}(1-q^{\ell+j})}{(1-q)^n},
\]
which is \eqref{eq:subalgebraHilbert}.

By Conca, Krattenthaler, and Watanabe \cite[Prop.~2.9]{CKW}, the power
sums \(p_\ell,\ldots,p_{\ell+n-1}\) form a regular sequence. We recall
the argument. If a nonzero common zero had distinct nonzero coordinate
values \(a_1,\ldots,a_r\), occurring \(m_1,\ldots,m_r\geq1\) times, the first
\(r\) equations would give
\[
 \sum_{j=1}^r m_j a_j^{\ell+i}=0\qquad(0\leq i<r),
\]
which is impossible because the matrix
\((a_j^{\ell+i})_{0\leq i<r,\,1\leq j\leq r}\) is invertible by the
Vandermonde determinant. So the origin is the only common zero, and
\(n\) homogeneous polynomials in \(n\) variables with this property form
a regular sequence. Its equivariant Koszul complex gives
\[
 \chi_{R_{n,\ell}}(g,q)=\chi_S(g,q)\prod_{j=0}^{n-1}(1-q^{\ell+j}).
\]
For equal \(\mu_i\), the invariant basis above gives the same character
for \(U_{n,\ell}^\mu\), once the weight and the determinant character of
\(\nu\) are removed as in \cref{thm:groupoperators}. Since complex
representations of a finite group are determined by their characters,
\(U_{n,\ell}^\mu\simeq R_{n,\ell}\) degree by degree.

Finally, multiplication by \(M=z_1\cdots z_n\) satisfies
\(D_k(Mh)=MD_k^{\bI}h\), where \(\bI=(1,\ldots,1)\). It therefore
induces an isomorphism \(W_{n,\ell}\simeq q^nU_{n,\ell}^{\bI}\), and
since \(\bI\) satisfies \eqref{eq:munonres}, the first part gives
\eqref{eq:undeformedsubalgebra}.
\end{proof}

\section{Koszul comparison and reflection-group coinvariants}
\label{sec:applications}
Dotsenko's method realizes the graded coinvariant representation of
the symmetric group, and more generally of the monomial groups
\(G(m,p,n)\) (\cref{sec:monomial}), as the only cohomology of a
canonical complex. This is the complex of the algebroid of an
invariant free multiarrangement, possibly twisted by an invariant
\(Q\)-line bundle, and the realization holds up to the weight shift and
the determinant character of the volume form. Dotsenko
\cite[Sec.~10]{Dotsenko} asks which exceptional complex reflection
groups admit such realizations. In this section, we look for
realizations among algebroids of the form \(fL\), obtained by
multiplying a free bracket-closed module \(L\) of vector fields by a
polynomial \(f\). The key point is that \(fL\) is an elementary
modification, along \(f=0\), of an intermediate algebroid whose
canonical complex is acyclic. Here we use the fact that
\cref{thm:supermodification} allows singular hypersurfaces.

We begin with a homogeneous basis of \(L\) containing the Euler
field and a homogeneous polynomial \(f\) of positive degree. In
\cref{subsec:commonfactor}, we identify the cohomology of \(\BB(fL)\)
with Koszul homology over \(S/(f)\). For the logarithmic vector fields
of a free arrangement, this is Solomon--Terao homology, whose degree-zero
part is the Solomon--Terao algebra, tensored with \(\C\nu\)
(\cref{subsec:solomonterao}). We then classify the realizations of the
graded coinvariant representation by \(fL\), with \(f\) invariant of
positive degree and \(L\) admitting a homogeneous invariant basis.
The precise characterization, including the grading and determinant
character, is given in \cref{thm:commonfactorcriterion}. In
\cref{subsec:obstructions}, we show that for the Shephard group
\(G_{32}\) no invariant free multiarrangement works, although an
algebroid \(fL\) does. Finally, in \cref{subsec:resonance}, we study logarithmic
coefficient \(Q\)-line bundles on \(fL\) and the cohomology changes
at resonant parameters.

\subsection{Common factors and Koszul homology}
\label{subsec:commonfactor}
Let \(L\subset\Der S\) be a bracket-closed \(S\)-submodule and
\(f\in S\) a nonzero polynomial. Then the submodule \(E=fL\) is also
bracket-closed: transporting the bracket
to \(L\) via \(X\mapsto fX\) gives
\[
 [X,Y]_f=f[X,Y]+X(f)Y-Y(f)X,
\]
with anchor \(f\rho_L\). For \(L=\Der S\), this is the Lie algebroid
studied by Monnier \cite{Monnier}.

Suppose now that \(L\) is free of rank \(n\), with a homogeneous basis
\(X_1=\eps,X_2,\ldots,X_n\) that contains the Euler vector field, and
that \(f\) is homogeneous of degree \(d>0\). The degree-zero cohomology
of \(\BB(fL)\) can be computed directly. For a polynomial vector
field \(X\), write \(B_X(p)=X(p)+\operatorname{div}_\nu(X)p\), so that
\(\mathcal L_X(p\nu)=B_X(p)\nu\). Then
\[
 B_{f\eps}=f(\eps+n+d),\qquad
 B_{fX_i}(p)\equiv X_i(f)p\pmod{fS}.
\]
On polynomials of degree \(a\), the operator \(\eps+n+d\) acts as
multiplication by \(a+n+d\ne0\), so \(B_{f\eps}(S)=fS\). It follows that
\(\sum_{i=1}^nB_{fX_i}(S)=\bigl(f,X_2(f),\ldots,X_n(f)\bigr)\). Since
\(\mathcal L_{hX}\sigma=\mathcal L_X(h\sigma)\) for every top form
\(\sigma\), this sum, times \(\nu\), is the image of the last
differential of \(\BB(fL)\), and therefore
\begin{equation}\label{eq:H0fL}
 H^0\BB(fL)\simeq S/\bigl(f,X_2(f),\ldots,X_n(f)\bigr)\,\nu.
\end{equation}
The cohomology in negative degrees is harder to see directly. It turns
out to be a Koszul homology, and this is where an elementary
modification helps.

For a commutative \(\C\)-algebra \(R\) and elements
\(g_2,\ldots,g_n\in R\), we write
\[
 K_R(g_2,\ldots,g_n)
 =\bigl(R\otimes_\C\Lambda(u_2,\ldots,u_n),\delta\bigr),
 \qquad |u_i|=-1,\quad\delta u_i=g_i,\quad\delta|_R=0,
\]
for the Koszul complex in nonpositive degrees, where \(\delta\) is a
graded \(R\)-derivation of degree \(+1\). Its degree-zero cohomology is
\(R/(g_2,\ldots,g_n)\). So formula \eqref{eq:H0fL} says that \(H^0\BB(fL)\)
is the degree-zero Koszul homology of the images of
\(X_2(f),\ldots,X_n(f)\) in \(R=S/(f)\).

To identify the whole cohomology of \(\BB(fL)\), we multiply the basis
\(X_1=\eps,X_2,\ldots,X_n\) by \(f\) in two steps. First, we multiply
only \(X_2,\ldots,X_n\) by \(f\), which produces an intermediate
algebroid \(E^\sharp\) whose canonical complex is still contractible.
Then we multiply \(\eps\) by \(f\). Dually, the second step divides the
odd coordinate dual to \(\eps\) by \(f\), so it is an elementary
modification along \(f=0\), and \cref{thm:supermodification} applies.

\begin{theorem}\label{thm:scalarconcentration}
Let \(L\subset\Der S\) be a free bracket-closed \(S\)-module of rank
\(n\) with a homogeneous basis \(X_1=\eps,X_2,\ldots,X_n\). Let
\(f\in S\setminus\{0\}\) be homogeneous of degree \(d>0\), put
\(R=S/(f)\), and set \(g_i=X_i(f)\bmod f\in R\) for \(2\leq i\leq n\).
Then \(E=fL\) is a free Lie algebroid of rank \(n\). Assign the Koszul
generator \(u_i\) weight \(d+\wt X_i\), and let
\(\nu\in\Omega^n(V)\) have degree zero and weight \(n\).
There are weight-preserving isomorphisms of cohomology spaces
\begin{equation}\label{eq:scalarallcohom}
 H^{-j}\BB(E)\simeq
 H^{-j}K_R(g_2,\ldots,g_n)\otimes_\C\C\nu
 \qquad(j\geq0).
\end{equation}
In particular, in degree zero,
\begin{equation}\label{eq:scalarcohom}
 H^0\BB(E)\simeq
 S/\bigl(f,X_2(f),\ldots,X_n(f)\bigr)\,\nu.
\end{equation}
If \(f,X_2(f),\ldots,X_n(f)\) is an \(S\)-regular sequence, then
\(H^k\BB(E)=0\) for all \(k<0\). If a finite group
\(G\subset\mathrm{GL}(V)\) fixes \(f\) and each \(X_i\), the
isomorphisms \eqref{eq:scalarallcohom}--\eqref{eq:scalarcohom} are
\(G\)-equivariant, where \(G\) acts on \(R\) via its polynomial action
on \(S\), fixes the Koszul generators \(u_i\), and acts on \(\C\nu\) by
\(\det(V^*)\).
\end{theorem}

\begin{proof}
\emph{The intermediate algebroid.} Set \(r=n-1\) and introduce the
intermediate free \(S\)-submodule
\[
 E^\sharp=S\eps\oplus\bigoplus_{i=2}^n SfX_i\subset\Der S,
 \qquad b_1=\eps,\quad b_i=fX_i\ (2\leq i\leq n).
\]
Both \(E\) and \(E^\sharp\) are bracket-closed: on the
basis of \(E^\sharp\), Euler's identity \(\eps(f)=df\) gives
\[
 [\eps,b_i]=(d+\wt X_i)b_i,\qquad
 [b_i,b_j]=f^2[X_i,X_j]+X_i(f)b_j-X_j(f)b_i\quad(i,j\geq2).
\]
In the bases \(f\eps,b_2,\ldots,b_n\) of \(E\) and
\(b_1,b_2,\ldots,b_n\) of \(E^\sharp\), the inclusion
\(j:E\hookrightarrow E^\sharp\) has matrix
\(\operatorname{diag}(f,1,\ldots,1)\). Let \(\eta_1,\ldots,\eta_n\) be
the degree-one coordinates on \(E^\sharp[1]\) dual to \(b_1,\ldots,b_n\).

\emph{The modification sequence.} Although the hypersurface \(H=(f)\)
may be singular, its pullback to \(E^\sharp[1]\) and the subspace \(Z\)
with ideal \(\II=(f,\eta_1)\subset\OO_{E^\sharp[1]}\) form an admissible
pair. Moreover, \(Z\) is a \(Q\)-subspace: all anchors \(b_i\)
preserve the ideal \((f)\), since \(b_1(f)=df\) and \(b_i(f)=fX_i(f)\)
for \(i\geq2\), and the \(b_1\)-component of \([b_i,b_j]\) is
divisible by \(f^2\) for \(i,j\geq2\). Applying
\cref{thm:supermodification} with \(\mathcal M=\KK_{E^\sharp[1]}\) gives
the short exact sequence of complexes
\begin{equation}\label{eq:scalarsequence}
 0\longrightarrow\BB(E)\longrightarrow\BB(E^\sharp)
 \longrightarrow C\longrightarrow0,
 \qquad C=\bigl(R[\eta_2,\ldots,\eta_n]\beta^\sharp,D_C\bigr),
\end{equation}
where \(\beta^\sharp=(b_1\wedge\cdots\wedge b_n)\otimes\nu\) is the
coordinate volume form of \(\KK_{E^\sharp[1]}\).

\emph{The quotient is a Koszul complex.} Set
\(\theta=\sum_{i=2}^n g_i\eta_i\in R[\eta_2,\ldots,\eta_n]\). Modulo
\(\II=(f,\eta_1)\), the anchors \(b_i=fX_i\) (\(i\geq2\)) vanish on base
polynomials, while the bracket formula above gives
\([b_i,b_j]\equiv X_i(f)b_j-X_j(f)b_i\pmod{f^2}\). The induced odd
derivation on \(\OO_{E^\sharp[1]}/\II=R[\eta_2,\ldots,\eta_n]\)
therefore satisfies
\[
 Q_{E^\sharp}|_R=0,\qquad
 Q_{E^\sharp}\eta_i=-\theta\eta_i\quad(2\leq i\leq n).
\]
Write \(\Delta=\det(X_1,\ldots,X_n)\), so that \(E^\sharp\) has anchor
determinant \(\Delta^\sharp=f^r\Delta\). By \eqref{eq:canonicaltwist},
the coefficient of \(\eta_i\) in the \(1\)-form \(\gamma_{\beta^\sharp}\)
(\(i\geq2\)) is
\[
 \frac{(fX_i)(f^r\Delta)}{f^r\Delta}
 =rX_i(f)+f\frac{X_i(\Delta)}{\Delta}.
\]
Here \(X_i(\Delta)/\Delta=\operatorname{div}_\nu X_i+\sum_{j=1}^n c_{ij}^j\in S\)
is a polynomial, so \(fX_i(\Delta)/\Delta\equiv0\pmod f\), and it
follows that
\(\nabla_{Q_{E^\sharp}}^{\KK_{E^\sharp[1]}}\beta^\sharp\equiv r\theta\beta^\sharp\pmod\II\).
On a homogeneous element of exterior degree \(p\) in
\(\eta_2,\ldots,\eta_n\) (\(0\leq p\leq r\)), the relation
\(Q_{E^\sharp}\eta_i=-\theta\eta_i\) modulo \(\II\) makes
\(Q_{E^\sharp}\) act as \(-p\theta\wedge\), while \(\gamma_{\beta^\sharp}\)
contributes \(+r\theta\wedge\). The induced
differential \(D_C\) on \(C\) is therefore
\begin{equation}\label{eq:scalarKoszul}
  D_C=(r-p)\theta\wedge.
\end{equation}

The coefficient \(r-p\) vanishes only in the top exterior degree
\(p=r\), where \(\theta\wedge-\) is zero anyway. Rescaling exterior
degree \(p\) (\(0\leq p\leq r\)) by the nonzero rational number
\((r-p)!/r!\) therefore conjugates \(D_C=(r-p)\theta\wedge\) into
\(\theta\wedge\). The \(R\)-linear isomorphism
\[
 \eta_{i_1}\cdots\eta_{i_p}\longmapsto
 \partial_{u_{i_1}}\cdots\partial_{u_{i_p}}(u_2\cdots u_n)
\]
intertwines \(\theta\wedge\) with the Koszul differential
\(\delta=\sum_{i=2}^n g_i\partial_{u_i}\). Since \(\beta^\sharp\) has
degree \(-n=-r-1\) and weight
\(n+\sum_{i=2}^n(d+\wt X_i)\), this gives a weight-preserving
isomorphism of complexes
\[
 C\simeq K_R(g_2,\ldots,g_n)\otimes_\C\C\nu
       \otimes_\C\kk{-1}{0}.
\]

\emph{The middle complex is contractible.} On the middle complex
\(\BB(E^\sharp)\) of \eqref{eq:scalarsequence},
every basis field \(b_i\) has nonnegative weight (\(\wt b_1=0\) and
\(\wt b_i=d+\wt X_i\geq1-1=0\) for \(i\geq2\)), while \(\nu\) has weight
\(n>0\). Every homogeneous chain in \(\BB(E^\sharp)\) therefore has
strictly positive weight \(w\geq n\), and Cartan's identity
\(\partial h_\eps+h_\eps\partial=\mathcal L_\eps\) for \(b_1=\eps\)
contracts \(\BB(E^\sharp)\). The long exact cohomology sequence of
\eqref{eq:scalarsequence} gives the connecting isomorphism
\[
 H^{-j}\BB(E)\xleftarrow{\ \sim\ }H^{-j-1}C
 \simeq H^{-j}K_R(g_2,\ldots,g_n)\otimes_\C\C\nu
 \qquad(j\geq0),
\]
proving \eqref{eq:scalarallcohom}--\eqref{eq:scalarcohom}. When
\(f,X_2(f),\ldots,X_n(f)\) is \(S\)-regular, \(g_2,\ldots,g_n\) is an
\(R\)-regular sequence, so \(K_R(g_2,\ldots,g_n)\) is acyclic in negative
degrees. All steps commute with any linear group \(G\) fixing \(f\) and
\(X_1,\ldots,X_n\).
\end{proof}

\subsection{The Solomon--Terao algebra}\label{subsec:solomonterao}
Our first application of \cref{thm:scalarconcentration} takes \(L\) to
be the logarithmic derivations of a free hyperplane arrangement and
recovers the Solomon--Terao complex and algebra. Let \(\A\) be a free
hyperplane arrangement in \(V=\C^n\) that is \emph{essential}, that is,
\(\bigcap_{H\in\A}H=\{0\}\), and put \(L=D(\A)\). Then no nonzero
constant vector field is logarithmic for \(\A\), so all exponents of
\(\A\) are at least \(1\), and we may take the Euler field
\(X_1=\eps\) as the first element of a homogeneous \(S\)-basis
\(X_1,\ldots,X_n\) of \(D(\A)\).

For any homogeneous polynomial \(f\in S\) of degree \(d>0\), the
\emph{Solomon--Terao algebra} of \((\A,f)\), introduced by Abe, Maeno,
Murai, and Numata \cite{AMMN}, is the quotient
\begin{equation}\label{eq:STdefinition}
 \operatorname{ST}(\A,f)=S/D(\A)(f),
 \qquad D(\A)(f)=\{X(f):X\in D(\A)\}=\bigl(df,X_2(f),\ldots,X_n(f)\bigr),
\end{equation}
and the \emph{Solomon--Terao complex} (see \cite{SolomonTerao}) is
\((D^\bullet(\A),\iota_{\dd f})\) in nonpositive degrees. Giving its
degree-\((-j)\) term the weight shift
\[
 C_{\A,f}^{-j}=D^j(\A)\otimes_\C\kk{0}{jd},
 \qquad \delta=\iota_{\dd f},
\]
makes \(\delta\) weight-preserving. Since \(D^j(\A)=\Lambda^j_SD(\A)\)
for free \(\A\), the complex \(C_{\A,f}\) is the Koszul complex
\(K_S(df,X_2(f),\ldots,X_n(f))\). Because \(df\ne0\) is a
non-zero-divisor in \(S\), quotienting out the one-generator Koszul
factor \((S\xrightarrow{df}S)\) gives a quasi-isomorphism
\(C_{\A,f}\xrightarrow{\sim}K_{S/(f)}(g_2,\ldots,g_n)\). Applying
\cref{thm:scalarconcentration} then gives weight-preserving isomorphisms
\begin{equation}\label{eq:STcomparison}
 \begin{aligned}
 H^{-j}\BB\bigl(fD(\A)\bigr)
   &\simeq H^{-j}(C_{\A,f})
             \otimes_\C\C\nu\qquad(j\geq0),\\
 H^0\BB\bigl(fD(\A)\bigr)&\simeq\operatorname{ST}(\A,f)\,\nu.
 \end{aligned}
\end{equation}

For \(d\geq2\), let \(U_d(\A)\subset S_d\) consist of the homogeneous
degree-\(d\) polynomials \(f\) such that \(f|_X\) has no critical point
in \(X\setminus\{0\}\) for every positive-dimensional intersection flat
\(X\), including \(V\). This set is nonempty and Zariski-open
\cite{AMMN}. For \(f\in U_d(\A)\), the sequence
\(df,X_2(f),\ldots,X_n(f)\) is \(S\)-regular (see
\cite{SolomonTerao,AMMN}), so \(\BB(fD(\A))\) is concentrated in degree
zero with Hilbert series \(q^n\prod_{i=1}^n[e_i+d-1]_q\), where
\(e_1,\ldots,e_n\) are the exponents of \(\A\).

In \cref{subsec:resonance}, we will also consider the twisted
complexes \(\BB(fD(\A);L_\lambda)\). For \(f\in U_d(\A)\), they have
the same Solomon--Terao cohomology whenever
\(n+d\lambda\notin\Z_{\leq0}\) and
\(\lambda\notin\{-1,\ldots,-(n-1)\}\). For \(d<n\), their cohomology
jumps at \(\lambda=-k\) with \(1\leq k<n/d\), as we prove in
\cref{prop:twistedscalar}\textup{(b)} and the remark after it.

\subsection{An invariant-theoretic construction}\label{subsec:invariant}
For a finite complex reflection group, \cref{thm:scalarconcentration}
suggests realizing the coinvariant representation in degree zero by an
algebroid \(fL\) with \(f\) invariant and \(L\) spanned by invariant
vector fields. We now determine precisely when such a realization exists.

Let \(W\subset\mathrm{GL}(V)\) be a nontrivial irreducible finite
complex reflection group, with invariant ring
\(S^W=\C[f_1,\ldots,f_n]\) generated by homogeneous basic invariants of
degrees \(d_1\leq\cdots\leq d_n\), coinvariant algebra
\(\Coinv_W=S/(f_1,\ldots,f_n)\), and reflection arrangement \(\A_W\)
with defining polynomial \(P_W=\prod_{H\in\A_W}\alpha_H\). In
particular, we have \(V^W=0\) and \(d_1\geq2\). For any polynomial \(f\in S\), the \emph{Hessian map} is the
\(S\)-linear morphism
\[
 \operatorname{Hess}(f):\Der S\longrightarrow\Omega^1(V),
 \qquad X\longmapsto\sum_{j=1}^n X(\partial_jf)\,\dd z_j,
\]
which is independent of the choice of linear coordinates on \(V\).

We first show that the Orlik--Solomon Hessian condition produces a
realization of \(\Coinv_W\) by an algebroid of the form \(fL\).

\begin{corollary}\label{cor:Hessianconstruction}
Suppose that the restricted Hessian map of the lowest-degree basic
invariant \(f_1\),
\begin{equation}\label{eq:Hessianhypothesis}
 \operatorname{Hess}(f_1):
 (\Der S)^W\longrightarrow\Omega^1(V)^W,
\end{equation}
is an isomorphism of \(S^W\)-modules. Then \(E=f_1D(\A_W)\) is a free
Lie algebroid with a \(W\)-invariant homogeneous basis of
weights \(d_1,\ldots,d_n\) and anchor determinant \(cf_1^nP_W\)
(\(c\in\C^\times\)), and the cohomology of its canonical complex satisfies
\[
 H^k\BB(E)=0\quad(k<0),\qquad
 H^0\BB(E)\simeq
 q^n\det(V^*)\otimes\Coinv_W
\]
as a graded \(W\)-representation.
\end{corollary}

\begin{proof}
By Orlik and Solomon~\cite[Lem.~2.21]{OS}, the differentials
\(\dd f_1,\ldots,\dd f_n\) form an \(S^W\)-basis of
\(\Omega^1(V)^W\). Under the isomorphism
\eqref{eq:Hessianhypothesis}, define
\(X_1,\ldots,X_n\in(\Der S)^W\) by
\[
 \operatorname{Hess}(f_1)(X_i)=(d_1-1)\,\dd f_i\qquad(1\leq i\leq n).
\]
Since \(d_1\geq2\), these fields form a homogeneous \(S^W\)-basis of
\((\Der S)^W\). The Hessian map raises weights by \(d_1\), so
\(\wt X_i=d_i-d_1\). Euler's identity gives
\(\operatorname{Hess}(f_1)(\eps)=(d_1-1)\,\dd f_1\), and injectivity
of the restricted Hessian map then gives \(X_1=\eps\).

We next identify the \(S\)-span of these fields. Let \(H\) be a
reflecting hyperplane and \(s\in W\) a reflection with fixed space
\(H\). For \(v\in H\), invariance gives
\(X_i(v)=X_i(sv)=sX_i(v)\), so \(X_i(v)\) lies in \(H\). Thus
\(X_i(\alpha_H)\) vanishes on \(H\), and is therefore divisible by
\(\alpha_H\). This proves that \(X_i\in D(\A_W)\) for every \(i\).
The coefficient matrix \(\bigl(X_j(z_i)\bigr)_{i,j}\) of our
homogeneous \(S^W\)-basis has determinant
\[
 \det\bigl(X_j(z_i)\bigr)_{1\leq i,j\leq n}=cP_W,
 \qquad c\in\C^\times,
\]
by \cite[Lem.~2.27(ii)]{OS}. The Saito--Ziegler criterion
(\cref{prop:determinant}) now shows that \(X_1,\ldots,X_n\) form
an \(S\)-basis of \(D(\A_W)\).

Multiplying these fields by \(f_1\) gives a homogeneous invariant
\(S\)-basis of \(E=f_1D(\A_W)\), of weights \(d_1,\ldots,d_n\).
Its coefficient determinant is \(cf_1^nP_W\). Since \(D(\A_W)\) is
closed under the bracket, so is \(f_1D(\A_W)\).

To compute the canonical cohomology, we evaluate the fields \(X_i\)
on \(f_1\). Contracting their defining equations with \(\eps\)
and using the symmetry of the Hessian gives
\[
 (d_1-1)X_i(f_1)
 =\bigl(\operatorname{Hess}(f_1)(\eps)\bigr)(X_i)
 =\bigl(\operatorname{Hess}(f_1)(X_i)\bigr)(\eps)
 =(d_1-1)d_if_i,
\]
so \(X_i(f_1)=d_if_i\). Therefore,
\[
 (f_1,X_2(f_1),\ldots,X_n(f_1))=(f_1,\ldots,f_n).
\]
The basic invariants form an \(S\)-regular sequence by Chevalley's
theorem \cite{Chevalley}. Applying \cref{thm:scalarconcentration}
with \(L=D(\A_W)\) and \(f=f_1\), we obtain
\(H^0\BB(E)\simeq\Coinv_W\,\nu\) and vanishing in negative degrees.
This identification is \(W\)-equivariant because \(f_1\) and all
the \(X_i\) are invariant. Finally, \(\nu\) has weight \(n\) and
spans \(\det(V^*)\), giving the stated grading and character.
\end{proof}

\begin{example}\label{ex:dihedral}
Let \(W\) be the dihedral group of order \(2m\), \(m\geq3\), acting on
\(V=\C^2\) as the complexified symmetry group of a regular \(m\)-gon.
In the coordinates \(u=x+iy\) and \(v=x-iy\), the rotations act by
\(u\mapsto\zeta u\), \(v\mapsto\zeta^{-1}v\) and the reflections by
\(u\mapsto\zeta v\), \(v\mapsto\zeta^{-1}u\), where \(\zeta^m=1\). The
basic invariants are \(f_1=uv=x^2+y^2\) and \(f_2=u^m+v^m\), and the
\(m\) mirrors are the lines \(u=\zeta v\), so that \(P_W=u^m-v^m\). The
invariant vector fields
\[
 X_1=\eps=u\partial_u+v\partial_v,\qquad
 X_2=v^{m-1}\partial_u+u^{m-1}\partial_v
\]
have determinant \(u^m-v^m\), so they form a basis of \(D(\A_W)\) by
\cref{prop:determinant}. Since \(X_2(f_1)=u^m+v^m=f_2\) and
\(f_1,f_2\) is a regular sequence, \cref{thm:scalarconcentration} shows
that the algebroid \(E=f_1D(\A_W)\) has cohomology concentrated in
degree zero, with
\[
 H^0\BB(E)\simeq S/(uv,\,u^m+v^m)\,\nu=\Coinv_W\,\nu,
 \qquad
 \Hilb\bigl(H^0\BB(E),q\bigr)=q^2(1+q)(1+q+\cdots+q^{m-1}).
\]
In words, \(E\) consists of the vector fields tangent to the \(m\)
mirrors that vanish on the two isotropic lines \(x\pm iy=0\), and its
canonical complex realizes the \(2m\)-dimensional coinvariant
representation of \(W\), with the volume-form shift and character.
This is the dihedral case of \cref{cor:Hessianconstruction}.
\end{example}

Orlik and Solomon~\cite{OS}
proved that
\eqref{eq:Hessianhypothesis} holds precisely when \(W\) is either the
complexification of an irreducible finite real reflection group or a
Shephard group, meaning the symmetry group of a regular complex
polytope. For Weyl groups, Abe,
Horiguchi, Masuda, Murai, and Sato \cite[Thm.~3.9]{AHMMS} proved the
ideal equality giving
\(\operatorname{ST}(\A_W,f_1)\simeq\Coinv_W\) (see also
\cite{AMMN}). The twelve exceptional irreducible
rank-two Shephard groups are listed in \cite[Tab.~1]{OS}:
\[
 G_4,G_5,G_6,G_8,G_9,G_{10},G_{14},G_{16},G_{17},G_{18},G_{20},G_{21}.
\]

To prove the converse and characterize all realizations of the form
\(fL\), we first establish an algebraic criterion. Write \(S^W_+\) for
the invariants of positive degree, which generate the ideal
\((S^W_+)S=(f_1,\ldots,f_n)\) of \(S\).

\begin{proposition}\label{prop:reflectionlimitation}
Let \(W\subset\mathrm{GL}(V)\) be a nontrivial irreducible finite
complex reflection group with basic invariant degrees
\(d_1\leq\cdots\leq d_n\). Suppose that \(f\in S^W\) is a nonzero
homogeneous invariant of degree \(d>0\) and that
\(X_1=\eps,X_2,\ldots,X_n\in(\Der S)^W\) are homogeneous invariant
polynomial vector fields, linearly independent over \(S\), such that
\[
 \{d+\wt X_i\}_{i=1}^n=\{d_i\}_{i=1}^n
 \qquad\text{and}\qquad
 \bigl(f,X_2(f),\ldots,X_n(f)\bigr)=(S^W_+)S.
\]
Then \(d=d_1\), \(d_i>d_1\) for all \(i>1\), and \(f\) is a nonzero
scalar multiple of \(f_1\). In addition,
\(\operatorname{Hess}(f):(\Der S)^W\to\Omega^1(V)^W\) is an
isomorphism of \(S^W\)-modules, and \(X_1,\ldots,X_n\) form an
\(S^W\)-basis of \((\Der S)^W\) and an \(S\)-basis of \(D(\A_W)\).
\end{proposition}

\begin{proof}
Because \(W\) is nontrivial and irreducible, \(V^W=0\), so no nonzero
constant vector field is \(W\)-invariant. Hence \(\wt X_i\geq0\) for all
\(i\), and since \(\wt X_1=\wt\eps=0\), matching the multisets of
weights gives \(d=d_1\geq2\). By Schur's lemma, every \(W\)-invariant
field of weight zero is a scalar multiple of \(\eps\). Since
\(X_1,\ldots,X_n\) are \(S\)-linearly independent, \(d_1\) has
multiplicity one among the basic degrees, so \(d_i>d_1\) for \(i>1\) and
\(f=cf_1\) (\(c\in\C^\times\)).

We first show that the Hessian matrix of \(f\) has nonzero determinant.
Each \(X_i(f)=\sum_{j=1}^n X_i(z_j)\partial_jf\) belongs to the
Jacobian ideal \(J_f=(\partial_1f,\ldots,\partial_nf)\), and Euler's
identity \(f=d^{-1}\eps(f)\) shows that \(f\) belongs to \(J_f\) as
well. The ideal hypothesis therefore gives
\((S^W_+)S\subseteq J_f\). Thus \(S/J_f\) is a quotient of the
finite-dimensional coinvariant algebra \(S/(S^W_+)S\), and is itself
finite-dimensional.

Put \(R_f=\C[\partial_1f,\ldots,\partial_nf]\). To see what this
finiteness implies, choose homogeneous representatives for a basis of
\(S/J_f\). Every homogeneous polynomial \(p\in S\) is a linear
combination of these representatives plus an expression
\(\sum_j a_j\partial_jf\). The coefficients \(a_j\) may be taken
homogeneous of degree \(\deg p-(d-1)\), which is smaller than
\(\deg p\), since \(d\geq2\). Induction on degree now shows that the
chosen representatives generate \(S\) as an \(R_f\)-module.
So the extension of fraction fields
\(\operatorname{Frac}(R_f)\subset K=\C(z_1,\ldots,z_n)\) is
algebraic. Hence \(R_f\) has transcendence degree \(n\), and its \(n\)
generators \(\partial_1f,\ldots,\partial_nf\) are algebraically
independent. In characteristic zero, their Jacobian determinant is
therefore nonzero. Their Jacobian matrix is the Hessian matrix of \(f\),
so we have proved
\[
 \det\operatorname{Hess}(f)\ne0.
\]

Reorder \(X_2,\ldots,X_n\) so that \(d_1+\wt X_j=d_j\).
Because \(f\) and \(X_j\) are invariant, the one-form
\(\operatorname{Hess}(f)(X_j)\) is invariant. The Hessian map raises
weights by \(d=d_1\), so this one-form has weight \(d_j\). We may
therefore expand it in the \(S^W\)-basis
\(\dd f_1,\ldots,\dd f_n\) of \(\Omega^1(V)^W\):
\[
 \operatorname{Hess}(f)(X_j)=\sum_{i=1}^n c_{ij}\,\dd f_i,
 \qquad c_{ij}\in(S^W)_{d_j-d_i}.
\]
Every nonzero term in the determinant of \(C=(c_{ij})\) has degree
\(\sum_jd_j-\sum_id_i=0\), so \(\det C\) is a constant.
This constant is nonzero: the fields \(X_j\) are independent over
\(K\), and the Hessian is invertible over \(K\), so their images
are independent over \(K\) as well. So \(C\) is nonsingular,
and \(C\in\mathrm{GL}_n(S^W)\).

It follows that the forms \(\operatorname{Hess}(f)(X_j)\) form an
\(S^W\)-basis of \(\Omega^1(V)^W\), proving that the restricted
Hessian map is surjective. It is also injective, since the full
Hessian map is invertible over \(K\), so it is an isomorphism.
In particular, for any invariant vector field \(X\), we can write
\[
 \operatorname{Hess}(f)(X)
 =\sum_j a_j\operatorname{Hess}(f)(X_j),
 \qquad a_j\in S^W.
\]
Injectivity gives \(X=\sum_j a_jX_j\). Together with the assumed
linear independence, this proves that \(X_1,\ldots,X_n\) form an
\(S^W\)-basis of \((\Der S)^W\).

Finally, every invariant vector field is tangent to the mirrors by the
fixed-space argument in the proof of \cref{cor:Hessianconstruction}.
In particular, \(X_j\in D(\A_W)\), and Orlik and Solomon
\cite[Lem.~2.27(ii)]{OS} give the coefficient determinant
\[
 \det\bigl(X_j(z_i)\bigr)_{1\leq i,j\leq n}=cP_W,
 \qquad c\in\C^\times.
\]
Applying \cref{prop:determinant}, we conclude that the same fields
form an \(S\)-basis of \(D(\A_W)\).
\end{proof}

Combining \cref{cor:Hessianconstruction,prop:reflectionlimitation}, we
obtain a complete characterization of realizations by algebroids \(fL\).

\begin{theorem}\label{thm:commonfactorcriterion}
Let \(W\subset\mathrm{GL}(V)\) be a nontrivial irreducible finite
complex reflection group. There exist a nonzero homogeneous \(f\in S^W\)
of positive degree and a free bracket-closed \(S\)-submodule
\(L\subset\Der S\) of rank \(n\) admitting a homogeneous
\(W\)-invariant basis such that
\begin{equation}\label{eq:commonfactorcoinvariants}
 H^0\BB(fL)\simeq q^n\det(V^*)\otimes\Coinv_W
\end{equation}
as a graded \(W\)-representation if and only if the Hessian map
\eqref{eq:Hessianhypothesis} is an isomorphism. For every such pair,
\(f=cf_1\) with \(c\in\C^\times\), \(L=D(\A_W)\), and
\(H^k\BB(fL)=0\) for \(k<0\). For the necessity direction, equality of
graded Hilbert series in \eqref{eq:commonfactorcoinvariants} suffices.
\end{theorem}

\begin{proof}
Sufficiency is \cref{cor:Hessianconstruction}. For necessity, let
\(X_1,\ldots,X_n\) be a homogeneous \(W\)-invariant basis of \(L\), and
put \(d=\deg f\) and \(r_i=\wt X_i\). Since \(W\) is nontrivial and
irreducible, \(d\geq d_1\geq2\) and \(r_i\geq0\). In the constant
top form \(\nu\), \eqref{eq:zerocohom} gives
\[
 H^0\BB(fL)=\left(S\Big/\sum_{i=1}^n B_i(S)\right)\nu,
 \qquad B_i(p)=fX_i(p)+\operatorname{div}_\nu(fX_i)p.
\]
Each \(B_i\) raises polynomial degree by \(d+r_i\). The Hilbert series
of \(\Coinv_W\) first differs from that of \(S\) in degree \(d_1\), so
the image \(\sum_iB_i(S)\) is nonzero in degree \(d_1\), and some
\(d+r_i\) is at most \(d_1\). Since \(d\geq d_1\) and \(r_i\geq0\), this
forces \(d=d_1\) and \(r_i=0\). By Schur's lemma, a \(W\)-invariant field of weight zero is a
scalar multiple of \(\eps\). Reordering and rescaling the basis, we may
therefore take \(X_1=\eps\).

By \cref{thm:scalarconcentration}, \(H^0\BB(fL)\simeq(S/I)\nu\), where
\[
 I=(f,X_2(f),\ldots,X_n(f))\subseteq J=(S^W_+)S.
\]
The inclusion holds because all displayed generators are invariants of
positive degree. The surjection \(S/I\to S/J\) and equality of Hilbert
series imply \(I=J\). Let \(\mathfrak m=(z_1,\ldots,z_n)\). The basic
invariants \(f_1,\ldots,f_n\) form a minimal homogeneous generating set
of \(J\), so \(J/\mathfrak mJ\) has dimension \(n\), with a basis in
degrees \(d_1,\ldots,d_n\). The classes of
\(f,X_2(f),\ldots,X_n(f)\) span this \(n\)-dimensional space, so they
form a homogeneous basis. In particular, each \(X_i(f)\) is nonzero,
of degree \(d+r_i\), and these degrees are \(d_1,\ldots,d_n\), with
multiplicity.
Both hypotheses of \cref{prop:reflectionlimitation} hold, giving
\(f=cf_1\), \(L=D(\A_W)\), and the Hessian isomorphism. Since
\(f,X_2(f),\ldots,X_n(f)\) have no common zero except the origin, they
form an \(S\)-regular sequence, and we also obtain the asserted vanishing in
negative degrees from \cref{thm:scalarconcentration}.
\end{proof}

\subsection{The Shephard group \texorpdfstring{$G_{32}$}{G32}}
\label{subsec:obstructions}
Beyond algebroids of the form \(fL\), we now ask what the concentrated
cohomology tells us about an arbitrary free realization. It forces the
weights of an invariant basis, and we use this to treat the Shephard
group \(G_{32}\), where no multiarrangement works yet our Hessian
construction succeeds.

\begin{proposition}\label{prop:invariantweights}
Let \(W\subset\mathrm{GL}(V)\) be a finite complex reflection group,
where \(n=\dim V\), with basic invariant degrees
\(d_1\leq\cdots\leq d_n\). Suppose that a homogeneous \(W\)-invariant
free bracket-closed \(S\)-submodule \(E\subset\Der S\) of rank \(n\)
satisfies
\[
 H^j\BB(E)=0\quad(j<0),\qquad
 H^0\BB(E)\simeq q^n\det(V^*)\otimes\Coinv_W
\]
as a graded \(W\)-representation. Then \(E\) admits a homogeneous
\(W\)-invariant \(S\)-basis of weights \(d_1,\ldots,d_n\).
\end{proposition}

\begin{proof}
We first choose homogeneous generators compatibly with the action of
\(W\). Let \(\mathfrak m=(z_1,\ldots,z_n)\) and consider the graded
vector space \(U=E/\mathfrak mE\). It has dimension \(n\), since \(E\)
is free of rank \(n\), and inherits an action of \(W\). The weight
spaces \(E_k\), and hence \(U_k\), vanish for \(k<-1\).

Choose homogeneous lifts of a basis of \(U\), giving a
weight-preserving linear map \(\ell_0:U\to E\). Averaging gives
\[
 \ell(u)=\frac{1}{|W|}\sum_{w\in W}w\cdot\ell_0(w^{-1}\cdot u).
\]
This map commutes with \(W\), and \(\ell(u)\) still has class \(u\)
in \(U\). Its images generate \(E\) over \(S\). Indeed, for a
homogeneous field \(X\in E_k\), subtracting the lift of its class
in \(U_k\) leaves an element of
\[
 (\mathfrak mE)_k=\sum_{i=1}^n z_iE_{k-1}.
\]
Induction on \(k\), starting at \(k=-1\), proves generation.
The \(n\) lifted basis vectors therefore span the
\(n\)-dimensional vector space obtained from \(E\) by extending
coefficients to \(\C(z_1,\ldots,z_n)\). So they are
linearly independent over that field, and hence over \(S\).
Thus
\[
 \varphi:S\otimes_\C U\xrightarrow{\ \sim\ }E,
 \qquad s\otimes u\longmapsto s\ell(u),
\]
is an isomorphism of graded \(S\)-modules compatible with \(W\),
where \(W\) acts on both tensor factors.

We now compare graded characters. The isomorphism \(\varphi\) gives
\(\BB^{-p}(E)\simeq S\otimes_\C\Lambda^pU\otimes_\C\C\nu\).
For \(g\in W\), choose a homogeneous \(g\)-eigenbasis of \(U\),
ordered by weights \(w_1\leq\cdots\leq w_n\), and let
\(\alpha_1,\ldots,\alpha_n\) be its eigenvalues. Each \(w_i\) is
at least \(-1\), and each \(\alpha_i\) is a root of unity because
\(g\) has finite order. In the alternating character of the exterior
powers of \(U\), the \(i\)-th basis vector contributes
\(1-\alpha_iq^{w_i}\): choosing that vector increases the exterior
degree by one. The weight and action on \(\nu\) contribute
\(q^n\det(g\mid V^*)\), so
\[
 \sum_{p=0}^n(-1)^p\chi_{\BB^{-p}(E)}(g,q)
 =q^n\det(g\mid V^*)\chi_S(g,q)
       \prod_{i=1}^n(1-\alpha_iq^{w_i}).
\]

For comparison, choose basic invariants \(f_1,\ldots,f_n\) of
degrees \(d_1,\ldots,d_n\), and put \(S_i=S/(f_1,\ldots,f_i)\),
with \(S_0=S\).
The basic invariants form a regular sequence, so multiplication
by \(f_i\) on \(S_{i-1}\) is injective and has cokernel \(S_i\).
Since \(f_i\) is invariant of weight \(d_i\), taking graded
characters gives
\[
 \chi_{S_i}(g,q)=(1-q^{d_i})\chi_{S_{i-1}}(g,q),
 \qquad
 \chi_{\Coinv_W}(g,q)=\chi_S(g,q)\prod_{i=1}^n(1-q^{d_i}).
\]
In each weight, the alternating character of a complex equals
that of its cohomology. Our hypotheses therefore identify the
alternating character of \(\BB(E)\) with the character of
\(q^n\det(V^*)\otimes\Coinv_W\). Cancelling the common nonzero
factor \(q^n\det(g\mid V^*)\chi_S(g,q)\) gives
\begin{equation}\label{eq:codegreechar}
 \prod_{i=1}^n(1-\alpha_iq^{w_i})
 =\prod_{i=1}^n(1-q^{d_i})
 \qquad\text{in }\C[q,q^{-1}].
\end{equation}

First take \(g=1\), so all \(\alpha_i=1\). Since \(d_i\geq1\),
the right-hand side has constant term one. No \(w_i\) can be
zero, since that would make the left-hand side vanish
identically. Nor can a negative weight occur: the only possible
negative value is \(-1\), and if it occurs \(r\geq1\) times,
the lowest-degree term on the left is \((-1)^r q^{-r}\).
All \(w_i\) are therefore positive.

Let \(m\) be the multiplicity of the smallest basic degree \(d_1\).
The first nonconstant term on the right is \(-m q^{d_1}\).
On the left, the first nonconstant term has degree equal to the
smallest \(w_i\), and its coefficient is minus the number of weights
with that value.
It follows that \(w_1=\cdots=w_m=d_1\), with exactly \(m\)
occurrences. Cancelling \((1-q^{d_1})^m\) and repeating the
comparison for the remaining factors proves that
\(w_i=d_i\) for every \(i\).

Now let \(g\in W\) be arbitrary. The weights of its homogeneous
eigenbasis are still \(d_1,\ldots,d_n\), since the grading of
\(U\) is fixed. Comparing the coefficient of \(q^{d_1}\) in
\eqref{eq:codegreechar} gives
\[
 \alpha_1+\cdots+\alpha_m=m.
\]
Each \(\alpha_i\) has absolute value one, so
\(\operatorname{Re}(\alpha_i)\leq1\), with equality only when
\(\alpha_i=1\). Taking real parts forces
\(\alpha_1=\cdots=\alpha_m=1\). We can therefore cancel
\((1-q^{d_1})^m\) and repeat with the next distinct degree.
This proves that every eigenvalue of \(g\) on \(U\) is one.
As \(g\) has finite order, it is diagonalizable and hence acts
as the identity. Since \(g\) was arbitrary, \(W\) acts trivially on \(U\).

The map \(\ell\) commutes with \(W\), so the lifts of a homogeneous
basis of \(U\) are invariant. They give the required homogeneous
\(W\)-invariant \(S\)-basis \(Y_1,\ldots,Y_n\) of \(E\), with
\(\wt Y_i=d_i\).
\end{proof}

Even for a group satisfying the Hessian condition
\eqref{eq:Hessianhypothesis}, a free realization need not come from a
multiarrangement. Dotsenko
asks which
exceptional complex reflection groups \(W\) admit a \(W\)-invariant
multiarrangement \((\A,\mm)\) whose logarithmic module \(D(\A,\mm)\) is
free with a \(W\)-invariant basis of weights equal to the basic
invariant degrees \(d_1,\ldots,d_n\).

For the Shephard group \(W=G_{32}\) on \(V=\C^4\), the basic invariant
degrees are \((12,18,24,30)\), the group order is \(155520\), and the
reflection arrangement \(\A_W\) has \(40\) hyperplanes (see
\cite[Tab.~VII]{ST} and \cite[Tab.~1]{OS}). Suppose that \((\A,\mm)\) is
a \(G_{32}\)-invariant multiarrangement in \(V\) whose module
\(D(\A,\mm)\) is free and realizes \(q^4\det(V^*)\otimes\Coinv_{G_{32}}\)
with cohomology concentrated in degree zero. By
\cref{prop:invariantweights}, it has an invariant basis of weights
\((12,18,24,30)\), hence exponents \((13,19,25,31)\) and, by
\cref{prop:determinant}, total multiplicity \(|\mm|=13+19+25+31=88\).
This is the multiarrangement that Dotsenko's construction calls for, and
we now show that no \(G_{32}\)-invariant multiarrangement of total
multiplicity \(88\) exists.

\begin{proposition}\label{prop:G32}
There is no \(G_{32}\)-invariant multiarrangement of hyperplanes
in \(\C^4\) of total multiplicity \(88\). In particular, no
\(G_{32}\)-invariant free multiarrangement has exponents
\((13,19,25,31)\).
\end{proposition}

\begin{proof}
A \(G_{32}\)-invariant multiplicity function is constant on each
\(G_{32}\)-orbit \(O\) of hyperplanes in \(\C^4\), so its total
multiplicity is \(\sum_O r_O|O|\) with integers \(r_O\geq0\). The center
\(Z(G_{32})\simeq\mu_6\) acts by scalars and fixes every hyperplane, and
the projective quotient is the simple group
\(G_{32}/Z(G_{32})\simeq\operatorname{PSp}_4(3)\simeq\operatorname{PSU}_4(2)\)
of order \(25920\) (see \cite[p.~63 and Thm.~2.7]{BonnafeG32}).
Because \(\C^4\) is irreducible, no hyperplane is fixed by \(G_{32}\),
so the stabilizer of any hyperplane maps to a proper subgroup of
\(\operatorname{PSp}_4(3)\) contained in one of its maximal subgroups.
By the \emph{Atlas} \cite{ATLAS}, the maximal subgroups of
\(\operatorname{PSp}_4(3)\) have orders \(960,720,648,648,576\), and so
indices \(27,36,40,40,45\). The size \(|O|\) of every hyperplane orbit
is therefore a positive integer multiple of one of \(27,36,40,45\).
Since all these indices except \(40\) are divisible by \(9\), an
equality \(\sum_O r_O|O|=88\) would give \(40a+9b=88\) with integers
\(a,b\geq0\). Modulo \(9\) this requires \(4a\equiv7\pmod9\), so
\(a\equiv4\pmod9\), which forces \(a\geq4\) and \(40a\geq160>88\), a
contradiction.
\end{proof}

By \cref{prop:G32} and the preceding paragraph, no \(G_{32}\)-invariant
multiarrangement realizes the coinvariants of \(G_{32}\), so
Dotsenko's construction~\cite{Dotsenko}
cannot be carried out for this
group. In fact, the proof shows that every hyperplane orbit
of \(G_{32}\) has at least \(27\) elements, so the degree-\(12\) basic
invariant \(f_{12}\) has no linear factor. Instead, because \(G_{32}\)
is a Shephard group, \cref{cor:Hessianconstruction} provides the
algebroid
\[
 E=f_{12}D(\A_{G_{32}}),\qquad \det\rho_E=cf_{12}^4P_{G_{32}},
\]
whose vector fields vanish along \(f_{12}=0\). This algebroid is free
with \(G_{32}\)-invariant basis weights \((12,18,24,30)\) and satisfies
\(H^k\BB(E)=0\) (\(k<0\)) and
\(H^0\BB(E)\simeq q^4\det(V^*)\otimes\Coinv_{G_{32}}\).

The full exceptional classification for the canonical complex
\(\BB(E)\), with no additional coefficient \(Q\)-line bundle, is the
subject of a joint paper with Dotsenko \cite{DV}. There we
compare the weights in \cref{prop:invariantweights} with the codegrees
of \(W\), which are the weights of a homogeneous \(S^W\)-basis of
\((\Der S)^W\), and combine this comparison with new constructions
and obstructions.

Exactly \(25\) of
the \(34\) exceptional irreducible complex reflection groups admit a
free realization as in \cref{prop:invariantweights}. The exceptions
are \(G_{12},G_{13},G_{22},G_{24},G_{27},G_{29},G_{31},G_{33}\), and
\(G_{34}\). Exactly \(18\) admit a realization by an invariant free
multiarrangement: sixteen rank-two groups and \(G_{25},G_{26}\).
For \(G_7,G_{11},G_{15}\), and \(G_{19}\), which do not satisfy
\eqref{eq:Hessianhypothesis}, these multiarrangements give realizations
beyond the common-factor construction. The six real exceptional groups
and \(G_{32}\) admit free algebroid realizations but no invariant free
multiarrangement realizations.

\subsection{Logarithmic twists and resonance}\label{subsec:resonance}
We now extend \cref{thm:scalarconcentration} to logarithmic
\(Q\)-line bundles along \(f=0\), whose generators play the role of
the multivalued functions \(f^\lambda\). Retain the hypotheses of that
theorem and put
\[
 E=fL,\qquad E^\sharp=S\eps\oplus\bigoplus_{i=2}^n SfX_i,
 \qquad R=S/(f),\qquad g_i=X_i(f)\bmod f.
\]
Let \(\eta_1,\ldots,\eta_n\) be dual to the basis
\(b_1=\eps\), \(b_i=fX_i\) for \(i\geq2\), and let
\(J:E[1]\to E^\sharp[1]\) be the elementary modification from the
proof of \cref{thm:scalarconcentration}. This basis and \(\nu\) give
the canonical generator
\(\beta^\sharp=(b_1\wedge\cdots\wedge b_n)\otimes\nu\).
The odd function
\[
 \frac{Q_{E^\sharp}f}{f}=d\eta_1+\sum_{i=2}^n X_i(f)\eta_i
\]
of degree one and weight zero is regular on \(E^\sharp[1]\), because
\(b_1(f)=df\) and \(b_i(f)=fX_i(f)\) for \(i\geq2\). Since \(f\) is an
even non-zero-divisor in \(\OO_{E^\sharp[1]}\), \(Q_{E^\sharp}^2f=0\),
and the odd function \(Q_{E^\sharp}f\) squares to zero, the quotient
rule in \(\OO_{E^\sharp[1]}[f^{-1}]\) gives
\(Q_{E^\sharp}(Q_{E^\sharp}f/f)=0\). For every \(\lambda\in\C\), we
therefore obtain a \(Q_{E^\sharp}\)-line bundle \(L_\lambda\) on
\(E^\sharp[1]\) with even generator \(u\) of degree and weight zero,
and operator
\(\nabla_{Q_{E^\sharp}}^{L_\lambda}u=\gamma_\lambda u\), where
\(\gamma_\lambda=\lambda Q_{E^\sharp}f/f\). Its pullback along \(J\),
still denoted \(L_\lambda\), has connection function
\(\lambda Q_Ef/f\) on \(E[1]\).

Before giving the general statement, let us see explicitly how the
cohomology can change.

\begin{example}\label{ex:resonantjump}
Take \(S=\C[x,y,z]\), \(\nu=\dd x\wedge\dd y\wedge\dd z\), and the
logarithmic module \(L=D(xyz)\) of the three coordinate planes, with
commuting homogeneous basis
\[
 X_1=\eps,\qquad X_2=y\partial_y,\qquad X_3=z\partial_z,
 \qquad f=x^2+y^2+z^2.
\]
Put \(E=fL\). The sequence
\[
 \bigl(f,X_2(f),X_3(f)\bigr)
 =(x^2+y^2+z^2,2y^2,2z^2)
\]
is \(S\)-regular and generates the ideal \((x^2,y^2,z^2)\).
Thus \cref{thm:scalarconcentration} gives
\(H^{<0}\BB(E)=0\) and
\(H^0\BB(E)\simeq(S/(x^2,y^2,z^2))\nu\), of dimension eight.

At \(\lambda=-1\), the last differential is
\[
 fX_i\otimes h\nu\otimes u\longmapsto
 \bigl(\operatorname{div}_\nu(hfX_i)-hX_i(f)\bigr)\nu\otimes u
 =f\bigl(X_i(h)+h\operatorname{div}_\nu X_i\bigr)\nu\otimes u.
\]
Its image is contained in \(fS\nu\otimes u\). For \(X_1=\eps\), the
operator on the right is \(f(\eps+3)\), whose image is all of
\(fS\nu\otimes u\). Hence
\[
 H^0\BB(E;L_{-1})\simeq (S/(f))\nu
\]
is infinite-dimensional. The following proposition also gives
\(H^{-1}\BB(E;L_{-1})\simeq(y^2,z^2)R\otimes_\C\C\nu\neq0\) and
\(H^{-2}\BB(E;L_{-1})=H^{-3}\BB(E;L_{-1})=0\).
\end{example}

Write \(K=K_R(g_2,\ldots,g_n)\), and denote by
\(\delta_k:K^{-k}\to K^{-(k-1)}\) its differential in degree \(-k\),
which is zero for \(k\geq n\). We first give sufficient conditions on
the parameter for the Koszul comparison to remain valid. At
\(\lambda=-1\), one
Koszul differential disappears, giving the splitting in part
\textup{(b)}. Under the regular-sequence hypothesis, this produces the
cohomology jump illustrated above.

\begin{proposition}\label{prop:twistedscalar}
Under the hypotheses of \cref{thm:scalarconcentration}, let
\(\lambda\in\C\).
\begin{enumerate}[label=\textup{(\alph*)}]
\item If \(n+d\lambda\notin\Z_{\leq0}\) and
\(\lambda\notin\{-1,-2,\ldots,-(n-1)\}\), then there are
weight-preserving isomorphisms
\begin{equation}\label{eq:twistedscalarall}
 H^{-j}\BB(E;L_\lambda)\simeq H^{-j}(K)\otimes_\C\C\nu
 \qquad(j\geq0).
\end{equation}
In particular,
\(H^0\BB(E;L_\lambda)\simeq S/(f,X_2(f),\ldots,X_n(f))\,\nu\), and if
\(f,X_2(f),\ldots,X_n(f)\) is an \(S\)-regular sequence, then
\(H^k\BB(E;L_\lambda)=0\) for all \(k<0\).
\item If \(d<n\) and \(\lambda=-1\), then there are weight-preserving
isomorphisms
\[
 H^0\BB(E;L_{-1})\simeq R\nu,\qquad
 H^{-1}\BB(E;L_{-1})\simeq(K^{-1}/\im\delta_2)\otimes_\C\C\nu,
\]
and \(H^{-j}\BB(E;L_{-1})\simeq H^{-j}(K)\otimes_\C\C\nu\) for
\(j\geq2\). In particular, if \(f,X_2(f),\ldots,X_n(f)\) is an
\(S\)-regular sequence, then \(H^{-j}\BB(E;L_{-1})=0\) for \(j\geq2\),
while
\[
 H^{-1}\BB(E;L_{-1})\simeq(g_2,\ldots,g_n)R\otimes_\C\C\nu\neq0.
\]
\end{enumerate}
If a finite group \(G\subset\mathrm{GL}(V)\) fixes \(f\) and each
\(X_i\), all isomorphisms in \textup{(a)} and \textup{(b)} are
\(G\)-equivariant.
\end{proposition}

\begin{proof}
Apply \cref{thm:supermodification} with
\(\mathcal M=\KK_{E^\sharp[1]}\otimes_{\OO_{E^\sharp[1]}}L_\lambda\)
to the modification \(J:E[1]\to E^\sharp[1]\) from the proof of
\cref{thm:scalarconcentration}. This gives the short exact sequence
\begin{equation}\label{eq:twistedscalarseq}
 0\longrightarrow\BB(E;L_\lambda)
 \longrightarrow\BB(E^\sharp;L_\lambda)
 \longrightarrow C_\lambda\longrightarrow0,
 \qquad
 C_\lambda=\bigl(R[\eta_2,\ldots,\eta_n](\beta^\sharp\otimes u),
                 D_{C,\lambda}\bigr).
\end{equation}
For \(h_\eps=\eps\wedge-\), the Cartan identity~\eqref{eq:Cartan} and
\[
  \iota_{\gamma_\lambda}h_\eps  +h_\eps\iota_{\gamma_\lambda}
  =\gamma_\lambda(\eps)\operatorname{id}
\]
give the homotopy relation on \(\BB(E^\sharp;L_\lambda)\):
\[
 (\partial+\iota_{\gamma_\lambda})h_\eps
 +h_\eps(\partial+\iota_{\gamma_\lambda})
 =\mathcal L_\eps+\gamma_\lambda(\eps)
 =\mathcal L_\eps+d\lambda.
\]
Every homogeneous chain in \(\BB(E^\sharp;L_\lambda)\) has
weight \(w\in n+\Z_{\geq0}\) (since \(\wt b_i\geq0\), \(\wt\nu=n\), and
\(\wt u=0\)). In both \textup{(a)} and \textup{(b)}, we have
\(n+d\lambda\notin\Z_{\leq0}\), which ensures
\(w+d\lambda\neq0\) for all such \(w\), so \(\BB(E^\sharp;L_\lambda)\)
is acyclic and \eqref{eq:twistedscalarseq} induces connecting
isomorphisms
\(H^{-j}\BB(E;L_\lambda)\xleftarrow{\sim}H^{-j-1}C_\lambda\) for all
\(j\geq0\).

Put \(r=n-1\). Modulo \(\II=(f,\eta_1)\), we have
\(\gamma_\lambda\equiv\lambda\theta\pmod\II\) and
\(\gamma_{\beta^\sharp}\equiv r\theta\pmod\II\), where
\(\theta=\sum_{i=2}^n g_i\eta_i\). Since \(Q_{E^\sharp}\) acts as
\(-p\theta\wedge\) on exterior degree \(p\) (\(0\leq p\leq r\)), the
induced differential on \(C_\lambda\) is
\begin{equation}\label{eq:twistedscalarKoszul}
 D_{C,\lambda}=(r+\lambda-p)\,\theta\wedge
 \qquad(0\leq p\leq r).
\end{equation}

For \textup{(a)}, the condition \(\lambda\notin\{-1,\ldots,-r\}\)
ensures that \(r+\lambda-m\neq0\) for every \(0\leq m\leq r-1\).
Rescaling exterior degree \(p\) (\(0\leq p\leq r\)) by the nonzero
scalar \(c_p=\prod_{m=0}^{p-1}(r+\lambda-m)^{-1}\) (with \(c_0=1\))
conjugates \(D_{C,\lambda}\) into \(\theta\wedge\), since
\(c_{p+1}(r+\lambda-p)=c_p\) for \(0\leq p\leq r-1\) and both
differentials vanish in top exterior degree \(r\). Applying the exterior
duality
\(\eta_{i_1}\cdots\eta_{i_p}\mapsto
\partial_{u_{i_1}}\cdots\partial_{u_{i_p}}(u_2\cdots u_n)\) from the
proof of \cref{thm:scalarconcentration} gives
\(C_\lambda\simeq K\otimes_\C\C\nu\otimes_\C\kk{-1}{0}\) and proves
\eqref{eq:twistedscalarall}.

For \textup{(b)}, \eqref{eq:twistedscalarKoszul} becomes
\(D_{C,-1}=(r-1-p)\,\theta\wedge\), which vanishes on exterior degree
\(p=r-1\), so \(C_{-1}\) is the direct sum of its part in exterior
degrees \(0\leq p\leq r-1\) and its part in the top exterior degree
\(p=r\). Rescaling exterior degree \(p\leq r-1\) by
\((r-1-p)!/(r-1)!\) conjugates \(D_{C,-1}\) into \(\theta\wedge\) on the
first summand. Under the exterior duality above, exterior degree \(p\)
corresponds to Koszul degree \(-(r-p)\), so the top exterior degree
corresponds to \(K^0=R\). It follows that
\(C_{-1}\simeq K'\otimes_\C\C\nu\otimes_\C\kk{-1}{0}\), where \(K'\) is
the complex \(K\) with \(\delta_1\) replaced by zero, and taking
cohomology gives the isomorphisms in \textup{(b)}. When
\(f,X_2(f),\ldots,X_n(f)\) is an \(S\)-regular sequence, \(K\) is exact
in negative degrees, so \(H^{-j}(K)=0\) for \(j\geq2\) and
\(\im\delta_2=\ker\delta_1\). This gives
\(K^{-1}/\im\delta_2\simeq\im\delta_1=(g_2,\ldots,g_n)R\), which is
nonzero because \(g_2\) is a non-zero-divisor in the nonzero ring
\(R=S/(f)\).

Finally, if \(G\subset\mathrm{GL}(V)\) fixes \(f\) and each \(X_i\),
then \(\gamma_\lambda\) is \(G\)-invariant and all maps commute with
\(G\).
\end{proof}

\begin{remark}
The other resonant values \(\lambda=-k\) with \(1<k<n/d\) behave in
the same way. Then \(D_{C,-k}=(r-k-p)\,\theta\wedge\) vanishes on
exterior degree \(p=r-k\), and a similar rescaling identifies
\(C_{-k}\) with \(K\otimes_\C\C\nu\otimes_\C\kk{-1}{0}\), where now
\(\delta_k\) is replaced by zero. Hence
\(H^{-(k-1)}\BB(E;L_{-k})\simeq(\ker\delta_{k-1})\otimes_\C\C\nu\) and
\(H^{-k}\BB(E;L_{-k})\simeq(K^{-k}/\im\delta_{k+1})\otimes_\C\C\nu\),
while the other cohomology groups are \(H^{-j}(K)\otimes_\C\C\nu\). If
\(f,X_2(f),\ldots,X_n(f)\) is an \(S\)-regular sequence, then
\(H^0\BB(E;L_{-k})\simeq\bigl(R/(g_2,\ldots,g_n)\bigr)\nu\), and both
\(H^{-(k-1)}\BB(E;L_{-k})\) and \(H^{-k}\BB(E;L_{-k})\) are isomorphic
to \((\im\delta_k)\otimes_\C\C\nu\). This space is nonzero, since
\(\delta_k(u_2\cdots u_{k+1})\) has coefficient \(g_2\) on
\(u_3\cdots u_{k+1}\).
\end{remark}

\section{Curved hypersurfaces and graded
\texorpdfstring{$Q$}{Q}-resolutions}\label{sec:nonfreeapplications}
We now impose higher-order tangency conditions along nonlinear
hypersurfaces and compute an example consisting of a line and a tangent
curve. We then turn to the non-free module of vector fields tangent to
the quadratic cone in \(\C^3\), using a \(Q\)-resolution with one even
fiber coordinate of degree two. Polynomial sections of its canonical
line bundle have positive-degree cohomology, whereas the exterior
complex of the module is acyclic. We remove these extra classes by
using coefficients supported at the zero section of the even coordinate.
Finally, we extend this construction to finite split polynomial
\(Q\)-manifolds, prove that the supported complex is unchanged up to
quasi-isomorphism under products with split contractible pairs, and
identify its degree-zero cohomology. The remaining questions about
resolution independence are stated in \cref{prob:resolutions}.

\subsection{Vector fields tangent to curved hypersurfaces}\label{subsec:hypersurfaces}
Logarithmic vector fields have analogues for curved hypersurfaces. Let
\(f_1,\ldots,f_s\in S\) be reduced and pairwise coprime polynomials,
and let \(m_1,\ldots,m_s\geq1\). The module of vector fields tangent to
the hypersurfaces \(f_i=0\) to the orders \(m_i\),
\[
 E_{\boldsymbol f,\mm}
 =\left\{X\in\Der S:Xf_i\in f_i^{m_i}S\text{ for all }1\leq i\leq s\right\},
\]
is bracket-closed by the same computation as for multiarrangements.
At a smooth point of \(f_i=0\) lying on none of the other
hypersurfaces, choose local coordinates \((f_i,y_2,\ldots,y_n)\).
The module is then generated by
\(f_i^{m_i}\partial_{f_i},\partial_{y_2},\ldots,\partial_{y_n}\). At the
height-one
prime of an irreducible factor of \(f_i\), some partial derivative
\(\partial_jf_i\) is a unit because \(f_i\) is reduced, and the other
\(f_k\) are units because the \(f_k\) are pairwise coprime. The proof of
the Saito--Ziegler criterion (\cref{prop:determinant}) therefore applies
verbatim: elements \(X_1,\ldots,X_n\in E_{\boldsymbol f,\mm}\) form an
\(S\)-basis if and only if
\(\det(X_1,\ldots,X_n)=c\prod_{i=1}^s f_i^{m_i}\) with \(c\in\C^\times\).
As in \cref{subsec:canonicaltwist}, the Lie derivative then multiplies
the corresponding volume form by \(Q(P_{\mm})/P_{\mm}\), where
\(P_{\mm}=\prod_{i=1}^s f_i^{m_i}\).

The modification sequence applies here as well. The next
proposition treats the line \(y=0\) and the curve \(y=x^d\), which meet
at the origin with intersection multiplicity \(d\). As in the proof of
\cref{thm:concentration}, we induct on the tangency order along the
line, starting from an algebroid that contains a weighted Euler field.

\begin{proposition}\label{prop:tangentcurves}
Let \(S=\C[x,y]\), \(g=y-x^d\) with \(d\geq2\), and for \(k\geq1\)
consider the module
\[
  \mathcal E_k=\{X\in\Der S:Xy\in y^kS,\ Xg\in gS\}.
\]
Then \(\mathcal E_k\) is free over \(S\) with basis
\[
 e_k=y^{k-1}(x\partial_x+dy\partial_y),\qquad v=g\partial_x,
\]
and its canonical complex satisfies
\(H^{-2}\BB(\mathcal E_k)=H^{-1}\BB(\mathcal E_k)=0\). For \(k=1\), the
complex \(\BB(\mathcal E_1)\) is acyclic. For \(k\geq2\), the
\((k-1)(d-1)\) classes
\[
 [x^ay^b\,\dd x\wedge\dd y],\qquad
 0\leq a\leq d-2,\quad 0\leq b\leq k-2,
\]
form a basis of \(H^0\BB(\mathcal E_k)\).
\end{proposition}

\begin{proof}
The fields \(e_k\) and \(v\) lie in \(\mathcal E_k\), since
\(e_k(g)=dy^{k-1}g\) and \(v(y)=0\). Their determinant is \(-dy^kg\), so
they form a basis by the determinant criterion above. They satisfy
\([e_k,v]=(d-1)y^{k-1}v\).

Give \(x\) weight \(1\) and \(y\) weight \(d\), so that \(g\) is
weighted homogeneous of weight \(d\). For \(k=1\), the field
\(e_1=x\partial_x+dy\partial_y\) is the weighted Euler vector field, of
weight \(0\), while \(v\) has weight \(d-1>0\) and
\(\nu=\dd x\wedge\dd y\) has weight \(d+1\). Every chain of
\(\BB(\mathcal E_1)\) therefore has positive weight, and the Cartan
homotopy of \(e_1\) contracts the complex.

For \(k\geq2\), the inclusion \(\mathcal E_k\subset\mathcal E_{k-1}\)
has matrix \(\operatorname{diag}(y,1)\) in the bases \((e_k,v)\) and
\((e_{k-1},v)\). It is therefore the elementary modification along the
line \(H=\{y=0\}\) for the subbundle \(F\) spanned by the restriction of
\(v\), whose anchor image on \(H=\operatorname{Spec}\C[x]\) is
\(\C[x]\,x^d\partial_x\). Let \(i:F[1]\hookrightarrow\mathcal E_{k-1}[1]\)
be the center, and let \(\eta\) be the odd coordinate on
\(\mathcal E_{k-1}[1]\) dual to \(e_{k-1}\). Then \(Qy=dy^{k-1}\eta\) and
\(Q\eta=0\) both vanish modulo \((y,\eta)^2\), so the conormal
Berezinian \(\RR_i\) carries the trivial \(Q_F\)-action. It has degree
\(-1\) and weight \(d(k-1)\). The modification sequence
\eqref{eq:Berexact} is therefore
\[
  0\longrightarrow\BB(\mathcal E_k)\longrightarrow\BB(\mathcal E_{k-1})
 \longrightarrow\BB(F)\otimes_\C\kk{-1}{d(k-1)}
 \longrightarrow0.
\]
On \(H\), the differential of \(\BB(F)\) is
\(p(x)\mapsto-(x^dp)'\,\dd x\), so \(H^{-1}\BB(F)=0\) and
\(H^0\BB(F)=(\C[x]/(x^{d-1}))\,\dd x\) has dimension \(d-1\) (compare
\cref{ex:rankone}). Induction on \(k\), using the long exact sequence,
shows that \(H^j\BB(\mathcal E_k)=0\) for \(j<0\) and
\(\dim H^0\BB(\mathcal E_k)=(k-1)(d-1)\).

In degree zero, \(e_k\) and \(v\) act on \(x^ay^b\nu\) by
\[
 \begin{aligned}
 \mathcal L_{e_k}(x^ay^b\nu)
  &=(a+db+dk+1)x^ay^{b+k-1}\nu,\\
 \mathcal L_v(x^ay^b\nu)
  &=\bigl(a x^{a-1}y^{b+1}-(a+d)x^{a+d-1}y^b\bigr)\nu.
 \end{aligned}
\]
The first relation kills every monomial divisible by \(y^{k-1}\). The
second rewrites \(x^{a+d-1}y^b\) as a multiple of \(x^{a-1}y^{b+1}\),
which lowers the exponent of \(x\) by \(d\) and raises the exponent of
\(y\) by one. Hence the \((k-1)(d-1)\) classes \([x^ay^b\nu]\) with
\(0\leq a\leq d-2\) and \(0\leq b\leq k-2\) span
\(H^0\BB(\mathcal E_k)\), and by the dimension count they form a basis.
\end{proof}

\subsection{A non-free module of vector fields and a degree-two
\texorpdfstring{$Q$}{Q}-manifold}\label{subsec:nonfreeexample}
A bracket-closed module \(D\subset\Der S\) that is not locally
free cannot be the module of sections of a vector bundle. It may still
be the image of the anchor of a Lie algebroid with a nonzero kernel.
To include the relations between generators, we resolve \(D\) by a
\(Q\)-manifold with fiber coordinates of degrees one and higher.

Such \(Q\)-manifolds are the split Lie \(\infty\)-algebroids. Over
\(V\), they have the form \(\mathcal X=F_1[1]\oplus\cdots\oplus F_r[r]\)
for vector bundles \(F_j\) on \(V\), with structure sheaf
\[
 \OO_{\mathcal X}=\operatorname{Sym}_{\OO_V}
       \left(\bigoplus_{j=1}^r F_j^*\right),
 \qquad |\xi|=j\quad\text{for }\xi\in F_j^*,
\]
where \(\operatorname{Sym}\) is graded commutative. The part of the
homological vector field \(Q\) that is linear in the fiber coordinates
is dual to a complex \(F_r\to\cdots\to F_1\), the action of \(Q\) on
functions on \(V\) defines the anchor \(F_1\to TV\), and the higher
Taylor coefficients of \(Q\) encode the brackets. We say that
\(\mathcal X\) \emph{resolves} a bracket-closed module
\(D\subset\Der S\) if the augmented complex of sections is a
resolution of \(D\) and the induced anchor and bracket are those of
\(D\). By a theorem of Laurent-Gengoux and Louis \cite{LGL}, every free
resolution of \(D\) of length \(r-1\) carries such a structure, with
fiber coordinates of degrees \(1,\ldots,r\) (for singular foliations,
see also \cite{LGLS}).

The vector fields tangent to the quadratic cone in \(\C^3\) have a free
resolution of length one, and we construct the corresponding
degree-two \(Q\)-manifold explicitly. Let \(S=\C[x,y,z]\),
\(f=x^2+y^2+z^2\), and \(D(f)=\{X\in\Der S:Xf\in fS\}\), and put
\[
 \begin{aligned}
 \eps&=x\partial_x+y\partial_y+z\partial_z,\\
 R_1&=y\partial_z-z\partial_y,\qquad
 R_2=z\partial_x-x\partial_z,\qquad
 R_3=x\partial_y-y\partial_x.
 \end{aligned}
\]

\begin{proposition}\label{prop:conemodel}
On \(V=\C^3\), let \(F_1=V\times\C^4\) have global basis
\(a_0,a_1,a_2,a_3\), and let \(F_2=V\times\C\) have generator \(b\). The
bundle maps \(\delta:F_2\to F_1\) and \(\rho:F_1\to TV\) given by
\[
 \delta(b)=xa_1+ya_2+za_3,\qquad
 \rho(a_0)=\eps,\qquad\rho(a_i)=R_i\quad(1\leq i\leq3)
\]
form a free resolution of \(D(f)\):
\begin{equation}\label{eq:coneresolution}
 0\longrightarrow S\xrightarrow{(0,x,y,z)^T}S^4
 \xrightarrow{(\eps,R_1,R_2,R_3)}D(f)\longrightarrow0.
\end{equation}
In particular, \(D(f)\) needs four generators at the origin and is not
locally free.

On the degree-two graded manifold \(\mathcal X=F_1[1]\oplus F_2[2]\),
let \(\tau,\xi_1,\xi_2,\xi_3\) be the odd coordinates of degree one dual
to \(a_0,a_1,a_2,a_3\), and let \(u\) be the even coordinate of degree
two dual to \(b\), so that
\(\OO_{\mathcal X}(V)=S[u]\otimes_\C\Lambda(\tau,\xi_1,\xi_2,\xi_3)\).
Then the vector field of degree one
\begin{equation}\label{eq:coneQ}
 \begin{split}
 Q={}&\tau\eps+\sum_{i=1}^3\xi_iR_i
 +(xu+\xi_2\xi_3)\partial_{\xi_1}
 +(yu+\xi_3\xi_1)\partial_{\xi_2}\\
 &+(zu+\xi_1\xi_2)\partial_{\xi_3}
 -\tau u\partial_u,\qquad Q\tau=0,
 \end{split}
\end{equation}
satisfies \(Q^2=0\) and makes \(\mathcal X\) a split Lie
\(2\)-algebroid resolving \(D(f)\): its linear vertical part is dual to
\(\delta\), its action on \(S\) is \(\rho\), and its quadratic part
induces the Lie bracket of \(D(f)\) on \(\operatorname{coker}\delta\).
\end{proposition}

\begin{proof}
If \(X\in D(f)\) satisfies \(Xf=hf\), then \(X-\tfrac12 h\eps\)
annihilates \(f\). Since \(\partial_xf,\partial_yf,\partial_zf=2x,2y,2z\)
is a regular sequence, the Koszul complex on \((x,y,z)\) shows that the
derivations annihilating \(f\) are generated by \(R_1,R_2,R_3\), with
the single syzygy \(xR_1+yR_2+zR_3=0\). Applying a relation
\(h_0\eps+\sum_i h_iR_i=0\) to \(f\) gives \(2h_0f=0\), so \(h_0=0\).
This proves the exactness of \eqref{eq:coneresolution}.

To check that \(Q^2=0\), note that on base coordinates the relations
\([\eps,R_i]=0\) and \([R_1,R_2]=-R_3\) (and their cyclic permutations)
cancel the quadratic terms of \(Q^2\), leaving
\(u(xR_1+yR_2+zR_3)=0\). On \(\xi_1\), we compute
\[
 Q(xu+\xi_2\xi_3)=(z\xi_2-y\xi_3+\tau x)u-\tau xu+(y\xi_3-z\xi_2)u=0,
\]
and in the same way \(Q^2\xi_2=Q^2\xi_3=Q^2\tau=Q^2u=0\). The linear
vertical part \(u(x\partial_{\xi_1}+y\partial_{\xi_2}+z\partial_{\xi_3})\)
is dual to \(\delta\), and the quadratic part defines the bracket
\([a_0,a_i]=0\), \([a_1,a_2]=-a_3\) (cyclically) on \(F_1\), which
descends to \(D(f)\) because \(\rho\) intertwines brackets.
\end{proof}

Since \(u\) is even of degree two and \(\tau,\xi_1,\xi_2,\xi_3\) are odd
of degree one, the coordinate volume form
\(\beta=D(x,y,z,u,\tau,\xi_1,\xi_2,\xi_3)\) of \(\KK_{\mathcal X}\)
satisfies
\[
 |\beta|=(0+2)-(1+1+1+1)=-2,
 \qquad \nabla_Q^{\KK_{\mathcal X}}\beta=(\operatorname{div}_\beta Q)\beta=2\tau\beta,
\]
because the divergence of \(\tau\eps+\sum_i\xi_iR_i\) on \(\C^3\) is
\(3\tau\), \(\partial_u(-\tau u)=-\tau\), and \(\partial_{\xi_i}(Q\xi_i)=0\).

We compare the canonical complex of \(\mathcal X\) with the exterior
chain complex of \(D(f)\). For an arbitrary bracket-closed
\(S\)-submodule \(D\subset\Der S\) on \(V=\C^n\), this is the complex
\begin{equation}\label{eq:exteriorchains}
 C_D^{-p}=\Lambda^p_SD\otimes_S\Omega^n(V)\qquad(p\geq0),
\end{equation}
with the differential \(\partial\) of \eqref{eq:boundary}. This is
well defined
without freeness: \(\mathcal L_{aX}\sigma=\mathcal L_X(a\sigma)\) and the
Leibniz rule for brackets make it \(S\)-balanced, and the Jacobi
identity and \([\mathcal L_X,\mathcal L_Y]=\mathcal L_{[X,Y]}\) give
\(\partial^2=0\). In degree zero,
\[
 H^0C_D=\Omega^n(V)\Big/\operatorname{span}_{\C}
 \{\mathcal L_X\sigma:X\in D,\ \sigma\in\Omega^n(V)\},
\]
and when \(D\) is free with Lie algebroid \(E\), the complex \(C_D\) is
\(\BB(E)\).

The complex \(C_{D(f)}\) lives in nonpositive degrees. Polynomial
sections of \(\KK_{\mathcal X}\), on the other hand, contain arbitrarily
high powers of the even coordinate \(u\) of degree two, and they can
have cohomology in positive degrees. This happens for the cone.

\begin{proposition}\label{prop:conecanonical}
For the degree-two \(Q\)-manifold \((\mathcal X,Q)\) of
\cref{prop:conemodel}, the cohomology of the canonical complex is
\[
 H^k\bigl(\Gamma(\mathcal X,\KK_{\mathcal X}),\mathcal L_Q\bigr)
 =\begin{cases}
   \C\cdot[u^2\beta],&k=2,\\
   \C\cdot[\tau u^2\beta],&k=3,\\
   0,&\text{otherwise}.
  \end{cases}
\]
By contrast, the complex \(C_{D(f)}\) of \eqref{eq:exteriorchains} is
acyclic.
\end{proposition}

\begin{proof}
In the volume form \(\beta\), the differential \(\mathcal L_Q\) on
\(\Gamma(\mathcal X,\KK_{\mathcal X})=S[u]\otimes\Lambda(\tau,\xi_1,\xi_2,\xi_3)\beta\)
acts on coefficients by \(h\mapsto Qh+2\tau h\). Extending
\(\partial_\tau\) by \(\partial_\tau\beta=0\), we get
\[
 \mathcal L_Q\partial_\tau+\partial_\tau\mathcal L_Q
   =T,\qquad T=\eps-u\partial_u+2.
\]
The operator \(T\) commutes with \(\mathcal L_Q\) and acts on a
coefficient monomial \(x^ay^bz^cu^k\) by \(a+b+c-k+2\), so
\(T^{-1}\partial_\tau\) contracts every nonzero eigenspace of \(T\), and
the cohomology is that of
\[
 \ker T=\bigl(\C[t_1,t_2,t_3]
       \otimes_\C\Lambda(\xi_1,\xi_2,\xi_3,\tau)\bigr)\kappa,
 \qquad \kappa=u^2\beta,\quad(t_1,t_2,t_3)=(ux,uy,uz).
\]
Since \(\mathcal L_Q\kappa=(-2\tau u^2+2\tau u^2)\beta=0\), the formula
\(\mathcal L_Q(a\kappa)=\delta(a)\kappa\) defines a derivation
\(\delta\), the restriction of \(Q\) to the coefficient algebra above.
For instance,
\[
 \delta t_1=u(z\xi_2-y\xi_3)=-\delta(\xi_2\xi_3).
\]
The invertible change of even generators \(v_1=t_1+\xi_2\xi_3\),
\(v_2=t_2+\xi_3\xi_1\), \(v_3=t_3+\xi_1\xi_2\) gives
\[
 \delta\xi_i=v_i,\qquad\delta v_i=0,\qquad\delta\tau=0.
\]
Thus \(\ker T\) is the Koszul complex of the polynomial generators
\(v_1,v_2,v_3\), tensored with \(\Lambda(\tau)\kappa\), and its
cohomology is \(\Lambda(\tau)\kappa\), with \(|\kappa|=2\) and
\(|\tau\kappa|=3\).

On \(C_{D(f)}\), the Cartan formula
\(\partial(\eps\wedge-)+(\eps\wedge-)\partial=\mathcal L_\eps\) follows
directly from \eqref{eq:boundary}. Because \(\eps,R_1,R_2,R_3\) have
weight \(0\) and \(\Omega^3(V)\) has weights \(\geq3\), the operator
\(\mathcal L_\eps\) has eigenvalues \(\geq3\) on the whole complex,
which is therefore acyclic.
\end{proof}

An algebraic way to remove such classes is to use coefficients supported
on the zero section \(u=0\). The quotient \(\C[u,u^{-1}]/\C[u]\) is
isomorphic, as a \(\C[u,\partial_u]\)-module, to the space
\(\C[\partial_u]\delta(u)\) of distributions supported at the origin, by
\(u^{-k-1}\mapsto\frac{(-1)^k}{k!}\delta^{(k)}(u)\) (\(k\geq0\)).
Accordingly, let \(N\) be a \(Q\)-module, such as
\(\Gamma(\mathcal X,\KK_{\mathcal X})\), on which an even coordinate
\(u\) of positive even degree acts injectively. Put
\(N[u^{-1}]=N\otimes_{\C[u]}\C[u,u^{-1}]\) and
\begin{equation}\label{eq:supportedBerezinian}
 N_u^{\mathrm{supp}}:=N[u^{-1}]/N.
\end{equation}
The operator \(\nabla_Q\) extends uniquely to \(N[u^{-1}]\) by the
quotient rule and descends to \(N_u^{\mathrm{supp}}\), which we grade
by the grading of \(N[u^{-1}]\), with \(|u^{-1}|=-|u|\). In other words,
\(N_u^{\mathrm{supp}}\) is the local cohomology module \(H^1_{(u)}(N)\),
computed by the \v{C}ech complex \(N\to N[u^{-1}]\) (see
\cite{HartshorneLC}), without the shift by the local-cohomology index.

Supported coefficients remove the extra classes of the cone. We also
compare polynomial and supported coefficients on two split
contractible pairs. The degree-zero supported cocycles will show that
taking products with these pairs preserves the supported complex up to
quasi-isomorphism.

\begin{proposition}\label{prop:supportedBerezinian}
\begin{enumerate}[label=\textup{(\alph*)}]
\item For the cone model \(\mathcal X\) of \cref{prop:conemodel} and
\(N=\Gamma(\mathcal X,\KK_{\mathcal X})\), the complex
\((N_u^{\mathrm{supp}},\mathcal L_Q)\) is acyclic.
\item Let \(m\geq1\), and consider the two contractible pairs
\begin{itemize}
\item \(\mathcal P_1\), with coordinate algebra
\(\C[u]\otimes_\C\Lambda(\xi)\), \(|\xi|=2m-1\), \(|u|=2m\), and
\(Q_1=u\partial_\xi\);
\item \(\mathcal P_2\), with coordinate algebra
\(\C[v]\otimes_\C\Lambda(\eta)\), \(|v|=2m\), \(|\eta|=2m+1\), and
\(Q_2=\eta\partial_v\).
\end{itemize}
Let \(\beta_1=D(u,\xi)\) and \(\beta_2=D(v,\eta)\) be their coordinate
volume forms, and \(N_j=\Gamma(\mathcal P_j,\KK_{\mathcal P_j})\). Then
the polynomial and supported cohomologies are
\[
 \begin{aligned}
 H^k(N_1,\mathcal L_{Q_1})&=
 \begin{cases}\C\cdot[\beta_1],&k=1,\\0,&k\neq1,\end{cases}
 &\qquad
 H^k\bigl((N_1)_u^{\mathrm{supp}},\mathcal L_{Q_1}\bigr)&=
 \begin{cases}\C\cdot[\xi u^{-1}\beta_1],&k=0,\\0,&k\neq0,\end{cases}\\
 H^k(N_2,\mathcal L_{Q_2})&=
 \begin{cases}\C\cdot[\beta_2],&k=-1,\\0,&k\neq-1,\end{cases}
 &\qquad
 H^k\bigl((N_2)_v^{\mathrm{supp}},\mathcal L_{Q_2}\bigr)&=
 \begin{cases}\C\cdot[\eta v^{-1}\beta_2],&k=0,\\0,&k\neq0.\end{cases}
 \end{aligned}
\]
Thus, for every complex \(C\) of vector spaces, the maps
\(c\mapsto c\otimes\xi u^{-1}\beta_1\) and
\(c\mapsto c\otimes\eta v^{-1}\beta_2\) are even quasi-isomorphisms of
degree zero from \(C\) to \(C\otimes_\C(N_1)_u^{\mathrm{supp}}\) and to
\(C\otimes_\C(N_2)_v^{\mathrm{supp}}\).
\end{enumerate}
\end{proposition}

\begin{proof}
For \textup{(a)}, the identity
\(\mathcal L_Q\partial_\tau+\partial_\tau\mathcal L_Q=T\) from the proof
of \cref{prop:conecanonical} extends to the localization and to the
quotient. On a coefficient monomial \(x^ay^bz^cu^{-k}\) with
\(a,b,c\geq0\) and \(k\geq1\), the eigenvalue of \(T\) is
\(a+b+c+k+2>0\), so \(T^{-1}\partial_\tau\) contracts the whole
supported complex.

For \textup{(b)}, on \(\mathcal P_1\) we have \(|\beta_1|=2m-(2m-1)=1\)
and \(\operatorname{div}_{\beta_1}Q_1=0\). On polynomial coefficients,
\(Q_1(\xi p(u))=up(u)\) and \(Q_1(p(u))=0\). Multiplication by \(u\) is
injective on \(\C[u]\) with cokernel \(\C\), so only \([\beta_1]\)
survives, in degree \(1\). On \(\C[u,u^{-1}]/\C[u]\), multiplication by
\(u\) is surjective with kernel \(\C u^{-1}\), which leaves only the
even class \([\xi u^{-1}\beta_1]\), of degree \((2m-1)-2m+1=0\).

On \(\mathcal P_2\), we have \(|\beta_2|=2m-(2m+1)=-1\) and
\(\operatorname{div}_{\beta_2}Q_2=0\). On polynomial coefficients,
\(Q_2(v^j)=j\eta v^{j-1}\) (\(j\geq0\)) and \(Q_2(\eta v^j)=0\), which is
onto \(\eta\C[v]\) with kernel \(\C\), so only \([\beta_2]\) survives,
in degree \(-1\). On \(\C[v,v^{-1}]/\C[v]\), the quotient rule gives
\(Q_2(v^{-j})=-j\eta v^{-j-1}\) (\(j\geq1\)), which is injective with
cokernel \(\C\eta v^{-1}\), so the only supported class is the even
class \([\eta v^{-1}\beta_2]\), of degree \((2m+1)-2m-1=0\). The last
assertion follows because tensoring over \(\C\) with an even cocycle of
degree zero that represents a basis of the cohomology preserves
quasi-isomorphisms.
\end{proof}

\subsection{Supported canonical complexes}
\label{subsec:supportedcanonical}
We now extend the supported construction to a finite split polynomial
\(Q\)-manifold over \(V=\C^n\), with all fiber coordinates of positive
degree. Write
\(\mathcal X=F_1[1]\oplus\cdots\oplus F_r[r]\), choose homogeneous even
fiber coordinates \(u_1,\ldots,u_k\), and put
\(N=\Gamma(\mathcal X,\KK_{\mathcal X})\) and \(I=(u_1,\ldots,u_k)\).
As for the cone, we replace polynomial dependence on the even fiber
coordinates by dependence through distributions supported on their
common zero set, the zero section. Algebraically, this is the top local
cohomology of \(N\) along \(I\). For \(k>0\), it has the ordered
\v{C}ech presentation
\[
 H_I^k(N)=
 N[(u_1\cdots u_k)^{-1}]
 \Big/
 \sum_{j=1}^k
 N[(u_1\cdots\widehat{u_j}\cdots u_k)^{-1}].
\]
We retain the internal grading of the localizations, with no shift by
\(k\), and set \(H^0_{(0)}(N)=N\) when \(k=0\). The Lie derivative
\(\mathcal L_Q\) extends to every localization and commutes with the
\v{C}ech maps, so it induces a differential on \(H_I^k(N)\).
The radical of \(I\) is the ideal of all positive-degree functions,
because the odd coordinates are nilpotent. Thus this local cohomology
module, with its induced differential, is intrinsic to the fixed graded
\(Q\)-manifold \(\mathcal X\): it does not depend on the chosen splitting
or on the homogeneous fiber coordinates.

Let us now verify the product assertion stated before
\cref{prop:supportedBerezinian}. For
\(\mathcal X\times\mathcal P_j\), where \(\mathcal P_j\) is one of the
pairs in \cref{prop:supportedBerezinian}\textup{(b)}, write \(w=u\)
for \(j=1\) and \(w=v\) for \(j=2\), and put
\(N_j=\Gamma(\mathcal P_j,\KK_{\mathcal P_j})\). The product rule for
Berezinians and the ordered \v{C}ech complexes give an isomorphism of
complexes
\[
 H^{k+1}_{I+(w)}(N\otimes_\C N_j)
 \simeq H_I^k(N)\otimes_\C H^1_{(w)}(N_j),
\]
with the graded tensor-product differential. Indeed, the \v{C}ech
complex for \((u_1,\ldots,u_k,w)\) is the tensor product of the two
\v{C}ech complexes, and its top cohomology is the displayed tensor
product. By \cref{prop:supportedBerezinian}\textup{(b)}, tensoring
with the degree-zero supported cocycle of \(\mathcal P_j\) is a
quasi-isomorphism.

We next identify the last two terms of the supported complex. This
will give its degree-zero cohomology directly from the anchor image.

\begin{proposition}\label{prop:supporteddegreezero}
Let \(\mathcal X=F_1[1]\oplus\cdots\oplus F_r[r]\) be a finite split
polynomial \(Q\)-manifold over \(V=\C^n\), with all fiber coordinates
of positive degree. Let \(\rho:F_1\to TV\) be its anchor, and put
\(D=\rho(\Gamma(V,F_1))\subset\Der S\). Let \(I=(u_1,\ldots,u_k)\) be
generated by the even fiber coordinates, and put
\[
 \mathcal C_{\mathcal X}
 =H_I^k\bigl(\Gamma(\mathcal X,\KK_{\mathcal X})\bigr),
\]
with differential \(\mathcal L_Q\) and the grading of
\eqref{eq:supportedBerezinian}, without a shift by \(k\); for \(k=0\),
put \(\mathcal C_{\mathcal X}=\Gamma(\mathcal X,\KK_{\mathcal X})\).
Then there are canonical isomorphisms
\[
 \mathcal C_{\mathcal X}^j=0\quad(j>0),\qquad
 \mathcal C_{\mathcal X}^0\simeq\Omega^n(V),\qquad
 \mathcal C_{\mathcal X}^{-1}
 \simeq\Gamma(V,F_1)\otimes_S\Omega^n(V),
\]
under which the differential in degree \(-1\) is
\(X\otimes\sigma\mapsto\mathcal L_{\rho(X)}\sigma\). In particular,
there is a canonical isomorphism of vector spaces
\begin{equation}\label{eq:supporteddegreezero}
 H^0(\mathcal C_{\mathcal X},\mathcal L_Q)
 \simeq
 \Omega^n(V)\Big/
 \operatorname{span}_{\C}
 \{\mathcal L_X\sigma:X\in D,\ \sigma\in\Omega^n(V)\}
 =H^0C_D.
\end{equation}
\end{proposition}

\begin{proof}
We first describe the terms of degrees \(0\) and \(-1\) by Laurent
monomials and identify them canonically by a fiber residue, and then
compute the differential between them.
Choose homogeneous even fiber coordinates \(u_a\) of positive even
degrees \(d_a\), odd fiber coordinates \(\xi_b\) (\(1\leq b\leq q\)) of
positive odd degrees \(c_b\), and the coordinate volume form
\(\beta=D(z,u,\xi)\). In the ordered \v{C}ech presentation of top local
cohomology, an \(S\)-basis of \(\mathcal C_{\mathcal X}\) is given by
the Laurent--exterior monomials
\[
 u_1^{-r_1-1}\cdots u_k^{-r_k-1}\xi_J\beta,
 \qquad r_a\geq0,
\]
of degrees \(-\sum_a d_ar_a-\sum_{b\notin J}c_b\leq0\). Degree zero is
generated over \(S\) by
\[
 \Theta=
 \frac{\xi_1\cdots\xi_q}{u_1\cdots u_k}\beta,
\]
and degree \(-1\) by the monomials obtained from \(\Theta\) by omitting
one \(\xi_i\) of degree one (empty products are equal to one).

The fiber residue \(\operatorname{Res}_{\mathrm{fib}}:\mathcal
C_{\mathcal X}^0\to\Omega^n(V)\) sends \(g\Theta\) to \(g\nu\). By the
change-of-variables rule for residues and the Berezinian transformation
of \(\beta\), it does not depend on the coordinates. Here the fractions
follow the ordered \v{C}ech convention (see
\cite[Lem.~7.2(b)]{LipmanResidues}): permuting the even coordinates
contributes the permutation sign in top local cohomology, which cancels
the corresponding determinant sign in \(\beta\). For \(c_i=1\), put
\[
 s_i=(-1)^{i-1}
 \frac{\xi_1\cdots\widehat{\xi_i}\cdots\xi_q}
      {u_1\cdots u_k}\beta,
 \qquad\text{so that}\qquad
 \operatorname{Res}_{\mathrm{fib}}(\xi_js_i)
 =\delta_{ij}\nu.
\]
The resulting pairing between functions of degree one and
\(\mathcal C_{\mathcal X}^{-1}\) identifies the latter canonically with
\(\Gamma(V,F_1)\otimes_S\Omega^n(V)\). The generator \(\Theta\) is even
and every \(s_i\) is odd, in agreement with their degrees.

Since \(Q\) has degree one, we can write
\[
 Q=\sum_{\substack{i:c_i=1\\a}}
       \xi_i\rho_i^a\partial_{z_a}+Q_{\mathrm{vert}}.
\]
By \eqref{eq:BerD}, the vertical part contributes to
\(\mathcal L_Q(h\beta)\) only total derivatives
\(\partial_{u_a}((Qu_a)h)\) and \(\partial_{\xi_b}((Q\xi_b)h)\), with
\(Q\xi_b\) even in the latter, and the fiber residue annihilates them.
For \(g\in S\), we therefore obtain
\[
 \operatorname{Res}_{\mathrm{fib}}
       \bigl(\mathcal L_Q(gs_i)\bigr)
 =\sum_a\partial_{z_a}(\rho_i^ag)\,\nu
 =\mathcal L_{\rho(e_i)}(g\nu),
\]
where \(e_i\) is dual to \(\xi_i\). This is the formula for the last
differential. Since there is nothing in degree one and the image of the
anchor is \(D\), the cokernel of this differential is \(H^0C_D\).
\end{proof}

\begin{remark}
The constructions of this section connect with two areas beyond
hyperplane arrangements (for Poisson homology, see
\cref{subsec:poisson}).
\begin{enumerate}[label=\textup{(\arabic*)}]
\item \emph{\(b^k\)-geometry.} The algebroids \(E_{\boldsymbol f,\mm}\)
of \cref{subsec:hypersurfaces} are algebraic analogues of Scott's
\(b^m\)-tangent bundles. In \(b\)- and \(b^k\)-geometry (see
\cite{GMP,Scott}), the Mazzeo--Melrose theorem and its \(b^k\) version
decompose cohomology into ordinary cohomology and contributions along
the hypersurface. Our modification sequence gives an algebraic
comparison of the same kind for canonical complexes, along
smooth and singular hypersurfaces alike. When the center is smooth,
adjunction identifies the quotient through the conormal Berezinian
\(\RR_i\), whose \(Q\)-action records the shift of logarithmic residues
in the arrangement case.

\item \emph{Logarithmic \(\mathscr D\)-modules.} For a free divisor, the
enveloping algebra of its logarithmic Lie--Rinehart algebra is
\(V_0(\mathscr D_V)\), the degree-zero part of the Malgrange--Kashiwara
\(V\)-filtration (see \cite{CalderonMoreno}). The \(Q\)-line bundles
\(L_\lambda\) encode integrable logarithmic connections on the base,
whose Chevalley--Eilenberg complexes are the twisted logarithmic de
Rham complexes. Tensoring with the canonical representation and
shifting by \(-n\) gives \(\BB(E;L_\lambda)\), as in
\cref{subsec:canonicalcomplex} (for related logarithmic Spencer and
\(\mathscr D\)-module constructions, see \cite{CalderonMoreno,Bath}).
The non-resonance conditions in
\cref{thm:concentration,thm:groupoperators} and the resonant values in
\cref{prop:twistedscalar}\textup{(b)} and the remark after it suggest
a relation with the
Bernstein--Sato conditions of logarithmic \(\mathscr D\)-module theory
(see \cite{Bath}), which remains to be determined.
\end{enumerate}
\end{remark}

\section{Further results and open problems}\label{sec:outlook}

We conclude with further applications and open problems. We first
discuss operator quotients for reflection groups and deformations of
canonical cohomology. We then prove a splitting of the localization
map for free multiarrangements and apply elementary modifications to
Poisson homology on a log-symplectic manifold. Finally, we return to
resolution independence in negative degrees and to tangency conditions
along subspaces of higher codimension.

\subsection{Operator quotients and deformations} \label{subsec:operatorproblems}
For the monomial groups \(G(m,p,n)\), the proof of
\cref{thm:groupoperators} identifies the quotient of \(S\) by the
images of deformed hit operators with the degree-zero cohomology of a
canonical complex, by an explicit diagonal intertwiner. The algebroids
\(f_1D(\A_W)\) of \cref{cor:Hessianconstruction}, and the further free
realizations of exceptional groups constructed in the joint paper with
Dotsenko \cite{DV}, raise the same question for other reflection groups.

\begin{problem}\label{prob:reflectiongroups}
Let \(W\) be a finite complex reflection group, and let \(E\) be a
free Lie algebroid realizing \(\Coinv_W\), as in
\cref{cor:Hessianconstruction} or in the joint paper \cite{DV}. Given homogeneous
polynomial differential operators \(P_i\) with \(W\)-invariant span,
determine when the quotient \(S/\sum_iP_iS\) is identified with
\(q^{-n}\det(V)\otimes H^0\BB(E)\simeq\Coinv_W\) by an explicit
intertwiner, as in \cref{thm:groupoperators}.
\end{problem}

Besides resonant twists (\cref{prop:twistedscalar}), deformations of
the algebroid itself can make cohomology jump. For an algebraic family
of homogeneous Lie algebroid structures \(E_t\) on a fixed graded vector
bundle over \(V\), each weight space of \(\BB(E_t)\) is a
finite-dimensional complex whose differentials depend algebraically on
\(t\). For each fixed cohomological degree \(j\), weight \(w\), and integer
\(a\), the locus
\(\{t:\dim_\C H^j\BB(E_t)_w\geq a\}\) is therefore Zariski closed. Such
jumps occur even when the anchor determinant and the rank stratification
of the anchor stay the same. On \(V=\C^2\), the family with basis
\[
 e_1=y\partial_x,\qquad e_2=tx\partial_x+y\partial_y
 \qquad(t\in\C^\times)
\]
has \([e_1,e_2]=(t-1)e_1\), anchor determinant \(y^2\), and anchor ranks
\(2,1,0\) on \(y\ne0\), \(y=0\ne x\), and \((0,0)\), for every \(t\). Yet
\[
 H^0\BB(E_t)=
 \begin{cases}
  \C\cdot[x^a\,\dd x\wedge\dd y],&t=-1/(a+1),\quad a\in\Z_{\geq0},\\
  0,&\text{otherwise},
 \end{cases}
\]
since \(\im\mathcal L_{e_1}=yS\,\dd x\wedge\dd y\) and \(\mathcal L_{e_2}\)
acts modulo \(y\) on \(x^a\,\dd x\wedge\dd y\) by \(t(a+1)+1\).

Another mechanism appears in \cref{prop:twistedscalar}\textup{(b)} and the
remark after it: if \(f,X_2(f),\ldots,X_n(f)\) is a regular sequence
and \(d=\deg f<n\), the cohomology of \(\BB(E;L_\lambda)\) jumps at
the resonant values \(\lambda=-k\) with \(1\leq k<n/d\).

A natural test family comes from the Solomon--Terao comparison of
\cref{subsec:solomonterao}. Let \(\A_3\) be the reflection arrangement
of type \(A_3\), given in suitable linear coordinates on \(\C^3\) by
\(xyz(x-y)(x-z)(y-z)=0\). It is free with exponents \(1,2,3\). For
\([f]\in\mathbf P(S_2)\), put \(E_f=fD(\A_3)\). On the open subset
\(\mathbf P(U_2(\A_3))\), the complex \(\BB(E_f)\) is concentrated in
degree zero with Hilbert series \(q^3[2]_q[3]_q[4]_q\).

\begin{problem}\label{prob:jumploci}
Compute the weight-graded cohomology \(H^\bullet\BB(E_f)\) on the
closed subset \(\mathbf P(S_2)\setminus\mathbf P(U_2(\A_3))\), and
determine whether the strata of constant Hilbert series are governed by
the ranks of the restricted quadrics \(f|_X\) along the intersection
flats \(X\) of \(\A_3\).
\end{problem}

\subsection{Localization and integration}\label{subsec:localization}
Besides its canonical complex, the \(Q\)-manifold \(E_{\mm}[1]\) has
its complex of functions \(\bigl(\OO(E_{\mm}[1]),Q_{E_{\mm}}\bigr)\),
which is the logarithmic de Rham complex
\(\bigl(\Omega^\bullet(\A,\mm),\dd\bigr)\). We compare its cohomology
with that of the complement \(M(\A)=V\setminus\bigcup_{H\in\A}H\), and
then discuss the integration of \(E_{\mm}\) to a Lie groupoid.

Brieskorn \cite[Lem.~5]{Brieskorn} proved that the \(\C\)-subalgebra
\(A_{\mathrm{Br}}\subset\Omega^\bullet(M(\A))\) generated by the
closed forms \(\dd\alpha_H/\alpha_H\) maps isomorphically onto
\(H^\bullet(M(\A),\C)\). To describe it combinatorially, let
\(\Lambda(e_H:H\in\A)\) be the exterior algebra with each \(e_H\)
in degree one. A \emph{circuit} is a subset
\(\{H_1,\ldots,H_s\}\subset\A\) for which
\(\alpha_{H_1},\ldots,\alpha_{H_s}\) are minimally linearly dependent.
The \emph{Orlik--Solomon algebra} is
\(\operatorname{OS}(\A)=\Lambda(e_H:H\in\A)/I_{\mathrm{OS}}\),
where \(I_{\mathrm{OS}}\) is generated by
\[
 \sum_{j=1}^s(-1)^{j-1}
 e_{H_1}\wedge\cdots\wedge\widehat{e_{H_j}}
                    \wedge\cdots\wedge e_{H_s}
 \qquad
 (\{H_1,\ldots,H_s\}\text{ a circuit}).
\]
Orlik and Solomon \cite{OrlikSolomonTopology} proved that
\(e_H\mapsto\dd\alpha_H/\alpha_H\) induces an isomorphism
\(\operatorname{OS}(\A)\simeq A_{\mathrm{Br}}\).

\begin{proposition}\label{prop:localizationsplit}
For every free multiarrangement \((\A,\mm)\), the restriction map to the
arrangement complement,
\[
 \ell_{\mm}:H^\bullet\bigl(\Omega^\bullet(\A,\mm),\dd\bigr)
       \longrightarrow H^\bullet\bigl(M(\A),\C\bigr),
\]
is a split surjection of graded algebras. A canonical algebra section is
induced by the inclusion of Brieskorn's algebra \(A_{\mathrm{Br}}\).
\end{proposition}

\begin{proof}
Because \(m_H\geq1\) for every \(H\in\A\), each closed logarithmic
\(1\)-form \(\dd\alpha_H/\alpha_H\) lies in \(\Omega^1(\A,\mm)\), so
\(A_{\mathrm{Br}}\) is contained in \(\Omega^\bullet(\A,\mm)\). By
Brieskorn's theorem, the composite
\(A_{\mathrm{Br}}\hookrightarrow\Omega^\bullet(\A,\mm)\to H^\bullet(M(\A),\C)\)
is an isomorphism of graded algebras, and its inverse provides the
splitting.
\end{proof}

Writing \(K_{\mm}=\ker\ell_{\mm}\), we obtain a canonical decomposition
of graded vector spaces
\(H^\bullet(\Omega^\bullet(\A,\mm),\dd)=\operatorname{OS}(\A)\oplus K_{\mm}\),
where \(K_{\mm}\) is a graded ideal and an \(\operatorname{OS}(\A)\)-module.
For reduced free arrangements (\(\mm=\bI\)), the logarithmic comparison
theorem states that \(K_{\bI}=0\) (see \cite{WY,Bath}). For higher
multiplicities, however, \(K_{\mm}\) is nonzero already in rank one:
\cref{ex:rankone} gives \(K_{(c)}=\bigoplus_{j=2}^c\C[\dd z/z^j]\).

\begin{problem}\label{prob:localization}
Determine the ideal \(K_{\mm}\) as a weight-graded
\(\operatorname{OS}(\A)\)-module, together with its cup product
\(K_{\mm}\otimes K_{\mm}\to K_{\mm}\), starting with the three-line
multiarrangement \(x^{m_1}y^{m_2}(x-y)^{m_3}=0\) in \(\C^2\).
\end{problem}

We can also compare the canonical cohomology with the topology of a
groupoid integrating \(E=E_{\mm}\). Its anchor is injective on
sections and an isomorphism over \(M(\A)\). By the integrability
theorems of Debord \cite{Debord} and Laurent-Gengoux, Sti\'enon,
and Xu \cite{LGStX}, the associated holomorphic Lie algebroid has an
integration \(\mathcal G\rightrightarrows V\) with connected and
simply connected source fibers, although \(\mathcal G\) may be
non-Hausdorff.
Over \(M(\A)\), it is the fundamental groupoid, so its isotropy groups
\(\mathcal G_x^x\simeq\pi_1(M(\A),x)\) there do not depend on
\(\mm\). To detect the multiplicities, we must therefore study the
groupoid over the hyperplanes.

The canonical representation \(M_E=\det E\otimes\omega_V\)
integrates to a representation of \(\mathcal G\). Let
\(H^\bullet_{\mathrm{hol}}(\mathcal G;M_E)\) denote the hypercohomology
of the sheaf of holomorphic sections of this representation on the nerve
of \(\mathcal G\), whose \(r\)-th space consists of composable
\(r\)-tuples of arrows. Let \(H^\bullet_{\mathrm{hol}}(E;M_E)\) denote
the hypercohomology of the holomorphic Chevalley--Eilenberg complex
\((\Lambda^\bullet E^*\otimes M_E,\dd_E)\). The holomorphic van Est
map \cite{Lackman} and the inclusion of polynomial into holomorphic
cochains give
\begin{equation}\label{eq:vanEst}
 H^r_{\mathrm{hol}}(\mathcal G;M_E)
 \longrightarrow H^r_{\mathrm{hol}}(E;M_E)
 \longleftarrow H^{r-n}\BB(E).
\end{equation}
We ask when these maps identify groupoid cohomology with the polynomial
canonical cohomology studied here.

\begin{problem}\label{prob:integration}
Determine the isotropy groups of \(\mathcal G\) over the strata of
intersections of hyperplanes, and their monodromy actions on \(M_E\),
as functions of \(\mm\), and characterize when the maps in
\eqref{eq:vanEst} are isomorphisms.
\end{problem}

\subsection{Poisson homology and log-symplectic structures}
\label{subsec:poisson}
We now apply the modification theorem outside arrangements, to the
cotangent Lie algebroid of a Poisson structure. We first recall,
following Evens, Lu, and Weinstein \cite{ELW}, its
representation on top forms and its relation to Poisson homology, and
then identify the elementary modification in the log-symplectic case.

Let \((V,\pi)\) be a smooth algebraic Poisson variety over \(\C\), or a
holomorphic Poisson manifold, of dimension \(n\). Put \(X=T^*[1]V\),
with projection \(p:X\to V\). Its functions are multivector fields,
and \(Q_X=[\pi,-]\) is the Lichnerowicz--Poisson differential. The
cotangent algebroid has anchor determined by
\(\beta(\pi^\sharp\alpha)=\pi(\alpha,\beta)\) and bracket
\[
 [\alpha,\beta]_\pi
 =\mathcal L_{\pi^\sharp\alpha}\beta
  -\mathcal L_{\pi^\sharp\beta}\alpha-\dd\pi(\alpha,\beta).
\]
It acts on the even line bundle \(\mathcal P=p^*\omega_V\), with
generator in degree zero, by
\[
 \nabla_\alpha^{\mathcal P}\nu
 =\tfrac12\bigl([\alpha,\nu]_\pi+
                 \mathcal L_{\pi^\sharp\alpha}\nu\bigr),
\]
where the bracket acts on \(\det(T^*V)\) by the Leibniz rule. Evens,
Lu, and Weinstein \cite[Prop.~4.3 and Thm.~4.4]{ELW} constructed this
representation, whose tensor square is the canonical representation
of \(T^*V\). Thus
\[
 \KK_X\simeq\mathcal P^{\otimes2}\otimes_\C\kk{-n}{0}.
\]
Put \(\mathcal P^{\mathrm{hom}}=\mathcal P\otimes_\C\kk{-n}{0}\).
Its complex of sections is Brylinski's Poisson homology complex
\((\Omega^\bullet(V),\partial_\pi)\), where
\(\partial_\pi=\iota_\pi\dd-\dd\iota_\pi\) and \(\Omega^p(V)\)
has degree \(-p\) \cite{Brylinski}. With
\(\iota_{X_1\wedge\cdots\wedge X_k}
=\iota_{X_k}\cdots\iota_{X_1}\), the chain isomorphism of
Evens, Lu, and Weinstein \cite[Thm.~4.5]{ELW} is
\[
 \Lambda^kTV\otimes\omega_V\longrightarrow\Omega^{n-k}(V),
 \qquad U\otimes\nu\longmapsto
       (-1)^{\binom{k+1}{2}}\iota_U\nu.
\]

Assume now that \(n=2d\) with \(d\geq1\). We say that \(\pi\) is
\emph{log-symplectic} along a smooth hypersurface \(H\) if
\(\pi^{\wedge d}\) has zero divisor \(H\) with multiplicity one
\cite{GMP,GL}. Write \(A=D(H)\) for the Lie algebroid of vector
fields tangent to \(H\), with anchor \(\rho_A\).

\begin{proposition}\label{prop:poissonmodification}
For a log-symplectic structure \(\pi\) as above, the anchor
\(\pi^\sharp:T^*V\to TV\) factors through a morphism
\(j:T^*V\to A\) of Lie algebroids. Put \(Y=A[1]\) and \(J=j[1]\).
Then \(J:X\to Y\) is an elementary modification with center
\(i:Z=F[1]\hookrightarrow Y\), where
\[
 F=\im(j|_H)
   =(\rho_A|_H)^{-1}\bigl(\im(\pi^\sharp|_H)\bigr)
   \subset A|_H.
\]
Here \(\im(\pi^\sharp|_H)\subset TH\) is the rank-\((n-2)\)
distribution tangent to the symplectic leaves of \(H\).
There are isomorphisms of graded \(Q\)-line bundles
\[
 J^*\KK_Y\simeq\mathcal P\otimes_\C\kk{-n}{0},
 \qquad \KK_{X/Y}\simeq\mathcal P,
\]
and a short exact sequence of \(Q_Y\)-modules
\begin{equation}\label{eq:poissonmodification}
 0\longrightarrow J_*\mathcal P^{\mathrm{hom}}
 \longrightarrow\OO_Y\otimes_\C\kk{-n}{0}
 \longrightarrow i_*\OO_Z\otimes_\C\kk{-n}{0}
 \longrightarrow0.
\end{equation}
The first term is the sheaf complex of Poisson homology. The middle
term is the logarithmic de Rham complex, with
\(\Omega_V^k(\log H)\) in degree \(k-n\).
\end{proposition}

\begin{proof}
We first identify the modification. Hamiltonian vector fields preserve
\(\pi^{\wedge d}\), so they are tangent to its zero divisor \(H\).
Since exact coordinate one-forms locally generate \(\Omega_V^1\),
the anchor factors through \(A\). The anchor identity for the
cotangent algebroid and the injectivity of \(A\to TV\) on sections
show that \(j\) preserves brackets. Locally along \(H=\{t=0\}\),
the determinant of \(\pi^\sharp:T^*V\to TV\) is a unit times
\(t^2\), whereas that of \(A\to TV\) is a unit times \(t\).
Thus \(\det j\) is a unit times \(t\), and
\cref{cor:modification} applies. In particular, \(F\) has rank
\(n-1\). The transverse vanishing of \(\pi^{\wedge d}\) implies
that \(\pi|_H\) has rank \(n-2\): a smaller rank would make
\(\pi^{\wedge(d-1)}\), and hence every first derivative of
\(\pi^{\wedge d}\), vanish at that point. Since
\(\rho_A|_H:A|_H\to TH\) is surjective with a one-dimensional
kernel, this also proves the displayed description of \(F\).

To compare the canonical line bundles, lift
\(\pi^{\wedge d}/d!\) from \(\det TV\) to \(\det A\).
The lift vanishes nowhere, because the determinant anchor
\(\det A\to\det TV\) has the same zero divisor \(H\).
Let \(\mu\in\Gamma(V,\det A^*)\) be its dual. Locally write
\(\mu=\nu/t\), where \(\nu\) is an ordinary volume form and
\(t\) is a reduced equation of \(H\). In the generator
\(\mu^{-1}\otimes\nu\) of \(\det A\otimes\omega_V\), the
canonical \(A\)-connection has coefficient
\[
 a\longmapsto
 \operatorname{div}_\nu(a)-\operatorname{div}_\mu(a)
 =\frac{a(t)}{t}.
\]
For an exact one-form \(\alpha=\dd f\), the action on
\(\mathcal P\) is
\(\nabla_{\dd f}^{\mathcal P}\nu
=\mathcal L_{\pi^\sharp(\dd f)}\nu\).
Hamiltonian vector fields preserve \(\pi\), hence also \(\mu\),
so the coefficient of this action in \(\nu\) is
\((\pi^\sharp\dd f)(t)/t\). Both connection coefficients are
\(\OO_V\)-linear in \(\alpha\), and exact coordinate one-forms
generate \(\Omega_V^1\). They therefore agree for every \(\alpha\).
The global bundle isomorphism
\[
 \det A\otimes\omega_V\longrightarrow\omega_V,
 \qquad U\otimes\nu\longmapsto\mu(U)\nu,
\]
therefore gives
\(J^*\KK_Y\simeq\mathcal P\otimes_\C\kk{-n}{0}\)
as graded \(Q\)-line bundles. Combining this with
\(\KK_X\simeq\mathcal P^{\otimes2}\otimes_\C\kk{-n}{0}\)
gives \(\KK_{X/Y}\simeq\mathcal P\).
Finally, we apply \cref{thm:supermodification} with
\(\mathcal M=\OO_Y\otimes_\C\kk{-n}{0}\) to obtain
\eqref{eq:poissonmodification}.
\end{proof}

\subsection{Resolution independence and subspaces of higher codimension}
\label{subsec:resolutions}
We return to the polynomial setting of
\cref{subsec:supportedcanonical}. For a finite split \(Q\)-resolution
\(\mathcal X\) of a bracket-closed
module \(D\), we proved in \cref{prop:supporteddegreezero} that
\(H^0\mathcal C_{\mathcal X}\simeq H^0C_D\), canonically. The proof
uses only the anchor image, so this identification does not depend on
the resolution. In \cref{subsec:supportedcanonical}, we also proved
that products with the split contractible pairs of
\cref{prop:supportedBerezinian}\textup{(b)} preserve the whole
supported complex up to quasi-isomorphism. The questions below concern
more general changes of resolution and comparison in negative degrees.
For non-free \(D\), the exterior powers \(\Lambda_S^pD\) may have
\(S\)-torsion, which such a comparison must take into account.

Here a morphism of \(Q\)-resolutions of \(D\) means a \(Q\)-morphism
over \(V\) whose linear part is a chain map of their augmented
resolutions inducing the identity on \(D\).

\begin{problem}\label{prob:resolutions}
Let \(D\subset\Der S\) be a non-free bracket-closed \(S\)-submodule,
and let \(\mathcal X\) be a finite split \(Q\)-resolution of \(D\). With
\(\mathcal C_{\mathcal X}\) as in \cref{prop:supporteddegreezero},
determine:
\begin{enumerate}[label=\textup{(\alph*)}]
\item whether \(H^j(\mathcal C_{\mathcal X},\mathcal L_Q)\),
\(j<0\), is invariant under quasi-isomorphisms of finite split
\(Q\)-resolutions of \(D\);
\item under what conditions on \(D\) there is a natural comparison
between \((\mathcal C_{\mathcal X},\mathcal L_Q)\) and the exterior
complex \(C_D\) of \eqref{eq:exteriorchains} that induces
\eqref{eq:supporteddegreezero} in degree zero, and when such a
comparison is a quasi-isomorphism.
\end{enumerate}
\end{problem}

Finally, vector fields tangent to linear subspaces of higher
codimension to given orders also form bracket-closed modules (compare
the questions in \cite[Sec.~1.3]{Dotsenko}). For ideals \(I_j\subset S\) of such
subspaces and multiplicities \(m_j\geq1\), the module
\[
 L=\{X\in\Der S:X(I_j)\subseteq I_j^{m_j}\text{ for every }j\}
\]
is bracket-closed. The simplest example of codimension two is
\(S=\C[x,y]\), \(I=(x,y)\), and
\(L_m=I^m\partial_x\oplus I^m\partial_y\) (\(m\geq1\)), which has the
free resolution of length one
\[
 0\longrightarrow S^{2m}\xrightarrow{\delta}S^{2m+2}
   \xrightarrow{\rho}L_m\longrightarrow0,
 \qquad
 \begin{aligned}
 \rho(e_{a,j})&=x^{m-a}y^a\partial_j\quad(0\leq a\leq m),\\
 \delta(r_{a,j})&=y e_{a,j}-x e_{a+1,j}\quad(0\leq a<m),
 \end{aligned}
\]
for \(j\in\{x,y\}\). These are the relations between consecutive
monomial generators of the two copies of \(I^m\). Exactness follows by
reducing a relation modulo \(x\) and eliminating its last coefficient
inductively. Since \(\partial_x(I^m)+\partial_y(I^m)=I^{m-1}\), the
differential in degree \(-1\) has image \(I^{m-1}\,\dd x\wedge\dd y\), and
\(H^0C_{L_m}=(S/I^{m-1})\,\dd x\wedge\dd y\).

\begin{problem}\label{prob:tangency}
Construct explicit degree-two \(Q\)-structures on the resolutions of
\(L_m\), together with \(Q\)-morphisms lifting the inclusions
\(L_{m+1}\hookrightarrow L_m\). Compute the negative-degree cohomology
\(H^\bullet C_{L_m}\) and the maps induced by these inclusions.
\end{problem}

\appendix

\section{Dictionary with Dotsenko's conventions}\label{subsec:dictionary}
For comparison with Dotsenko's paper \cite{Dotsenko}, we record the
algebraic terminology and sign conventions. Recall that a
\emph{Lie--Rinehart algebra} \cite{Rinehart} is an \(S\)-module satisfying the bracket
and anchor axioms of \cref{subsec:algebroids}, without a freeness
requirement. The pair \((S,\Gamma(V,E_{\mm}))\), with bracket and anchor
induced by vector fields, is the Lie--Rinehart algebra of logarithmic
derivations. Dotsenko's
\emph{monodromy module} \(\OO^\lambda(V)\) is the left module \(Su\)
associated with the \(Q\)-line bundle \(L_\lambda\):
\begin{equation}\label{eq:monodromymodule}
 \nabla_X^\lambda(hu)
   =\bigl(Xh+\omega_\lambda(X)h\bigr)u,
 \qquad
 \omega_\lambda(X)
   =\sum_{H\in\A}\lambda_H\frac{X\alpha_H}{\alpha_H}.
\end{equation}
This representation of \(E_{\mm}\) is \(S\)-linear in \(X\), while its
induced operator on sections over \(E_{\mm}[1]\) satisfies the \(Q_E\)-Leibniz
rule and is generally not \(S\)-linear.

The \(1\)-form \(\gamma_E\) of \eqref{eq:Bercoefficient} defines a
left action of a Lie algebroid \(E\) of rank \(r\) with anchor \(\rho\)
on \(\det E\otimes_{\OO_V}\omega_V\). It is the canonical
representation of Evens, Lu, and Weinstein \cite{ELW}:
\begin{equation}\label{eq:canonicalaction}
 \nabla_X^{\mathrm{can}}(\mu\otimes\nu)
    =[X,\mu]\otimes\nu+\mu\otimes\mathcal L_{\rho(X)}\nu,
\end{equation}
where \([X,e_1\wedge\cdots\wedge e_r]
=\sum_j e_1\wedge\cdots\wedge[X,e_j]\wedge\cdots\wedge e_r\). As in
Huebschmann's work \cite{HuebschmannDuality}, top forms alone carry the right action
\(\sigma\cdot X=-\mathcal L_X\sigma\). Tensoring with the
left module \(\OO^\lambda(V)\) gives
\begin{equation}\label{eq:righttopforms}
 (\sigma\otimes u)\cdot X
   =-\bigl(\mathcal L_X\sigma+\omega_\lambda(X)\sigma\bigr)\otimes u.
\end{equation}
The identity \(\sigma\cdot(fX)=(f\sigma)\cdot X\) is the Lie-derivative
identity \eqref{eq:balance} used in \cref{prop:hitcanonical}.
With this right-action convention, \eqref{eq:boundary} is the negative
of the chain boundary of Huebschmann \cite[(2.9.1)]{HuebschmannDuality}
and of Dotsenko \cite[(13)]{Dotsenko}.
Multiplication by \((-1)^p\) in degree \(-p\) identifies the two chain
conventions, also with coefficients in \(L_\lambda\).

The canonical complex also explains the specialization of the
bivariate Solomon--Terao polynomial
\[
 \Psi(\A,\mm;t,q)=\sum_{p=0}^n\Hilb_{\deg}(D^p(\A,\mm),q)\,(t(q-1)-1)^p
\]
that appears in Dotsenko's Euler characteristic formula, where
\(\Hilb_{\deg}\) denotes the Hilbert series with respect to the
polynomial degree of coefficients. For a free multiarrangement with
exponents \(d_1,\ldots,d_n\), a homogeneous \(p\)-vector field of
coefficient degree \(e\) has weight \(e-p\), and \(\nu\) has weight
\(n\). Hence the module
\(\BB^{-p}(E_{\mm})=\Lambda^p_S D(\A,\mm)\otimes_S S\nu\) has
weight-graded Hilbert series \(q^{n-p}\Hilb_{\deg}(D^p(\A,\mm),q)\), and
the graded Euler characteristic of \(\BB(E_{\mm};L_\lambda)\) is
\begin{equation}\label{eq:STspecialization}
 \sum_{p=0}^n(-1)^p\Hilb\bigl(\BB^{-p}(E_{\mm}),q\bigr)
 =q^n\prod_{i=1}^n\frac{1-q^{d_i-1}}{1-q}
 =q^n\Psi(\A,\mm;q^{-1},q).
\end{equation}
For the multiarrangement \(z^c=0\) in \(\C\) of \cref{ex:rankone}, both
sides equal \(q+q^2+\cdots+q^{c-1}\). Removing the degree and weight
shift \(\kk{-n}{|\mm|}\) in \eqref{eq:twistdictionary} recovers the
Euler characteristic \((-1)^nq^{n-|\mm|}\Psi(\A,\mm;q^{-1},q)\) of
Dotsenko's twisted logarithmic de Rham complex.

In \cref{tab:dictionary}, we summarize the corresponding constructions
across \crefrange{sec:arrangements}{sec:applications}, where all rows
involving \(E_{\mm}[1]\) assume freeness.
The duality used by Dotsenko~\cite{Dotsenko}
is the exterior duality~\eqref{eq:exteriorduality}, with the preceding sign convention (see~\cite{HuebschmannDuality}).

\begingroup
\small
\renewcommand{\arraystretch}{1.22}
\setlength{\LTcapwidth}{\textwidth}
\begin{longtable}
{@{}>{\raggedright\arraybackslash}p{\dimexpr.48\textwidth-\tabcolsep\relax}
    >{\raggedright\arraybackslash}p{\dimexpr.52\textwidth-\tabcolsep\relax}@{}}
\caption{Dotsenko's constructions and their supergeometric realization.}
\label{tab:dictionary}\\
\hline
Dotsenko~\cite{Dotsenko} & This paper\\
\hline
\endfirsthead
\hline
Dotsenko~\cite{Dotsenko} & This paper (continued)\\
\hline
\endhead
\hline
\endfoot
Lie--Rinehart algebra of logarithmic derivations
\cite[Prop.~4]{Dotsenko}
 & Lie algebroid \(E_{\mm}\) and degree-one \(Q\)-manifold \(E_{\mm}[1]\),
 \cref{subsec:logmodules}\\
Saito--Ziegler determinant criterion \cite[Sec.~2.1]{Dotsenko}
 & anchor determinant \(\Delta=cP_{\mm}\),
 \cref{prop:determinant}\\
 logarithmic forms \(\Omega^\bullet(\A,\mm)\) and de Rham differential \(\dd\)
  & structure sheaf \(\OO_{E_{\mm}[1]}\) and homological vector field \(Q_{E_{\mm}}\)\\
coefficient degree \(e\) and ``true degree'' \(e-1\) of a homogeneous
derivation \cite[Sec.~2.1]{Dotsenko}
 & weight \(\wt X=e-1\); a polynomial \(p\)-vector of
 coefficient degree \(e\) has weight \(e-p\)
 (as in the comparison of \(\Hilb_{\deg}\) and \(\Hilb\) in \eqref{eq:STspecialization})\\
monodromy module \(\OO^\lambda(V)\) and twisted cochain complex
 \cite[Props.~4--5]{Dotsenko}
 & \(Q\)-line bundle \(L_\lambda\), with action
 \eqref{eq:monodromymodule}; its sections form
 \((\Omega^\bullet(\A,\mm),\dd+\omega_\lambda\wedge)\)\\
homology with coefficients in \(\Omega^n(V)\otimes_S\OO^\lambda(V)\)
 \cite[Cor.~7]{Dotsenko}
 & canonical complex \(\BB(E_{\mm};L_\lambda)\),
 \eqref{eq:twistdictionary}, with the right action
 \eqref{eq:righttopforms} and the sign convention above\\
  canonical logarithmic twist \(\omega_{\mm}=\dd P_{\mm}/P_{\mm}\)
  \cite[Cor.~7]{Dotsenko}
 & Lie derivative \(\mathcal L_{Q_E}\) on \(\KK_{E_{\mm}[1]}\),
 \eqref{eq:canonicaltwist}\\
duality with \((\Omega^\bullet(\A,\mm),\dd+\omega_{\mm+\lambda}\wedge)\)
 \cite[Prop.~6 and Cor.~7]{Dotsenko}
 & \eqref{eq:twistdictionary}: a \(p\)-form of weight \(w\) becomes
  a section of \(\KK_{E_{\mm}[1]}\otimes L_\lambda\) of degree \(p-n\)
  and weight \(w+|\mm|\)\\
Ziegler and Euler multiplicities, \(\mm^E\leq \mm^Z\) \cite[Lem.~8]{Dotsenko}
 & restricted divisor multiplicities \(\mm^Z\) and tangency orders
 \(\mm^E\) of the restricted algebroid,
 \eqref{eq:divisormult} and \eqref{eq:Emultbound}\\
parameter shift \(\lambda^E=\mm^Z-\mm^E+\lambda^Z\)
 & conormal Berezinian \(\RR_i=\Ber(N_i^*)\) and adjunction
 \(\RR_i\otimes i^*L_\lambda\simeq L_{\lambda^E}\otimes\kk{-1}{b}\),
 \cref{prop:restrictionline}\\
 twisted deletion--restriction sequence \cite[Prop.~9]{Dotsenko}
 & modification sequence for canonical line bundles, \cref{thm:geometricDR,cor:logrestriction}\\
Solomon--Terao specialization \(\Psi(\A,\mm;q^{-1},q)\)
\cite[Prop.~10]{Dotsenko}
 & weight-graded Euler characteristic of \(\BB(E_{\mm};L_\lambda)\),
 \eqref{eq:STspecialization}\\
free multiarrangement family \(\A_{m,n}^c\)
\cite[Props.~17--18]{Dotsenko}
 & elementary modifications of \(E_{m,c}\),
 \cref{prop:family,prop:familysequence}\\
top-degree cohomology concentration \cite[Thm.~19]{Dotsenko}
 & vanishing of \(H^k\BB(E_{m,c};L_\lambda)\) for \(k<0\),
 \cref{thm:concentration}\\
hit quotient as degree-zero homology and its character
\cite[Thm.~22]{Dotsenko}
 & \(W_n\simeq H^0\BB(E_n)\otimes\sgn\simeq q^n\Coinv_n\),
 \cref{thm:introhit,prop:hitcanonical,prop:hitcharacter}\\
monomial basis \(z^a\) (\(1\leq a_i\leq i\)) \cite[Cor.~23]{Dotsenko}
 & connecting homomorphisms \eqref{eq:basisconnecting} and
 \cref{prop:artinbasis}; Malyshev's argument is also reproduced\\
multideformed hit theorem and subalgebras \(\mathrm{Vect}_\ell(\mathbb A^1)\)
\cite[Thms.~25 and~29]{Dotsenko}
 & \cref{cor:multideformedhit,thm:subalgebrahit}\\
monomial reflection groups \(G(m,p,n)\) \cite[Thm.~27]{Dotsenko}
 & \cref{thm:groupoperators}\\
coinvariant phenomenon for exceptional reflection groups~\cite[Sec.~10]{Dotsenko}
& Koszul comparison and twists (\cref{thm:scalarconcentration,prop:twistedscalar});
Hessian construction and criterion for algebroids \(fL\)
(\cref{cor:Hessianconstruction,thm:commonfactorcriterion});
invariant weights and the \(G_{32}\) obstruction
(\cref{prop:invariantweights,prop:G32}); classification for all
exceptional groups in the joint paper \cite{DV}\\
\end{longtable}
\endgroup

\section{Proof of Malyshev's simplex lemma}\label{app:malyshevproof}
For completeness, we reproduce Malyshev's proof of
\cref{lem:simplex}, using the notation of its statement.

\begin{proof}[Proof of \cref{lem:simplex}]
We induct on \(n\). When \(\Delta_n(d)\) is empty, there is nothing to
prove. For \(n=1\), the hypothesis gives \(u_{(1)}=0\) when \(d=1\), and
for \(d>1\) the relation \eqref{eq:simplex} with \(b=(1)\) and \(k=d-1\)
gives \(\phi_1(d)u_{(d)}=0\), so \(u_{(d)}=0\). Let \(n\geq2\).

We first treat an interior point \(a\in\Delta_n(d)\), that is, one with
\(a_i\geq2\) for all \(i\). For each proper subset \(I\subsetneq[n]\),
put
\[
 b_I=\bI+\sum_{j\in I}(a_j-1)\mathbf e_j,
 \qquad
 k_I=\sum_{j\notin I}(a_j-1)>0,
\]
where \(\bI=(1,\ldots,1)\), and add up the relations \eqref{eq:simplex}
for \((b_I,k_I)\) with signs \((-1)^{|I|}\). For \(i\notin I\), the
\(i\)th evaluation point \(b_I+k_I\mathbf e_i\) of the relation for
\(I\) coincides with the \(i\)th evaluation point of the relation for
\(I\cup\{i\}\). All terms with \(I\cup\{i\}\ne[n]\) therefore cancel in
pairs, and only the subsets \(I=[n]\setminus\{i\}\) remain, for which
\(b_I+k_I\mathbf e_i=a\):
\[
 (-1)^{n-1}\left(\sum_{i=1}^n\phi_i(a)\right)u_a=0.
\]
Since \(\phi_i(a)>0\), we get \(u_a=0\).

Next, we partition the boundary of \(\Delta_n(d)\) into the disjoint
pieces
\[
 T_j=\bigl\{a\in\Delta_n(d):a_j=1,
                          \ a_i\geq2\text{ for all }i>j\bigr\}
 \qquad(1\leq j\leq n),
\]
and show that \(u_a=0\) on \(T_j\) by increasing induction on \(j\).
Fix \(j\) and consider the relations \eqref{eq:simplex} for vectors
\(b\) with \(b_j=1\) and \(b_i\geq2\) for all \(i>j\). In each of them,
the point \(b+k\mathbf e_j\) has \(j\)th coordinate \(1+k\geq2\) and
\(i\)th coordinate \(\geq2\) for \(i>j\), so it is an interior point or
lies in some \(T_\ell\) with \(\ell<j\), and \(u_{b+k\mathbf e_j}=0\) is
already known. Deleting the \(j\)th coordinate and subtracting \(1\)
from every coordinate \(i>j\) identifies \(T_j\) with
\(\Delta_{n-1}(d-1-(n-j))\), and turns the remaining terms of these
relations into a system of the same form in \(n-1\) variables. If
\(a'\in\Delta_{n-1}(d-1-(n-j))\) satisfies \(1\leq a'_r\leq r\) for all
\(r\), then its lift \(a\in T_j\) has \(a_i=a'_i\leq i\) for \(i<j\),
\(a_j=1\leq j\), and \(a_i=a'_{i-1}+1\leq i\) for \(i>j\), so \(u_a=0\)
by hypothesis. The induction hypothesis for \(n-1\) gives \(u_a=0\) on
\(T_j\).
\end{proof}

\end{document}